\documentclass[10pt,a4paper]{article}
\usepackage[T1]{fontenc}
\usepackage[left=2cm,right=2cm,top=2cm,bottom=2cm]{geometry}
\usepackage{graphicx}
\usepackage{mathtools}
\usepackage{amssymb}
\usepackage{amsthm}
\usepackage{xcolor}
\usepackage{nameref}
\usepackage{bm}
\usepackage{mathrsfs}
\usepackage[hidelinks]{hyperref}
\newtheorem{theorem}{Theorem}[section]
\newtheorem{lemma}[theorem]{Lemma}

\newtheorem{proposition}[theorem]{Proposition}
\newtheorem{definition}[theorem]{Definition}

\newtheorem{assumption}[theorem]{Assumption}
\newtheorem{remark}[theorem]{Remark}
\newtheorem{example}[theorem]{Example}

\newcommand{\E}{\mathbb{E}}
\newcommand{\PP}{\mathbb{P}}
\newcommand{\ind}{\bm 1}
\newcommand{\Var}{\operatorname{Var}}
\newcommand{\R}{\mathbb{R}}
\newcommand{\N}{\mathbb{N}}
\newcommand{\cF}{\mathcal{F}}
\newcommand{\Dt}{\Delta t}
\newcommand{\dd}{\,\mathrm{d}}
\newcommand{\rhoh}{\rho_h}

\title{Weak Convergence Rate of the Euler-Maruyama Scheme, Continuous Approximations, and Scaling Limits of Partially Participating Branching Processes for SDEs with Non-Unique Weak Solutions}
\author{Zizhuo Wang\\[3pt]
{\small School of Mathematics and Statistics,  Gansu Basic Discipline Research Center of Computational Mathematics, }\\[2pt]
{\small	Lanzhou University,  Lanzhou 730000,  P.R. China}\\[2pt]
{\small\texttt{wangzzh2024@lzu.edu.cn}}
\and
Weihua Deng\thanks{Corresponding author.}\\[3pt]
{\small School of Mathematics and Statistics, Gansu Basic Discipline Research Center of Computational Mathematics,} 
\\
{\small	State Key Laboratory of Natural Product Chemistry, Lanzhou University,  Lanzhou 730000,  P.R. China}\\[2pt]
{\small\texttt{dengwh@lzu.edu.cn}}}

\begin{document}
	\maketitle
	
	\begin{abstract}
	This paper studies one-dimensional stochastic differential equations $\dd X_t=\sigma(X_t)\dd W_t$ with non-unique weak solutions. We establish three results.  First, we give a sufficient condition under which the solution of an SDE with a unique weak solution converges weakly to the fundamental solution of an SDE with non-unique weak solutions. Second, we prove that the scaling limit of the ``partially participating branching process'' is the fundamental solution of $\dd X_t=\sigma_0 |X_t|^\alpha \dd W_t$.
	Third, for the coefficient $\sigma(x)=\sigma_0 |x|^\alpha$, $\alpha\in(0,\frac12)$, $\sigma_0>0$, we prove that for every $f\in C_b^4$ and every nonzero initial value $x_h$ in the critical window, the weak error of the Euler scheme is at most $C\|f\|_{C^4}h^{\frac{1-2\alpha}{2-2\alpha}}$.
	\end{abstract}
	
	\section{Introduction}

	In this paper we consider the following one-dimensional stochastic differential equation of simple form:
	\begin{equation}\label{eq:SDE}
		\dd X_t=\sigma(X_t)\dd W_t,\qquad t\in[0,T],
	\end{equation}
	where $T>0$ is fixed; $W=(W_t)_{t\in[0,T]}$ is a standard one-dimensional Brownian motion on some filtered probability space $(\Omega,\mathcal F,(\mathcal F_t)_{t\in[0,T]},\PP)$ whose filtration $(\mathcal F_t)_{t\in[0,T]}$ satisfies the usual conditions (it is right-continuous and $\mathcal F_0$ contains all $\PP$-null sets); the coefficient $\sigma:\R\to\R$ is Borel measurable; the initial value $X_0$ is a fixed real number (not a random variable). We write $Z(\sigma)$ for the zero set $\{x\in\R:\sigma(x)=0\}$ of $\sigma$ and $I(\sigma)=\{x\in\R:\forall\varepsilon>0,\ \int_{-\varepsilon}^{\varepsilon}\sigma^{-2}(x+y)\dd y=+\infty\}$, with the convention $\sigma^{-2}(y):=+\infty$ when $\sigma(y)=0$. We assume that the reader is acquainted with the basic notions concerning weak solutions of SDEs; for the definitions we refer to \cite{engelbert1985one} or to any standard textbook on stochastic differential equations or stochastic analysis.
	
	In 1984, H.~J. Engelbert and W.~Schmidt \cite{engelbert1985one} gave necessary and sufficient conditions both for the existence, for every initial distribution, of a weak solution of the SDE $\dd X_t=\sigma(X_t)\dd W_t$, and for its existence and uniqueness for every initial distribution. More precisely,
	\[
	I(\sigma)\subseteq Z(\sigma) \iff  \text{for every initial distribution $\mu$, \eqref{eq:SDE} has a weak solution,}
	\]
	and moreover
	\[
	I(\sigma)= Z(\sigma) \iff  \text{for every initial distribution $\mu$, \eqref{eq:SDE} has a unique weak solution.}
	\]
	From this criterion it is easy to see that for the coefficient $\sigma(x)=\sigma_0|x|^\alpha$ ($\sigma_0\neq0$, $\alpha\in(0,\frac12)$) there exist initial distributions for which \eqref{eq:SDE} has a weak solution which is not unique; in particular, for the initial value $X_0=0$ the equation \eqref{eq:SDE} has more than one weak solution. Since the case $\sigma_0<0$ reduces to the case $\sigma_0>0$ by the substitution $X\mapsto-X$, we always take $\sigma_0>0$ in the convergence statements below.
	
	Furthermore, H.~J. Engelbert and W.~Schmidt \cite{engelbert1985solutions} described the structure of the set of solutions in the non-unique case. Roughly speaking, \eqref{eq:SDE} possesses a fundamental solution which is unique in law, and every other weak solution can be represented as the fundamental solution ``delayed'' at the zeros of $\sigma$. Here a fundamental solution means a weak solution of \eqref{eq:SDE} satisfying
	\[
	\E\left[\int_0^T \bm{1}_{Z(\sigma)}(X_s)\dd s\right]=0.
	\]
	It is shown in \cite{engelbert1985solutions} that the weak solution of \eqref{eq:SDE} satisfying this condition is unique in law. As for the ``delay'', since the present paper is not concerned with it but with the fundamental solution, we do not reproduce this notion from \cite{engelbert1985solutions}.
	
	We note that in 2019 \cite{taguchi2019euler} posed an interesting question: can the Euler scheme be used to approximate the unique fundamental solution of such an equation with non-unique weak solutions? There the initial value of the equation is $X_0=x_0\in Z(\sigma)$, and the initial value $x_n$ of the Euler scheme is required to satisfy $x_n\notin Z(\sigma)$ and $x_n\to x_0$. 
	Recently, however, Tanaka, one of the authors of that paper, pointed out in a new work \cite{tanaka2026selection} that ``Theorem 9.1 of Taguchi and Tanaka \cite{taguchi2019euler} permits nonzero initializations converging to a zero of the diffusion coefficient without a rate restriction. The power-law example studied here shows that the corresponding initialization-independent conclusion does not hold in that generality.'' and gave the answer to which weak solution the Euler scheme for the SDE $\dd X_t=|X_t|^\alpha \dd W_t$, $\alpha\in(0,\frac12)$, converges to under which choice of initial values.
	These two papers inspired us to carry out the following work.
	\begin{enumerate}
		\item Prior to this, we had observed, upon closer inspection, that the method of Lemma 9.3 from \cite{taguchi2019euler} can be carried over to another setting, where the occupation time argument does go through; this directly inspired most of the work in Section 2 of this paper. Specifically, let $\sigma$ be continuous and of at most linear growth such that $\dd X_t=\sigma(X_t)\dd W_t$ has weak solutions that exist but are not unique; if $\sigma_n^2\geq \sigma^2$, $\sigma_n^2>0$, and $\sigma_n$ converges uniformly to $\sigma$, then the unique weak solution of the SDE $\dd X_t=\sigma_n(X_t)\dd W_t$ converges weakly, as $n\to\infty$, to the unique fundamental solution of $\dd X_t=\sigma(X_t)\dd W_t$ (here both SDEs have the same initial value).

		\item We discuss a problem analogous to the approximation of the fundamental solution by the Euler scheme: a partially participating branching process (PPBP) converges weakly to the fundamental solution of $\dd X_t=\sigma_0\allowbreak |X_t|^\alpha\allowbreak \dd W_t$. 
		Consider the critical state of the classical Galton--Watson branching process, whose scaling limit is the well-known diffusion with coefficient $\propto |x|^\frac12$.
		We make a natural modification: instead of letting all offspring $Z_n$ participate in the next round of branching, only $\max\bigl(\lfloor|Z_n|^{2\alpha}\rfloor,\,1\bigr)$ offspring participate in the next round. Note that a perturbation is added when the population count reaches zero.
		Its scaling limit can be proved to be the fundamental solution of $\dd X_t=\sigma_0\allowbreak |X_t|^\alpha\allowbreak \dd W_t$.
		This contradicts the fact that the original branching process takes only positive integer values, but we still find some concrete applications for it (see Section 3 for details).
		
		\item Moreover, after noticing the work \cite{tanaka2026selection}, we further analyzed the rate of weak convergence of the Euler scheme to the fundamental solution. 
		Specifically, under the conditions $f\in C^4_b$, $|x_h|\le Ch^{\frac{1-2\alpha}{2-2\alpha}}$ and $h\log\Bigl(1+\log^+\frac{h^{\frac{1}{2-2\alpha}}}{|x_h|}\Bigr)\le Ch^{\frac{1-2\alpha}{2-2\alpha}}$, we prove that the rate of convergence of the Euler--Maruyama scheme of \cite{taguchi2019euler} to the fundamental solution is at least $\frac{1-2\alpha}{2-2\alpha}$.
	\end{enumerate}

	\subsection{Other related works}
	Here we list some related works not mentioned above; most of them concern SDEs with irregular coefficients or, directly, SDEs with non-unique weak solutions.

In 1962, \cite{girsanov1962example} already observed that the SDE $\dd X_t=|X_t|^\alpha \dd W_t$ with $\alpha\in (0,\frac12)$, which is the main object of this paper, admits non-unique weak solutions.

In 1973, \cite{manabe1973one} showed that if $\sigma$ in $\dd X_t=\sigma(X_t) \dd W_t$ is a bounded odd function that is continuously differentiable on $\R\setminus\{0\}$, if $\sigma^{-2}$ is locally integrable near $0$, and if $\lim_{x\downarrow0}x\sigma'(x)/\sigma(x)$ exists and differs from $\frac12$, then the absolute value $\{|X_t|\}_{t\geq0}$ of the solution $X$ is pathwise unique. The technique there is to transform $|X|$ of the fundamental solution into another process $Y$ satisfying an SDE with diffusion coefficient $\sqrt{|x|}$, so that the pathwise uniqueness of $Y$ can be analyzed.

In 1991, \cite{mikulevicius1991rate} discussed the convergence rate of the Euler scheme for SDEs with general H\"older continuous coefficients. Although at first sight this covers the coefficient $\sigma(x)=\sigma_0 |x|^\alpha$, $\alpha\in(0,\frac12)$, of the present paper, a careful reading of the theorem there shows that it requires $\sigma^2\geq C>0$ for some positive constant $C$; hence it does not cover the non-unique weak solution setting studied here.

In 2002, \cite{2002The}, inspired by the Engelbert--Schmidt theorem, used the local time method to study the weak convergence of the Euler scheme for irregular coefficients and the strong convergence rate for H\"older coefficients larger than $\frac12$.

In 2007, \cite{bass2007pathwise} proved the pathwise uniqueness of the fundamental solution of $\dd X_t=|X_t|^\alpha \dd W_t$, $\alpha\in (0,\frac12)$.
	\subsection{Notation Conventions}
	Since Sections 2, 3, and 4 of this paper have related central themes but relatively independent proofs, most of the notation is independent across sections. Unless otherwise specified, the notation in each section should be understood according to the conventions within that section.
	
	\subsection{Statement on the Use of AI}
	The proofs and conclusions of Section 2 were obtained by us through purely manual methods.
	We used Deepseek-v4-flash-0731 to assist in proving the content of Section 3.
	We used Deepseek-v4.1-flash-1017 to assist in proving the convergence-rate content of Section 4; the initial conclusion was that the rate of convergence is bounded above by $C \|f\|_{C^4} h^{\frac{1-2\alpha}{2-2\alpha}}\left(\log \frac{1}{h}\right)^\mathfrak{a}$ with $\mathfrak{a}>0$, but after our manual analysis we found that the logarithmic correction is unnecessary.
	We have reviewed the proofs and take responsibility for the content of this paper.
	
	Moreover, the steps of organizing, translating, and polishing the paper were assisted by Deepseek-v4.1-flash-1017, Deepseek-v4.1-flash-1214, and a 4-bit quantized version of Qwen4-35B-A3B.
	
\section{A Sufficient Condition for Solutions of SDEs with Unique Weak Solutions to Approximate the Fundamental Solution of SDEs with Non-Unique Weak Solutions}\label{sec:truncation}

This section presents the following result: the non-degenerate equation obtained by approximating the coefficient from above (that is, $\sigma_n^2\geq\sigma^2$) has a unique weak solution which converges weakly to the fundamental solution of the original equation. The idea originates from an early attempt of ours along the lines of \cite{taguchi2019euler}: at that time it was not known whether the Euler scheme itself converges to the fundamental solution, and in order to avoid the interaction between the discrete and the continuous time indices we took the approach of approximating equations instead. The significance of this section is therefore twofold: on the one hand it shows that approximating a degenerate equation by non-degenerate ones is subject to conditions (approximation from above works, see Theorem \ref{thm:truncation}), and on the other hand it indicates how far the approach of \cite{taguchi2019euler} extends. It should be noted that the question originally posed in \cite{taguchi2019euler} is answered directly by \cite{tanaka2026selection}; the result of the present section is complementary.

\begin{definition}[Approximation from above]\label{def:trunc}
	\begin{enumerate}
		\item Let $\{\sigma_n:\R\to\R\}_{n\in\N_+}$ be a family of Borel measurable functions satisfying
		\begin{enumerate}
			\item[(i)] $\sigma_n^2(x)>0$ for every $x\in\R$ and every $n\in\N_+$;
			\item[(ii)] $|\sigma_n(x)|\geq|\sigma(x)|$ for every $x\in\R$ and every $n\in\N_+$, that is, $\sigma_n^2\geq\sigma^2$;
			\item[(iii)] there is a sequence $\epsilon_n\downarrow 0$ such that $|\sigma_n(x)-\sigma(x)|\leq\epsilon_n$ for every $x\in\R$ and every $n\in\N_+$.
		\end{enumerate}
		A canonical choice is $\sigma_{n}(x)=(|\sigma(x)|\vee \epsilon_{n})\mathrm{sign}(\sigma(x))$, with the right-continuous version of the sign function at $0$; this is the sense in which we speak of an approximation ``from above''.
		\item Let $X^{(n)}$ be the unique weak solution of the SDE
		\begin{equation}\label{eq:trunc_sde}
			X^{(n)}_{t}=X_{0}+\int_{0}^{t}\sigma_{n}(X_{s}^{(n)})\dd W_{s}.
		\end{equation}
		The existence and uniqueness of the weak solution here is obvious (Theorem 2 of \cite{engelbert1985one}): $\sigma_n$ is Borel measurable and $\sigma_n^2>0$, so $I(\sigma_n)=Z(\sigma_n)=\emptyset$. Moreover, denoting a weak solution by $X^{(n)}$ is an abuse of notation; whenever the probability space and the filtration on which this process lives are relevant, this will be pointed out below.
	\end{enumerate}
\end{definition}

We now carry this route through: we first give uniform moment estimates, local time estimates and tightness for the sequence of solutions $\{X^{(n)}\}$ of the approximating equations, and then show that the limit of any convergent subsequence is the fundamental solution.
We make the following general assumption, which is that of \cite{taguchi2019euler} up to a strengthening of the continuity requirement.
\begin{assumption}\label{ass:taguchi_assumption}
\begin{enumerate}
\item $\sigma:\R\to\R$ is a Borel measurable function, $Z(\sigma)\neq\emptyset$, and $Z(\sigma)$ is at most countable;
\item for every $z\in Z(\sigma)$,
\[
\lim_{\varepsilon\to0}\int_{-\varepsilon}^{\varepsilon}\sigma^{-2}(z+y)\dd y=0;
\]
\item the diffusion coefficient $\sigma$ grows at most linearly, that is, $|\sigma(x)|\leq C(|x|+1)$ for every $x\in\R$ and some constant $C$. Moreover $\sigma$ is assumed to be continuous.
\end{enumerate}
\end{assumption}

\begin{lemma}\label{lem:unif_lingrowth}
	If the linear growth condition on $\sigma$ in Assumption \ref{ass:taguchi_assumption} holds, then the $\sigma_{n}$ are uniformly of linear growth, that is, there exists a constant $C$ such that for every $n\in\N_{+}$,
	\[
	\begin{aligned}
		|\sigma_{n}(x)|\leq C(1+|x|),\\
		|\sigma(x)|\leq C(1+|x|).
	\end{aligned}
	\]
\end{lemma}

\begin{proof}
	The bound $|\sigma(x)|\leq C(|x|+1)$ is exactly Assumption \ref{ass:taguchi_assumption}(3). For the approximating coefficients, property (iii) of Definition \ref{def:trunc} gives $|\sigma_n(x)-\sigma(x)|\leq\epsilon_n$, so that, by the triangle inequality,
	\[
		|\sigma_n(x)|\leq|\sigma(x)|+\epsilon_n\leq C(|x|+1)+\epsilon_n.
	\]
	Since $\epsilon_n\downarrow0$, we have $\epsilon_n\leq\epsilon_1$ for every $n\in\N_{+}$; as $\epsilon_1\leq\epsilon_1(1+|x|)$, it follows that
	\[
		|\sigma_n(x)|\leq C(|x|+1)+\epsilon_1(1+|x|)=(C+\epsilon_1)(1+|x|).
	\]
	Thus the $\sigma_n$ are uniformly of linear growth; enlarging the constant $C$ to $C+\epsilon_1$ (which we still denote by $C$) yields the claim.
\end{proof}
\begin{remark}
	The constant here may be slightly larger than the constant $C$ in Assumption \ref{ass:taguchi_assumption}(3); for convenience we shall use the constant of this lemma from now on, which we still denote by $C$.
\end{remark}

The following lemma is a standard estimate.
\begin{lemma}\label{lem:moments}
	Let $X$ be an arbitrary weak solution of \eqref{eq:SDE} and let $X^{(n)}$ be the weak solution of \eqref{eq:trunc_sde} ($n\in\N_{+}$). Under the linear growth assumption on $\sigma$ in Assumption \ref{ass:taguchi_assumption}, for every $p\geq 1$ there exists a constant $C_{p}$ independent of $n$ such that
	\begin{equation}
		\E\left[ \sup_{0 \leq t \leq T} |X_t|^p \right] + \sup_{n \in \N_{+}} \E\left[ \sup_{0 \leq t \leq T} |X_t^{(n)}|^p \right] \leq C_p.
	\end{equation}
\end{lemma}
\begin{proof}
	We prove the statement only for $X$; the other proof is similar.
	By the Burkholder--Davis--Gundy (BDG) inequality there exists a constant $K_{p}$ such that
	\[
	\E\left[ \sup_{0 \leq t \leq T} |X_t|^p \right]\leq K_{p}\E\left[\left(X_{0}^{2}+\int_{0}^{T}\sigma^{2}(X_{s})\dd s\right)^{\frac{p}{2}}\right].
	\]
	For $p>2$, using the elementary inequality $(a+b)^{\frac{p}{2}}\leq 2^{\frac{p}{2}-1}(a^{\frac{p}{2}}+b^{\frac{p}{2}})$, H\"older's inequality and Tonelli's theorem,
	\[
	\begin{aligned}
		\E\left[ \sup_{0 \leq t \leq T} |X_t|^p \right]\leq& 2^{\frac{p}{2}-1}K_{p}|X_{0}|^{p}+2^{\frac{p}{2}-1}K_{p}\E\left[\left(\int_{0}^{T}\sigma^{2}(X_{s})\dd s\right)^{\frac{p}{2}} \right]\\
		\leq& 2^{\frac{p}{2}-1}K_{p}|X_{0}|^{p}+2^{\frac{p}{2}-1}K_{p}T^{\frac{p}{2}-1}\E\left[\int_{0}^{T}|\sigma(X_{s})|^{p}\dd s \right]\\
		\leq&2^{\frac{p}{2}-1}K_{p}|X_{0}|^{p}+2^{\frac{p}{2}-1}K_{p}T^{\frac{p}{2}-1}\E\left[\int_{0}^{T}C^p (1+|X_s|)^pds \right]\\
		\leq&2^{\frac{p}{2}-1}K_{p}|X_{0}|^{p}+2^{p-1}2^{\frac{p}{2}-1}K_{p}T^{\frac{p}{2}-1}\E\left[\int_{0}^{T}C^p (1+|X_s|^p)\dd s \right]\\
		\leq&2^{\frac{p}{2}-1}K_{p}|X_{0}|^{p}+2^{p-1}2^{\frac{p}{2}-1}K_{p}T^{\frac{p}{2}-1}\E\left[\int_{0}^{T}C^p (1+\sup\limits_{0\leq t\leq s}|X_t|^p)\dd s \right]
	\end{aligned}
	\]
	and Gronwall's inequality gives the conclusion at once.

	For $p\in[1,2]$, the conclusion follows immediately from the case $p>2$ and H\"older's inequality.
\end{proof}

The following estimate concerns the local time; it is similar to an estimate in \cite{taguchi2019euler}.
\begin{lemma}\label{lem:loctime}
	Under the conditions of the preceding lemma,
	\begin{equation}
		\sup_{y\in\R} \E\!\left[L_T^y(X)\right] + \sup_{y\in\R,\,n\in\N_{+}} \E\!\left[L_T^y(X^{(n)})\right] \leq C_0.
	\end{equation}
\end{lemma}
\begin{proof}
	We only treat $X$; the discussion for $X^{(n)}$ is identical.
	By the definition of the local time,
	\[
	\begin{aligned}
		L_T^y(X)&=|X_T-y|-|X_0-y|-\int_0^T \operatorname{sgn}(X_s-y)\dd X_s\\
		&\leq |X_0| + |X_T| + \left| \int_0^T \operatorname{sgn}(X_s - y)\sigma(X_s)\dd W_s \right|.
	\end{aligned}
	\]
	Using the BDG inequality,
	\[
	\begin{aligned}
		\E[L_T^y(X)]&\leq\E\left[|X_0| + |X_T| + \left| \int_0^T \operatorname{sgn}(X_s - y)\sigma(X_s)\dd W_s \right|\right]\\
		&\leq \E\left[|X_0| + |X_T| + C\left|(\int_0^T \sigma^2(X_s)\dd s)^\frac12\right|\right]
	\end{aligned}
	\]
	and H\"older's inequality, Lemma \ref{lem:moments} and the linear growth of $\sigma$ give the conclusion.
\end{proof}

We now prove that the sequence $\{X^{(n)}\}$ is tight. Unlike in \cite{tanaka2026selection}, here $X^{(n)}$ is the solution of the approximating equation \eqref{eq:trunc_sde} rather than an Euler scheme, so the corresponding argument of \cite{2002The} cannot be quoted directly; a complete proof is therefore given below.
\begin{lemma}\label{lem:tightness}
	Under the linear growth assumption on $\sigma$ in Assumption \ref{ass:taguchi_assumption}, the sequence $\{X^{(n)}\}$ is tight in $C[0,T]$.
\end{lemma}

\begin{proof}
	Almost exactly as in Lemma 2.2 of \cite{2002The}, we prove tightness by means of Theorem 7.3 on page 82 of \cite{Billingsley1999Convergence}. It suffices to verify the two conditions stated there. The condition on the initial values of the processes we construct is trivially satisfied. Let us verify the second condition. Using the uniform linear growth just proved and the moment estimates, let $c = \sup_{n \ge 1} \E\left[\sup_{0\leq s\leq T}\sigma^4_n\left(X^{(n)}_{s}\right)\right]<\infty$. For $t\in[0,T]$ set
	\[
	Z_s^n = X_{t+s}^{(n)} - X_t^{(n)} = \int_t^{t+s} \sigma_n\left(X_{r}^{(n)}\right) \dd W_r.
	\]
	By the Cauchy--Schwarz inequality,
	\[\E\left[[Z^n,Z^n]_s^2\right] = \E\left[\left(\int_t^{t+s} \sigma_n^2(X_{r}^{(n)})\dd r\right)^2\right] \leq s \E\left[\int_t^{t+s} \sigma_n^4(X_{r}^{(n)})\dd r\right] \leq c s^2.
	\]
	Combining this with the BDG inequality, for any positive $\varepsilon,\eta$ there exists $\delta$ small enough such that
	\[
	\PP\left( \sup_{t \leq s \leq t+\delta} \left| X_s^{(n)} - X_t^{(n)} \right| \geq \varepsilon \right)
	\leq \varepsilon^{-4} \E\left( (Z^n)_\delta^* \right)^4
	\leq \varepsilon^{-4} C \delta^2 <\eta.
	\]
	Consequently the sequence $\{X^{(n)}\}$ is tight in $C[0,T]$.
\end{proof}

The following lemma corresponds to Lemma 9.3 of \cite{taguchi2019euler}. Its proof relies on the occupation time formula. 
\begin{lemma}\label{lem:occtrunc}
	Let Assumption \ref{ass:taguchi_assumption} hold, $X$ be the fundamental solution of \eqref{eq:SDE}, take $z \in Z(\sigma)$ and $f_z: \R \to [0,1]$ be a continuous function whose support satisfies $\mathrm{supp}\,f_z \subseteq [z-\varepsilon, z+\varepsilon]$ for some $\varepsilon > 0$. Then there exists a constant $C > 0$ independent of $n,z,\varepsilon$ such that
	\begin{equation}\label{eq:occ_cont}
		\E\left[\int_0^T f_z(X_s)\dd s\right] \leq C \int_{-\varepsilon}^\varepsilon \frac{1}{\sigma^2(z+y)}\dd y,
	\end{equation}
	\begin{equation}\label{eq:occ_trunc}
		\E\left[\int_0^T f_z(X_s^{(n)})\dd s\right] \leq C \int_{-\varepsilon}^\varepsilon \frac{1}{\sigma^2_n(z+y)}\dd y.
	\end{equation}
\end{lemma}

\begin{proof}
	For \eqref{eq:occ_cont} see Lemma 9.3 of \cite{taguchi2019euler}; we only quote the part concerning the solution $X$ of \eqref{eq:SDE} itself (that is, the part which does not involve the Euler scheme), whereas the part involving the Euler scheme is where the two time indices interact. We now prove \eqref{eq:occ_trunc}.
	\[
	\begin{aligned}
		\E\left[\int_0^T f_z(X_s^{(n)})\dd s\right]=&\E\left[\int_0^T \dfrac{f_z(X_s^{(n)})}{\sigma^2_n(X_s^{(n)})}\sigma^2_n(X_s^{(n)})\dd s\right]\\
		=&\E\left[\int_\R\dfrac{f_z(x)}{\sigma^2_n(x)}L_T^x(X^{(n)})\dd x\right]\\
		\leq& C\int_{z-\epsilon}^{z+\epsilon}\dfrac{1}{\sigma^2_n(x)}\dd x
	\end{aligned}
	\]
	(the last inequality uses $\sup_{x\in\R}\E\bigl[L_T^x(X^{(n)})\bigr]\le C_0$, which is Lemma \ref{lem:loctime}).
\end{proof}

We shall use the following standard topological fact.
\begin{lemma}\label{lem:subseq}
	Let $X$ be a topological space, $\{x_n\}_{n\in\N}$ be a sequence in $X$, and $x\in X$. Then
	\[
	x_n \longrightarrow x \quad \iff \quad \forall \text{ subsequence } \{x_{n_k}\}_{k\in\N} \subset \{x_n\}_{n\in\N},\ \exists \text{ sub-subsequence } \{x_{n_{k_j}}\}_{j\in\N} \subset \{x_{n_k}\}_{k\in\N},\ x_{n_{k_j}} \longrightarrow x.
	\]
\end{lemma}

Following \cite{2002The}, we now use Lemma \ref{lem:subseq} to prove that the sequence $\{X^{(n)}\}$ converges to the fundamental solution of \eqref{eq:SDE}.

By Lemma \ref{lem:tightness} and Prokhorov's theorem, $\{X^{(n)}\}$ is relatively compact. Hence for every subsequence $\{X^{(n_k)}\}$ of $\{X^{(n)}\}$ there exists a sub-subsequence $\{X^{(n_{k_j})}\}$ which converges. By Lemma \ref{lem:subseq} it suffices to show that the weak limits of these sub-subsequences are unique.
Using Skorokhod's representation theorem, fix one such sub-subsequence $\{X^{(n_{k_j})}\}$; on a new probability space $(\Omega',\mathscr{F}',\PP')$ we can construct a sequence $\{Y^{(j)}\}$ with values in $C[0,T]$ which converges almost surely to a random element $Y$, such that $Y^{(j)}$ has the same law as $X^{(n_{k_j})}$ and $Y$ has the same law as the limit. Moreover, by Addendum 1.10.5 on page 59 of \cite{wellner2013weak}, the $Y^{(j)}$ can be constructed as
\begin{equation}\label{eq:skorohod}
	Y^{(j)}(\omega')=X^{(n_{k_j})}(\phi_j(\omega')),
\end{equation}
where $\phi_j$ is a measurable map satisfying $\PP=\PP'\circ\phi_j^{-1}$. It is easy to see that then $W(\phi_j(\omega'))$ is a Brownian motion on the new probability space $(\Omega',\mathscr{F}',\PP')$.

We now examine the properties of the process $Y$. If it happens to be a fundamental solution of \eqref{eq:SDE}, then by the uniqueness theorem for the fundamental solution \cite{engelbert1985solutions} we obtain that $\{X^{(n)}\}$ converges weakly to the fundamental solution of \eqref{eq:SDE}.

First we check the occupation time of $Y$ at the zeros of $\sigma$. This estimate is similar to the corresponding one in \cite{taguchi2019euler}; the difference is that their counterpart of \eqref{eq:occ_trunc} does not hold there, whereas here it can be applied without difficulty.

\begin{lemma}\label{lem:zeroocc}
	\begin{equation}
		\E\left[\int_0^T \bm 1_{Z(\sigma)}(Y_s)\dd s\right]=0
	\end{equation}
\end{lemma}
\begin{proof}
	For $\epsilon>0$ and $z\in Z(\sigma)$ define $f_{\varepsilon,z}$ by
	\[
	f_{\varepsilon,z}(x) := 
	\begin{cases} 
		-\dfrac{x - z}{\varepsilon} + 1 & \text{if } 0 \leq x - z < \varepsilon, \\[6pt]
		\dfrac{x - z}{\varepsilon} + 1 & \text{if } -\varepsilon < x - z < 0, \\[6pt]
		0 & \text{if } |x - z| \geq \varepsilon.
	\end{cases}
	\]
	Using \eqref{eq:occ_trunc} we get
	\[
	\begin{aligned}
		\E\left[\int_0^T \bm 1_{Z(\sigma)}(Y_s)\dd s\right]=&\sum_{z\in Z(\sigma)}\E\left[\int_0^T I_{\{z\}}(Y_s)\dd s\right]\\
		=&\sum_{z\in Z(\sigma)}\lim_{\epsilon\to0+}\E\left[\int_0^T f_{\varepsilon,z}(Y_s)\dd s\right]\\
		=&\sum_{z\in Z(\sigma)}\lim_{\epsilon\to0+}\E\left[\int_0^T f_{\varepsilon,z}(\lim_{n\to\infty}Y_s^{(n)})\dd s\right]\\
		=&\sum_{z\in Z(\sigma)}\lim_{\epsilon\to0+}\lim_{n\to\infty}\E\left[\int_0^T f_{\varepsilon,z}(Y_s^{(n)})\dd s\right]\\
		\leq&\sum_{z\in Z(\sigma)}\lim_{\epsilon\to0+}\lim_{n\to\infty}C \int_{-\varepsilon}^\varepsilon \frac{1}{\sigma^2_n(z+y)}\dd y\\
		\leq&\sum_{z\in Z(\sigma)}\lim_{\epsilon\to0+}\lim_{n\to\infty}C \int_{-\varepsilon}^\varepsilon \frac{1}{\sigma^2(z+y)}\dd y\\
		=&0.
	\end{aligned}
	\]
\end{proof}

We next prove that the process $Y$ is in fact a weak solution of \eqref{eq:SDE}. Since $\sigma$ is continuous, the convergence of the integrands follows directly from the uniform convergence $\sigma_n\to\sigma$ and from $Y^{(n)}\to Y$ (almost surely in $C[0,T]$).

We first prove that $Y$ is a square integrable martingale.

\begin{lemma}\label{lem:mart}
	$Y$ (with respect to its own natural filtration) is a square integrable martingale.
\end{lemma}
\begin{proof}
	By Lemma \ref{lem:moments}, $\sup_{j}\E\bigl[\sup_{t\le T}|Y^{(j)}_t|^2\bigr]<\infty$; hence the martingales $Y^{(j)}$, taken with respect to their own natural filtrations, are uniformly integrable. Since $Y^{(j)}\to Y$ uniformly on $[0,T]$ almost surely, Lemma A.1 of \cite{2002The} shows that the limit $Y$ is again a square integrable martingale with respect to its natural filtration.
\end{proof}

\begin{lemma}\label{lem:qv_conv}
	For every $t\in[0,T]$, $[Y^{(n)}]_t\stackrel{L^1}{\longrightarrow}[Y]_t$.
\end{lemma}
\begin{proof}
	Using the BDG inequality and Lemma \ref{lem:moments} it is easy to see that $\{\E[[Y^{(n)}]_t^2]\}$ is bounded, hence $\{[Y^{(n)}]_t\}$ is uniformly integrable. Since $\{Y^{(n)}\}$ converges almost surely to $Y$ in $C[0,T]$, Section 7 of \cite{kurtz2006weak} implies that $\int_0^tY^{(n)}_sdY^{(n)}_s$ converges in probability to $\int_0^tY_sdY_s$; by the integration by parts formula
	\[
	[Y^{(n)}]_t=(Y^{(n)}_t)^2-(Y^{(n)}_0)^2-2\int_0^tY^{(n)}_sdY^{(n)}_s,
	\]
	we obtain $[Y^{(n)}]_\cdot\stackrel{\PP}{\longrightarrow}[Y]_\cdot$. Together with uniform integrability this gives $L^1$ convergence.
\end{proof}

\begin{lemma}\label{lem:qvlimit}
	For every $t\in[0,T]$,
	\[
	\int_0^t \sigma^2_n(Y^{(n)}_{s})\dd s\stackrel{L^1}{\longrightarrow}\int_0^t \sigma^2(Y_s)\dd s.
	\]
\end{lemma}
\begin{proof}
	Uniform integrability follows from the uniform linear growth of $\sigma_n$ (Lemma \ref{lem:unif_lingrowth}) and Lemma \ref{lem:moments}; we prove convergence in probability. For any $\varepsilon>0$,
	\[
	\begin{aligned}
		&\varlimsup_{n\to\infty}\PP\left(\left[\left|\int_0^t \left(\sigma^2_n(Y^{(n)}_{s})-\sigma^2(Y_s)\right)\dd s\right|\geq\varepsilon\right]\right) \\
		\leq& \varlimsup_{n\to\infty}\PP\left(\left[\int_0^t \left|\sigma^2_n(Y^{(n)}_{s})-\sigma^2(Y_s)\right|\dd s\geq\varepsilon\right]\right)\\
		\leq &\PP\left(\left[\varlimsup_{n\to\infty}\int_0^t \left|\sigma^2_n(Y^{(n)}_{s})-\sigma^2(Y_s)\right|\dd s\geq\varepsilon\right]\right).
	\end{aligned}
	\]
	By the almost-sure uniform convergence $Y^{(n)}\to Y$ established above, the random variable $\sup_{n\in\N_+}\sup_{s\in[0,T]}|Y_s^{(n)}|$ is finite almost surely. Hence, for every given $\delta>0$ there exists $M>0$ with $\PP(A)<\delta$, where $A:=\left[\sup_{n\in\N_{+}}\sup_{s\in[0,T]}|Y_s^{(n)}|>M\right]$. On $A^c$ we have $\sup_n\sup_s|Y^{(n)}_s|\leq M$, and hence, uniformly for $|x|\leq M$,
	\[
	|\sigma^2_n(x)-\sigma^2(x)|\leq \sup_{|x|\leq M}|\sigma_n(x)-\sigma(x)|\cdot\sup_{|x|\leq M}|\sigma_n(x)+\sigma(x)|\leq \epsilon_n\cdot 2C(1+M)\xrightarrow[n\to\infty]{}0,
	\]
	while $|\sigma^2(Y^{(n)}_{s})-\sigma^2(Y_s)|\to0$ for every $s$ and is dominated by $2C^2(1+M)^2$. Hence, by the dominated convergence theorem, $\int_0^t|\sigma^2_n(Y^{(n)}_{s})-\sigma^2(Y_s)|\dd s\to0$ on $A^c$ (in particular its upper limit is $0$), so that
	\[
	\left[\varlimsup_{n\to\infty}\int_0^t \left|\sigma^2_n(Y^{(n)}_{s})-\sigma^2(Y_s)\right|\dd s\geq\varepsilon\right]\subseteq A,
	\]
	whose probability is at most $\delta$. Since $\delta$ is arbitrary, the claim follows.
\end{proof}

\begin{lemma}\label{lem:qv}
	For every $t\in[0,T]$, $[Y]_{t}=\int_0^t \sigma^2(Y_s)\dd s$.
\end{lemma}
\begin{proof}
	Since $X^{(n)}$ solves \eqref{eq:trunc_sde} and $Y^{(n)}$ has the same law as $X^{(n)}$, we have $[Y^{(n)}]_t=\int_0^t\sigma^2_n(Y^{(n)}_{s})\dd s$. By Lemma \ref{lem:qvlimit} the right-hand side converges in $L^1$ to $\int_0^t\sigma^2(Y_s)\dd s$, while by Lemma \ref{lem:qv_conv} the left-hand side converges in $L^1$ to $[Y]_t$. Uniqueness of the limit gives $[Y]_{t}=\int_0^t \sigma^2(Y_s)\dd s$.
\end{proof}

Finally, Theorem 7.1' on page 90 of \cite{ikeda1989stochastic} shows immediately that $Y$ is a fundamental solution of \eqref{eq:SDE}.

The main theorem of this section is the following.

\begin{theorem}\label{thm:truncation}
	Let Assumption \ref{ass:taguchi_assumption} hold and  $\{\sigma_n\}$ be a family satisfying (i)--(iii) of Definition \ref{def:trunc}. Then the sequence of solutions $\{X^{(n)}\}$ of the equations \eqref{eq:trunc_sde} converges weakly in $C[0,T]$ to the fundamental solution $X$ of \eqref{eq:SDE}.
\end{theorem}
\begin{proof}
	By Lemma \ref{lem:tightness}, $\{X^{(n)}\}$ is tight, so every subsequence has a convergent sub-subsequence. On the other hand, by Lemma \ref{lem:subseq} it suffices to prove that every such sub-subsequence converges to the fundamental solution of \eqref{eq:SDE}. By Theorem 7.1' on page 90 of \cite{ikeda1989stochastic}, Lemmas \ref{lem:qv} and \ref{lem:mart} show that these sub-subsequences converge to some weak solution of \eqref{eq:SDE}, and Lemma \ref{lem:zeroocc} shows that this weak solution is precisely the fundamental solution. Since the fundamental solution is unique in law, the condition of Lemma \ref{lem:subseq} is verified. Hence the sequence $\{X^{(n)}\}$ converges weakly to the fundamental solution $X$ of \eqref{eq:SDE}.
\end{proof}

\begin{remark}
	The work of this section shows that the approach of \cite{taguchi2019euler} can be carried through in the setting of approximation by continuous equations.
	This may suggest to the reader the idea of designing a numerical scheme along these lines: solve the SDE $\dd X_t=\sigma_n(X_t)\dd W_t$, whose weak solution exists and is unique, directly by the Euler scheme, and the scheme will converge to the fundamental solution provided $n$ is large enough and the step size is fine enough. We have to point out, however, that this idea does not yield the result directly. If $\varepsilon_n$ tends to $0$ too fast while the step size of the Euler scheme is refined too slowly, then the whole numerical scheme may still be locked near the zero of the coefficient instead of converging weakly to the fundamental solution. It seems to us that the work of \cite{tanaka2026selection} is essential here.
\end{remark}

\section{Scaling Limits of Partially Participating Branching Processes}
	
Let $\alpha\in(0,\tfrac12)$, $\sigma>0$, $T>0$. This section studies the scaling limit of the following integer-valued process. Let $\{\zeta_i^{(n)}\}_{n\ge0,\,i\ge1}$ be i.i.d.\ random variables satisfying
\begin{equation}\label{eq:zeta}
\E[\zeta]=0,\qquad \Var(\zeta)=\sigma^2\in(0,\infty),\qquad \E|\zeta|^4<\infty,
\end{equation}
and $\zeta$ is symmetric about $0$ and takes values in $\mathbb Z$. Define
\[
f(z)=\max\bigl(\lfloor|z|^{2\alpha}\rfloor,\,1\bigr),\qquad z\in\mathbb Z,
\]
and the process $\{Z_n\}_{n\ge0}$ (called the partially participating branching process):
\begin{equation}\label{eq:PPBP}
Z_0=N\in\N,\qquad Z_{n+1}=Z_n+\sum_{i=1}^{f(Z_n)}\zeta_i^{(n)},\quad n\ge0.
\end{equation}
For $t\ge0$, define the time-space scaling
\begin{equation}\label{eq:scaling}
\gamma(N)=N^{2-2\alpha},\qquad \Dt=N^{2\alpha-2},\qquad
X_t^{(N)}=\frac{1}{N}Z_{\lfloor\gamma(N)t\rfloor}.
\end{equation}

The degenerate stochastic differential equation
\begin{equation}\label{eq:ppbp_sde}
\dd X_t=\sigma|X_t|^{\alpha}\dd W_t,\qquad X_0=1,
\end{equation}
has non-unique weak solutions (see the Introduction). The goal of this section is to prove:

\begin{theorem}[Main theorem]\label{thm:main}
Under assumption \eqref{eq:zeta}, the sequence $\{X^{(N)}\}$ converges weakly in $(D([0,T]),J_1)$ to $X$, the fundamental solution of \eqref{eq:ppbp_sde}; that is, $X^{(N)}\Rightarrow X$, $X$ satisfies \eqref{eq:ppbp_sde} and
\[
\E\int_0^T\ind_{\{X_s=0\}}\dd s=0.
\]
\end{theorem}

The proof proceeds as follows. Subsections 3.1--3.5 establish the prerequisites: basic properties of the process (martingale property, conditional variance), time scaling, uniform moment estimates ($L^2$ bound, fourth moment, maximal jump tends to zero), tightness (Rebolledo's criterion), and that the limit of a convergent subsequence is a weak solution (martingale problem characterization). Subsections 3.6--3.8 are the core: the discrete Tanaka formula and uniform bounds on crossing overshoot (Subsection 3.6), occupation at zero (Subsection 3.7), and the band occupation estimate (BOL) (Subsection 3.8). Subsection 3.9 gives the Fatou reduction showing that the BOL implies the fundamental-solution property, Subsection 3.10 assembles the main theorem, and Subsection 3.11 presents some applications of the theory developed in this section.

\subsection{Notation and Basic Properties}

We continue to use the notation given at the beginning of this section. Let $\cF_n=\sigma(Z_0,\dots,Z_n)$.

\begin{theorem}[Martingale property]\label{thm:martingale}
$\{Z_n\}$ is an $(\cF_n)$-martingale: $\E[Z_{n+1}\mid\cF_n]=Z_n$ a.s.
\end{theorem}
\begin{proof}
By \eqref{eq:PPBP}, $\E[Z_{n+1}-Z_n\mid\cF_n]=f(Z_n)\E[\zeta]=0$, since $\zeta$ is independent of $\cF_n$.
\end{proof}

\begin{theorem}[Conditional variance]\label{thm:condvar}
For any $n\ge0$, $\Var(Z_{n+1}\mid\cF_n)=\sigma^2 f(Z_n)$ a.s.
\end{theorem}
\begin{proof}
$Z_{n+1}-Z_n$ is the sum of $f(Z_n)$ i.i.d.\ zero-mean variables, whose conditional variance is $f(Z_n)\sigma^2$.
\end{proof}

\begin{lemma}[Fourth-moment expansion within a block]\label{lem:block4}
Let $\xi_1,\dots,\xi_m$ be i.i.d.\ zero-mean random variables with $\E\xi_i^2=\sigma^2$, $\E\xi_i^4=\mu_4<\infty$, and $m\ge1$. Then
\[
\E\Bigl[\Bigl|\sum_{i=1}^m\xi_i\Bigr|^4\Bigr]=m\mu_4+3m(m-1)\sigma^4\le C m^2,
\]
where $C=\mu_4+3\sigma^4$. In particular, for $S_n:=\sum_{i=1}^{f(Z_n)}\zeta_i^{(n)}$ we have $\E[S_n^4\mid\cF_n]\le C f(Z_n)^2$.
\end{lemma}
\begin{proof}
Expanding $\E[(\sum_i\xi_i)^4]=\sum_i\E\xi_i^4+6\sum_{i<j}\E\xi_i^2\E\xi_j^2$: independence and zero mean make all cross terms with odd powers (such as $\E[\xi_i^3\xi_j]$, $\E[\xi_i^2\xi_j\xi_k]$, $\E[\xi_i\xi_j\xi_k\xi_l]$ with indices not paired off) vanish, leaving only $\sum_i\E\xi_i^4=m\mu_4$ and $6\sum_{i<j}\sigma^4=3m(m-1)\sigma^4$. The final inequality follows from conditional expectation and $f\ge1$: $m\mu_4+3m(m-1)\sigma^4\le m^2(\mu_4+3\sigma^4)$.
\end{proof}

\subsection{Time Scaling}

Take $\gamma(N)=N^{2-2\alpha}$ from \eqref{eq:scaling}. The scaled conditional second moment is of the same order as the time increment:

\begin{lemma}[Conditional second moment after scaling]\label{lem:cond2nd}
Let $\Delta X_k^{(N)}=X_{t_{k+1}}^{(N)}-X_{t_k}^{(N)}$ ($t_k=k\Dt$). Then
\[
\E\bigl[(\Delta X_k^{(N)})^2\mid\cF_k\bigr]
=\begin{cases}
\sigma^2|X_{t_k}^{(N)}|^{2\alpha}\Dt+O(N^{-2}), & |X_{t_k}^{(N)}|\ge N^{-1},\\[2pt]
\sigma^2 N^{-2\alpha}\Dt, & |X_{t_k}^{(N)}|<N^{-1}.
\end{cases}
\]
\end{lemma}
\begin{proof}
By Theorem \ref{thm:condvar}, $\E[(\Delta X_k^{(N)})^2\mid\cF_k]=\sigma^2N^{-2}f(NX_{t_k}^{(N)})$. If $|X|\ge N^{-1}$, then $N^{2\alpha}|X|^{2\alpha}\ge1$, so $f(NX)=\lfloor N^{2\alpha}|X|^{2\alpha}\rfloor=N^{2\alpha}|X|^{2\alpha}+O(1)$, hence $N^{-2}f(NX)=|X|^{2\alpha}\Dt+O(N^{-2})$. If $|X|<N^{-1}$, then $f(NX)=1$ and $N^{-2}f(NX)=N^{-2}=N^{-2\alpha}\Dt$.
\end{proof}

\subsection{Uniform Moment Estimates}

\begin{lemma}[Doob's $L^p$ inequality]\label{lem:doob}
Let $\{M_n\}_{n\ge0}$ be a martingale and $p>1$. Then
\[
\E\Bigl[\sup_{0\le k\le n}|M_k|^p\Bigr]\le\Bigl(\frac{p}{p-1}\Bigr)^p\E|M_n|^p.
\]
\end{lemma}

\begin{theorem}[Uniform $L^2$ bound]\label{thm:L2bound}
There exists a constant $C_T^{(a)}$ depending only on $T,\sigma,\alpha$ such that for all $N\ge1$ and $0\le t\le T$:
\[
\E|X_t^{(N)}|^2\le C_T^{(a)}(1+t),\qquad
\E\Bigl[\sup_{0\le t\le T}|X_t^{(N)}|^2\Bigr]\le 4C_T^{(a)}(1+T).
\]
\end{theorem}
\begin{proof}
Let $a_k:=\E Z_k^2$ and $t_k=k\Dt$. By Theorem \ref{thm:condvar}, $a_{k+1}=a_k+\sigma^2\E[f(Z_k)]$. By $f(z)\le|z|^{2\alpha}+1$ and Jensen's inequality ($x\mapsto x^\alpha$ is concave):
\[
\E|Z_k|^{2\alpha}\le(\E Z_k^2)^\alpha=a_k^\alpha,
\]
hence $a_{k+1}\le a_k+\sigma^2(a_k^\alpha+1)$. Let $b_k:=a_k+1$. We claim
\begin{equation}\label{eq:power}
a_k^\alpha+1\le 2^{1-\alpha}b_k^\alpha.
\end{equation}
In fact, the function $h(a)=2^{1-\alpha}(a+1)^\alpha-a^\alpha-1$ satisfies $h(1)=0$, and for $a\ge1$ we have
\[
h'(a)=\alpha\bigl[2^{1-\alpha}(a+1)^{\alpha-1}-a^{\alpha-1}\bigr]
=\alpha a^{\alpha-1}\Bigl[2^{1-\alpha}\Bigl(\frac{a}{a+1}\Bigr)^{1-\alpha}-1\Bigr]\ge0,
\]
since $a/(a+1)\ge\tfrac12$ and $2^{1-\alpha}\ge1$. Hence $h\ge0$ for $a\ge1$ and \eqref{eq:power} holds. Therefore
\[
b_{k+1}\le b_k+2^{1-\alpha}\sigma^2 b_k^\alpha.
\]
Let $c_k:=b_k^{1-\alpha}$. Since $x\mapsto x^{1-\alpha}$ is concave and increasing,
\[
c_{k+1}-c_k=b_{k+1}^{1-\alpha}-b_k^{1-\alpha}\le(1-\alpha)b_k^{-\alpha}(b_{k+1}-b_k)\le(1-\alpha)2^{1-\alpha}\sigma^2.
\]
Summing ($c_0=(N^2+1)^{1-\alpha}\le2^{1-\alpha}N^{2-2\alpha}$, $k=t_k/\Dt=t_kN^{2-2\alpha}$):
\[
c_k\le2^{1-\alpha}N^{2-2\alpha}\bigl(1+\sigma^2(1-\alpha)t_k\bigr),
\]
thus
\[
b_k=c_k^{1/(1-\alpha)}\le2N^2\bigl(1+\sigma^2(1-\alpha)t_k\bigr)^{1/(1-\alpha)}.
\]
By $t_k\le T$ and the inequality $1+\sigma^2(1-\alpha)t_k\le2^\alpha(1+\sigma^2(1-\alpha)T)(1+t_k)$ (verified for $0\le t_k\le T$: $g(t)=2^\alpha(1+cT)(1+t)-(1+ct)$ is linear on $[0,T]$, with $g(0)\ge2^\alpha-1>0$ and $g(T)=(1+cT)(2^\alpha(1+T)-1)>0$, where $c=\sigma^2(1-\alpha)$), we obtain
\[
a_k\le b_k\le C_T^{(a)}N^2(1+t_k),\qquad C_T^{(a)}:=2^{1+\alpha/(1-\alpha)}\bigl(1+\sigma^2(1-\alpha)T\bigr)^{1/(1-\alpha)}(1+T)^{\alpha/(1-\alpha)}.
\]
From $a_0=N^2$ and the monotonicity of $a_k$ we get $a_k\ge N^2$. Finally, applying Lemma \ref{lem:doob} ($p=2$) to the martingale $M_k=Z_k$:
\[
\E\Bigl[\sup_{0\le t\le T}|X_t^{(N)}|^2\Bigr]=N^{-2}\E\Bigl[\sup_{k\le\gamma T}|Z_k|^2\Bigr]\le4N^{-2}\E Z_K^2\le4C_T^{(a)}(1+T),
\]
where $K=\lfloor\gamma(N)T\rfloor$ and $\E Z_K^2=a_K\le C_T^{(a)}N^2(1+T)$.
\end{proof}

\begin{theorem}[Uniform fourth moment]\label{thm:fourth}
There exists a constant $C_4$ depending only on $T,\sigma,\alpha,\zeta$ such that for all $N\ge1$ and $k\le K$:
\[
\E|X_k^{(N)}|^4\le C_4,\qquad \E\Bigl[\sup_{k\le K}|X_k^{(N)}|^4\Bigr]\le C,
\]
and
\[
\sum_{k<K}\E\bigl[(\Delta X_k^{(N)})^4\bigr]\le C\,T\,N^{2\alpha-2}\to0.
\]
\end{theorem}
\begin{proof}
Let $M_k:=X_k^{(N)}-1$, $d_j:=\Delta X_j^{(N)}$ ($j\ge1$), and $m_k:=\E M_k^4$ ($m_0=0$). Then $d_{j+1}$ is an $\cF_{j+1}$-measurable martingale difference ($\E[d_{j+1}\mid\cF_j]=0$). Expanding $(M_k+d_{k+1})^4$ binomially and taking conditional expectation:
\[
\E[M_{k+1}^4\mid\cF_k]=M_k^4+4\E[M_k^3d_{k+1}\mid\cF_k]+6\E[M_k^2d_{k+1}^2\mid\cF_k]+4\E[M_kd_{k+1}^3\mid\cF_k]+\E[d_{k+1}^4\mid\cF_k].
\]
Two cross terms vanish: $\E[M_k^3d_{k+1}\mid\cF_k]=M_k^3\E[d_{k+1}\mid\cF_k]=0$ (since $M_k\in\cF_k$); by symmetry of $\zeta$, $d_{k+1}$ is conditionally symmetric given $\cF_k$, hence $\E[d_{k+1}^3\mid\cF_k]=0$ and $\E[M_kd_{k+1}^3\mid\cF_k]=0$. Letting $a_{k+1}:=\E[d_{k+1}^2\mid\cF_k]=\sigma^2f(Z_k)N^{-2}\in\cF_k$, we obtain the recursion
\[
m_{k+1}=m_k+6\E[M_k^2a_{k+1}]+\E[d_{k+1}^4].
\]
By Lemma \ref{lem:block4} and $f(z)\le|z|^{2\alpha}+1$: $\E[d_{k+1}^4\mid\cF_k]\le CN^{-4}f(Z_k)^2\le C(N^{4\alpha-4}|X_k|^{4\alpha}+N^{-4})$, hence $\E[d_{k+1}^4]\le CN^{4\alpha-4}=C\Dt^2$ (using $\E|X_k|^{4\alpha}\le(\E X_k^2)^{2\alpha}\le C$, Lyapunov, $4\alpha<2$). On the other hand $a_{k+1}\le\sigma^2(2|X_k|^{2\alpha}\Dt+N^{-2})$, so by Cauchy--Schwarz and Lyapunov:
\[
\E[M_k^2a_{k+1}]\le2\sigma^2\Dt\,\E\bigl[M_k^2|X_k|^{2\alpha}\bigr]+\sigma^2N^{-2}\E M_k^2
\le2\sigma^2\Dt\,m_k^{1/2}C_1^{\alpha}+\sigma^2C'N^{-2}\le C\Dt\,m_k^{1/2}+C\Dt,
\]
(where $C_1$ is the uniform bound on $\sup_k\E|X_k|^2$, $\E M_k^2\le C$, and $N^{-2}\le\Dt$). Hence
\[
m_{k+1}\le m_k+C\Dt\,m_k^{1/2}+C\Dt.
\]
$m_k$ is monotonically non-decreasing; iterating and summing ($m_0=0$, $\sum_{k<K}\Dt\le T$) gives $m_K\le CT(1+m_K^{1/2})$, and solving the quadratic inequality gives $m_K\le C(1+T)^2$. The same holds for general $k\le K$. From $|X_k^{(N)}|^4=|M_k+1|^4\le2^3(m_k+1)$ we get $\E|X_k^{(N)}|^4\le C_4$; the supremum version follows from Doob's $L^4$ maximal inequality ($|X_k|\le|M_k|+1$); the last formula follows by summing $\E[d_{k+1}^4]\le C\Dt^2$.
\end{proof}

\begin{theorem}[Maximal jump tends to zero]\label{thm:maxjump}
$\max_{0\le k\le\gamma(N)T}|\Delta X_k^{(N)}|\xrightarrow{\PP}0$ ($N\to\infty$).
\end{theorem}
\begin{proof}
Let $J_N(k)=N^{-1}|\sum_{i=1}^{f(Z_k)}\zeta_i^{(k)}|$. By Lemma \ref{lem:block4} and Chebyshev's inequality:
\[
\PP(J_N(k)>\varepsilon)\le\varepsilon^{-4}\E[J_N(k)^4]=\varepsilon^{-4}N^{-4}\E\Bigl[\E\Bigl[\Bigl|\sum_{i=1}^{f(Z_k)}\zeta_i^{(k)}\Bigr|^4\Bigm|\cF_k\Bigr]\Bigr]
\le\varepsilon^{-4}N^{-4}C\E[f(Z_k)^2].
\]
By $f(z)\le|z|^{2\alpha}+1$, Jensen, and Theorem \ref{thm:L2bound}: $\E[f(Z_k)^2]\le C(1+\E|Z_k|^{4\alpha})\le C(1+N^{4\alpha})\le CN^{4\alpha}$ ($4\alpha<2$). Hence $\PP(J_N(k)>\varepsilon)\le C\varepsilon^{-4}N^{4\alpha-4}$, and taking the union over $k$ ($k\le\gamma T$):
\[
\PP\Bigl(\max_{k\le\gamma T}J_N(k)>\varepsilon\Bigr)\le\gamma(N)T\cdot C\varepsilon^{-4}N^{4\alpha-4}=CT\varepsilon^{-4}N^{2\alpha-2}\to0.\qedhere
\]
\end{proof}

\subsection{Tightness}

\begin{proposition}[Rebolledo's tightness criterion]\label{prop:rebolledo}
Let $\{X_n\}$ be a sequence of stochastic processes with paths in $D([0,\infty))$, adapted to the filtration $\mathbb F_n$. If:
\begin{enumerate}
\item[(1)] for any $N_0\in\N$ and $\eta>0$ there exists $a>0$ such that $\sup_n\PP(\sup_{t\in[0,N_0]}|X_n(t)|>a)<\eta$;
\item[(2)] for any $N_0\in\N$ and $\varepsilon,\eta>0$ there exist $\delta>0$ and $n_0$ such that for any $\mathbb F_n$-stopping time $T_n\le N_0$,
\[
\sup_{n>n_0}\PP\Bigl(\sup_{T_n\le s<T_n+\delta,\,s\in[0,N_0]}|X_n(s)-X_n(T_n)|>\varepsilon\Bigr)<\eta,
\]
\end{enumerate}
then $\{X_n\}$ is tight in the Skorokhod topology on $D([0,\infty])$.
\end{proposition}
\begin{proof}
See Rebolledo \cite{rebolledo1980}, Proposition III.1.
\end{proof}

We extend $X^{(N)}$ constantly to $[0,\infty)$ for $t>T$; the restriction to $[0,T]$ preserves tightness, so we take $N_0=T$ below.

\begin{theorem}[Tightness of the scaled PPBP]\label{thm:tight}
Under assumption \eqref{eq:zeta}, $\{X^{(N)}\}$ is tight in $(D([0,T]),J_1)$.
\end{theorem}
\begin{proof}
\textbf{Condition (1)}. By Theorem \ref{thm:L2bound}, $\sup_N\E[\sup_{t\le T}|X_t^{(N)}|^2]\le C(T,\sigma)$; Chebyshev's inequality gives $\PP(\sup_{t\le T}|X_t^{(N)}|>a)\le C(T,\sigma)/a^2$, so taking $a$ large enough suffices.

\textbf{Condition (2)}. Fix an arbitrary stopping time $T_N\le T$ and write $K:=\lfloor\gamma(N)T\rfloor$. First reduce to lattice-valued stopping times. Put
\[
\rho_N:=\lceil T_N/\Dt\rceil\Dt,\qquad J_N:=\max_{0\le k\le\gamma(N)T}|\Delta X_k^{(N)}|.
\]
If $\rho_N>T$, then $T_N$ and every $s\in[T_N,T]$ lie in $[t_K,T]$, so $X_s^{(N)}=X_{T_N}^{(N)}$ and there is nothing to prove. If $\rho_N\le T$, then $X^{(N)}_s=X^{(N)}_{T_N}$ for $T_N\le s<\rho_N$, and
\[
\bigl|X_{\rho_N}^{(N)}-X_{T_N}^{(N)}\bigr|\le J_N,\qquad
\sup_{T_N\le s\le T_N+\delta}\bigl|X_s^{(N)}-X_{T_N}^{(N)}\bigr|
\le J_N+\sup_{\rho_N\le s\le\rho_N+\delta}\bigl|X_s^{(N)}-X_{\rho_N}^{(N)}\bigr|.
\]
Here $\rho_N$ is again a stopping time (for $t\ge0$, $\{\rho_N\le t\}=\{T_N\le\lfloor t/\Dt\rfloor\Dt\}$). Since $X^{(N)}$ is constant after $T$, it is therefore enough to prove the required probability bound, with threshold $\varepsilon/2$, for lattice-valued stopping times; the extra term $J_N$ is controlled by Theorem~\ref{thm:maxjump}.

Take now $T_N=t_{k_0}$ with $0\le k_0\le K$, and put $m:=\lfloor\delta/\Dt\rfloor$ and $\bar m:=\min\{m,K-k_0\}$. Because the process is constant after $T$,
\begin{equation}
X^{(N)}_{T_N+\delta}-X^{(N)}_{T_N}=N^{-1}\sum_{j=0}^{\bar m-1}\Delta Z_{k_0+j}.
\end{equation}

We first establish the martingale property at stopping times. For $0\le j<\bar m$, $\tau_j:=k_0+j$ is a stopping time and $\Delta Z_{\tau_j}=Z_{\tau_j+1}-Z_{\tau_j}$.

\begin{lemma}[Martingale property under stopping-time shifts]\label{lem:stopped}
For any $A\in\cF_{\tau_j}$: $\E[\ind_A(Z_{\tau_j+1}-Z_{\tau_j})]=0$ and $\E[\ind_A(Z_{\tau_j+1}-Z_{\tau_j})^2]=\E[\ind_A\sigma^2f(Z_{\tau_j})]$. That is,
\[
\E[\Delta Z_{\tau_j}\mid\cF_{\tau_j}]=0,\qquad
\E[(\Delta Z_{\tau_j})^2\mid\cF_{\tau_j}]=\sigma^2f(Z_{\tau_j}).
\]
\end{lemma}
\begin{proof}
For $A\in\cF_{\tau_j}$, $A\cap\{\tau_j=n\}\in\cF_n$ (by the definition of the stopping-time $\sigma$-field; the event $\{\tau_j\le n\}$ is compatible with $\cF_n$). Since $\tau_j$ is bounded ($\tau_j\le\gamma T+m+1$, see below) and $\E|Z_n|\le CN$ (Theorem \ref{thm:L2bound}), interchanging the finite sum and the expectation gives:
\[
\E[\ind_A Z_{\tau_j+1}]=\sum_{n}\E[\ind_{A\cap\{\tau_j+1=n\}}Z_n]
=\sum_{n}\E[\ind_{A\cap\{\tau_j+1=n\}}\E[Z_n\mid\cF_{n-1}]]
=\sum_{n}\E[\ind_{A\cap\{\tau_j+1=n\}}Z_{n-1}]=\E[\ind_A Z_{\tau_j}],
\]
The second identity is similar:
\[
\E[\ind_A(Z_{\tau_j+1}-Z_{\tau_j})^2]=\sum_n\E[\ind_{A\cap\{\tau_j=n\}}(Z_{n+1}-Z_n)^2]
=\sum_n\E[\ind_{A\cap\{\tau_j=n\}}\sigma^2f(Z_n)]=\E[\ind_A\sigma^2f(Z_{\tau_j})].\qedhere
\]
\end{proof}

By Lemma \ref{lem:stopped}, the cross terms $\E[\Delta Z_{k_0+i}\Delta Z_{k_0+j}]=\E[\Delta Z_{k_0+i}\E[\Delta Z_{\tau_j}\mid\cF_{\tau_j}]]=0$ (for $i<j$, $\Delta Z_{k_0+i}\in\cF_{\tau_i+1}\subseteq\cF_{\tau_j}$), hence
\begin{equation}\label{eq:moment}
\E\Bigl[\bigl(X^{(N)}_{T_N+\delta}-X^{(N)}_{T_N}\bigr)^2\Bigr]
=N^{-2}\sum_{j=0}^{\bar m-1}\E[\Delta Z_{k_0+j}^2]
=\sigma^2\E\Bigl[\sum_{k=k_0}^{k_0+\bar m-1}N^{-2}f(Z_k)\Bigr].
\end{equation}

We now estimate $N^{-2}f(Nx)$ by regions. If $|x|\ge N^{-1}$, then $f(Nx)=\lfloor N^{2\alpha}|x|^{2\alpha}\rfloor\le N^{2\alpha}|x|^{2\alpha}$, so $N^{-2}f(Nx)\le|x|^{2\alpha}\Dt$; if $|x|<N^{-1}$, then $f(Nx)=1$ and $N^{-2}f(Nx)=N^{-2\alpha}\Dt$. Therefore
\[
N^{-2}f(Z_k)\le|X_{t_k}^{(N)}|^{2\alpha}\Dt+N^{-2\alpha}\Dt\,\ind_{\{|X_{t_k}^{(N)}|<N^{-1}\}}.
\]
Substituting into \eqref{eq:moment}, the first term satisfies
\[
\sum_{k=k_0}^{k_0+\bar m-1}|X_{t_k}^{(N)}|^{2\alpha}\Dt
=\int_{T_N}^{t_{k_0+\bar m}}|X_s^{(N)}|^{2\alpha}\dd s
\le\int_{T_N}^{T_N+\delta}|X_s^{(N)}|^{2\alpha}\dd s,
\]
where we used $t_{k_0+\bar m}\le T_N+\delta$ and nonnegativity. Moreover, since $|x|^{2\alpha}\le1+|x|^2$,
\[
\int_{T_N}^{T_N+\delta}|X_s^{(N)}|^{2\alpha}\dd s
\le\delta+\int_{T_N}^{T_N+\delta}|X_s^{(N)}|^2\dd s
\le\delta\Bigl(1+\sup_{r\le T}|X_r^{(N)}|^2\Bigr).
\]
Taking expectations and using Theorem \ref{thm:L2bound} gives the upper bound $\delta(1+C(T,\sigma))$. The second term: at most $\bar m\le m$ terms, each $N^{-2\alpha}\Dt=N^{-2}$, hence $\le N^{-2}m\le\delta N^{-2\alpha}$. Combining: there exists $N_0(\delta)$ such that for $N\ge N_0$ and every lattice-valued stopping time $T_N\le T$,
\begin{equation}\label{eq:2ndmoment}
\E\Bigl[\bigl(X^{(N)}_{T_N+\delta}-X^{(N)}_{T_N}\bigr)^2\Bigr]\le2\sigma^2(1+C(T,\sigma))\,\delta.
\end{equation}
By Doob's $L^2$ maximal inequality applied to the martingale $M_j:=Z_{(k_0+j)\wedge K}-Z_{k_0}$ (the shifted martingale property up to the stopping time $K$ is guaranteed by Lemma \ref{lem:stopped}):
\[
\E\Bigl[\sup_{T_N\le t\le T_N+\delta}\bigl|X_t^{(N)}-X_{T_N}^{(N)}\bigr|^2\Bigr]\le4\E\Bigl[\bigl(X^{(N)}_{T_N+\delta}-X^{(N)}_{T_N}\bigr)^2\Bigr]\le8\sigma^2(1+C(T,\sigma))\,\delta.
\]
For $\varepsilon,\eta>0$, take $\delta=\varepsilon^2\eta/(64\sigma^2(1+C(T,\sigma)))$; Chebyshev's inequality gives
\[
\PP\Bigl(\sup_{T_N\le s<T_N+\delta}|X_s^{(N)}-X_{T_N}^{(N)}|>\frac{\varepsilon}{2}\Bigr)\le\frac{\eta}{2}
\]
for all $N\ge N_0(\delta)$ and every lattice-valued stopping time $T_N\le T$. By Theorem~\ref{thm:maxjump}, choose $N_1\ge N_0(\delta)$ so that $\PP(J_N>\varepsilon/2)<\eta/2$ for all $N\ge N_1$. The reduction at the beginning of the proof then gives, for $N\ge N_1$ and every stopping time $T_N\le T$,
\[
\PP\Bigl(\sup_{T_N\le s\le T_N+\delta}|X_s^{(N)}-X_{T_N}^{(N)}|>\varepsilon\Bigr)\le \frac{\eta}{2}+\frac{\eta}{2}=\eta,
\]
where the process is taken at its constant extension after $T$. Condition (2) is satisfied, and Proposition \ref{prop:rebolledo} yields tightness.
\end{proof}

\subsection{Weak Solutions as Limits of Convergent Subsequences}

\begin{lemma}[Continuous limit and uniform convergence]\label{lem:contlimit}
Let $x_n\to x$ in $(D([0,T]),J_1)$ with $\sup_{t\in[0,T]}|\Delta x_n(t)|\to0$. Then $x$ is continuous and $x_n$ converges uniformly to $x$.
\end{lemma}
\begin{proof}
$J_1$-convergence preserves jumps (along the time changes $\lambda_n\to\mathrm{id}$, $\Delta x_n(\lambda_n(t))\to\Delta x(t)$), hence $\sup_t|\Delta x(t)|\le\liminf_n\sup_t|\Delta x_n(t)|=0$ and $x$ is continuous; when the limit is continuous, $J_1$-convergence is equivalent to uniform convergence (Billingsley \cite{Billingsley1999Convergence}, Section 12).
\end{proof}

\begin{lemma}[Martingale problem characterization]\label{lem:martprob}
Let $X^{(N)}\Rightarrow X$ in $(D([0,T]),J_1)$, let $\mathscr A$ be an operator on $C_c^2(\R)$ such that $\mathscr Ag$ is continuous and bounded for each $g\in C_c^2$. If for each $g\in C_c^2$, $0\le s<t\le T$, and bounded continuous cylinder function $\Phi(x)=\prod_{i=1}^r h_i(x(u_i))$ ($0\le u_1<\cdots<u_r\le s$, $h_i\in C_b(\R)$) we have
\[
\E\Bigl[\Phi(X^{(N)})\Bigl(g(X_t^{(N)})-g(X_s^{(N)})-\int_s^t\mathscr Ag(X_u^{(N)})\dd u\Bigr)\Bigr]\to0,
\]
then $X$ is an $\mathscr A$-martingale problem solution: for each $g\in C_c^2$, $M_t^g:=g(X_t)-g(X_0)-\int_0^t\mathscr Ag(X_u)\dd u$ is an $(\cF_t^X)$-martingale.
\end{lemma}
\begin{proof}
See Ethier--Kurtz \cite{EK}, Theorem 4.5.1 (it suffices for the asymptotic martingale condition to hold on cylinder functions; the monotone class theorem extends it to all bounded $\cF_s^X$-measurable functions).
\end{proof}

\begin{lemma}[Equivalence of the martingale problem and weak solutions]\label{lem:mart2weak}
Let $b:\R\to\R$ be continuous with $|b(x)|\le K(1+|x|)$, and let $X$ be an $\mathscr A$-martingale problem solution ($\mathscr Ag=\tfrac12b^2g''$). Then there exist an extension of the probability space and a Brownian motion $B$ on it such that $\dd X_t=b(X_t)\dd B_t$, i.e., $X$ is a weak solution.
\end{lemma}
\begin{proof}
See Karatzas--Shreve \cite{KS}, Theorem 5.4.11.
\end{proof}

\begin{theorem}[The limit of a convergent subsequence is a weak solution]\label{thm:weak}
Under assumption \eqref{eq:zeta}, if $X^{(N_k)}\Rightarrow X$ in $(D([0,T]),J_1)$, then $X$ is a weak solution of \eqref{eq:ppbp_sde} on $[0,T]$ (realized on an extension of the probability space if necessary), and $X_0=1$.
\end{theorem}
\begin{proof}
Let $g\in C_c^2$ and $\mathscr Ag(x)=\tfrac{\sigma^2}{2}|x|^{2\alpha}g''(x)$ (continuous and bounded). Fix $0\le s<t\le T$ and the cylinder function $\Phi$, and set $p_N=\lfloor\gamma s\rfloor$, $q_N=\lfloor\gamma t\rfloor$.

\textbf{Step 1: discrete Taylor.} Let $\Delta X_k^{(N)}=X_{t_{k+1}}^{(N)}-X_{t_k}^{(N)}$. By Taylor's formula (adding and subtracting a term):
\[
\Delta g_k^{(N)}:=g(X_{t_{k+1}}^{(N)})-g(X_{t_k}^{(N)})
=g'(X_{t_k})\Delta X_k+\tfrac12g''(X_{t_k})(\Delta X_k)^2+\tfrac12\bigl(g''(\xi_k)-g''(X_{t_k})\bigr)(\Delta X_k)^2,
\]
where $\xi_k$ lies between $X_{t_k}$ and $X_{t_{k+1}}$. Taking conditional expectation, the first-order term vanishes (martingale property):
\[
\E[\Delta g_k^{(N)}\mid\cF_k]=\tfrac12g''(X_{t_k})\E[(\Delta X_k)^2\mid\cF_k]+r_k^{(N)},\qquad
r_k^{(N)}=\tfrac12\E\bigl[(g''(\xi_k)-g''(X_{t_k}))(\Delta X_k)^2\mid\cF_k\bigr].
\]
By Lemma \ref{lem:cond2nd}, $\bigl|\E[\Delta g_k\mid\cF_k]-\mathscr Ag(X_{t_k})\Dt\bigr|\le C_g\bigl(N^{-2}+N^{-2\alpha}\Dt\,\ind_{\{|X_{t_k}|<N^{-1}\}}\bigr)+|r_k^{(N)}|$. Summing:
\[
\sum_{k=p_N}^{q_N-1}\bigl(N^{-2}+N^{-2\alpha}\Dt\,\ind_{\{|X_{t_k}|<N^{-1}\}}\bigr)\le\gamma T\bigl(N^{-2}+N^{-2\alpha}\Dt\bigr)=2TN^{-2\alpha}\to0.
\]
Remainder: let $\omega_{g''}$ be the modulus of continuity of $g''$ and $\delta_N:=\max_{p_N\le k<q_N}|\Delta X_k^{(N)}|$. By Cauchy--Schwarz and Theorems \ref{thm:fourth}, \ref{thm:maxjump}:
\[
\sum_k\E|r_k^{(N)}|\le\tfrac12\sum_k\E\bigl[\omega_{g''}(|\Delta X_k|)(\Delta X_k)^2\bigr]
\le\tfrac12\E[\omega_{g''}(\delta_N)^2]^{1/2}\sum_k\E[(\Delta X_k)^4]^{1/2}
\le\tfrac12\E[\omega_{g''}(\delta_N)^2]^{1/2}\cdot C T,
\]
the sum $\sum_k$ has at most $\gamma T$ terms, $\E[(\Delta X_k)^4]^{1/2}\le CN^{2\alpha-2}$ (Theorem \ref{thm:fourth}), and $\gamma(N)\cdot N^{2\alpha-2}=1$; $\delta_N\to0$ in probability (Theorem \ref{thm:maxjump}) together with the bounded continuity of $\omega_{g''}$ gives $\E[\omega_{g''}(\delta_N)^2]\to0$ (dominated convergence). Hence
\begin{equation}\label{eq:key}
\E\Bigl[\sum_{k=p_N}^{q_N-1}\Bigl|\E[\Delta g_k^{(N)}\mid\cF_k]-\mathscr Ag(X_{t_k}^{(N)})\Dt\Bigr|\Bigr]\to0.
\end{equation}

\textbf{Step 2: asymptotic martingale.} $\Phi(X^{(N)})$ is $\cF_{p_N}^{(N)}$-measurable, so by the tower property and \eqref{eq:key}:
\[
\Bigl|\E\Bigl[\Phi(X^{(N)})\sum_{k=p_N}^{q_N-1}\bigl(\Delta g_k^{(N)}-\mathscr Ag(X_{t_k}^{(N)})\Dt\bigr)\Bigr]\Bigr|
\le\|\Phi\|_\infty\E\Bigl[\sum_{k=p_N}^{q_N-1}\Bigl|\E[\Delta g_k^{(N)}\mid\cF_k]-\mathscr Ag(X_{t_k}^{(N)})\Dt\Bigr|\Bigr]\to0.
\]
Also $\sum_{k=p_N}^{q_N-1}\mathscr Ag(X_{t_k})\Dt=\int_{t_{p_N}}^{t_{q_N}}\mathscr Ag(X_u^{(N)})\dd u$, and the endpoint errors $|t_{p_N}-s|,|t_{q_N}-t|<\Dt$ give
\[
\Bigl|\sum_{k=p_N}^{q_N-1}\mathscr Ag(X_{t_k})\Dt-\int_s^t\mathscr Ag(X_u^{(N)})\dd u\Bigr|\le2\Dt\|\mathscr Ag\|_\infty\to0.
\]
Hence $\E[\Phi(X^{(N)})(g(X_t^{(N)})-g(X_s^{(N)})-\int_s^t\mathscr Ag(X_u^{(N)})\dd u)]\to0$. Taking the Skorokhod representation $\tilde X^{(N_k)}\to\tilde X$ (a.s.\ uniformly, by Lemma \ref{lem:contlimit}), the bounded convergence theorem gives $\E[\Phi(X)(g(X_t)-g(X_s)-\int_s^t\mathscr Ag(X_u)\dd u)]=0$. By Lemma \ref{lem:martprob}, $X$ is an $\mathscr A$-martingale problem solution.

\textbf{Step 3: from the martingale problem to a weak solution.} The coefficient $b(x)=\sigma|x|^{\alpha}$ is continuous and $|b(x)|=\sigma|x|^{\alpha}\le\sigma(1+|x|)$ (since $|x|^{\alpha}\le1+|x|$), so by Lemma \ref{lem:mart2weak}, $X$ is a weak solution of $\dd X_t=\sigma|X_t|^{\alpha}\dd B_t$. Finally, the identity $X_0^{(N_k)}=1$ gives $X_0=1$ a.s.
\end{proof}

\subsection{The Discrete Tanaka Formula and Uniform Bounds on Crossing Overshoot}

This section provides the basic tools for accounting for the discrete-side overshoot. Let $C_1$ be the uniform $L^2$ bound constant: $\sup_N\E|X_K^{(N)}|^2\le C_1$ (by Theorem \ref{thm:L2bound}, we may take $C_1=C_T^{(a)}(1+T)$).

\begin{lemma}[Discrete Tanaka]\label{lem:tanaka}
Let $Z$ be a $\mathbb Z$-valued martingale with $\E|Z_K|<\infty$ and $a\ge0$. Then
\[
\E\Bigl[\sum_{k<K}(Z_{k+1}-a)^+\ind_{\{Z_k<a\}}\Bigr]\le\tfrac12\bigl(\E|Z_K-a|-|Z_0-a|\bigr)
\]
and
\[
\E\Bigl[\sum_{k<K}(a-Z_{k+1})^+\ind_{\{Z_k\ge a\}}\Bigr]\le\tfrac12\bigl(\E|Z_K-a|-|Z_0-a|\bigr).
\]
\end{lemma}
\begin{proof}
The pointwise identity (verified directly in four cases):
\[
|Z_{k+1}-a|=|Z_k-a|+(Z_{k+1}-Z_k)\bigl(1-2\ind_{\{Z_k<a\}}\bigr)
+2(Z_{k+1}-a)^+\ind_{\{Z_k<a\}}
+2(a-Z_{k+1})^+\ind_{\{Z_k\ge a\}}.
\]
Taking conditional expectation ($\E[Z_{k+1}-Z_k\mid\cF_k]=0$, $\ind_{\{Z_k<a\}}\in\cF_k$), then summing, taking expectation, and discarding the two nonnegative terms gives the result.
\end{proof}

\begin{lemma}[Uniform bound on crossing overshoot]\label{lem:overshoot}
Let $1\le a\le N$ be an integer and $C_0:=\sqrt{C_1}+2$. Then for the PPBP martingale $Z$:
\begin{align}
\text{(i)}\quad&\E\Bigl[\sum_{k<K}(|Z_{k+1}|-a)^+\ind_{\{|Z_k|<a\}}\Bigr]\le2C_0N,\\
\text{(ii)}\quad&\E\Bigl[\sum_{k<K}(a-|Z_{k+1}|)^+\ind_{\{|Z_k|\ge a\}}\Bigr]\le2C_0N,\\
\text{(iii)}\quad&\E\bigl[\#\{k<K:\ |Z_k|<a\le|Z_{k+1}|\}\bigr]\le2C_0N+1.
\end{align}
\end{lemma}
\begin{proof}
First note two basic bounds ($|Z_0|=N$, $\E|Z_K|\le N\sqrt{C_1}$):
\begin{align}
\tfrac12\bigl(\E|Z_K-a|-|Z_0-a|\bigr)&\le\tfrac12\bigl(N\sqrt{C_1}+a-(N-a)\bigr)=\tfrac12N(\sqrt{C_1}-1)+a\le\tfrac12N(\sqrt{C_1}+1)\le C_0N,\\
\tfrac12\bigl(\E|-Z_K-a|-|-Z_0-a|\bigr)&=\tfrac12\bigl(\E|Z_K+a|-(N+a)\bigr)\le\tfrac12N(\sqrt{C_1}-1)\le C_0N,
\end{align}

Pointwise: $(|z|-a)^+\le(z-a)^++(-z-a)^+$ and $\ind_{\{|Z_k|<a\}}\le\ind_{\{Z_k<a\}}$, $\ind_{\{Z_k>-a\}}$, hence
\[
\sum_k(|Z_{k+1}|-a)^+\ind_{\{|Z_k|<a\}}
\le\sum_k(Z_{k+1}-a)^+\ind_{\{Z_k<a\}}+\sum_k(-Z_{k+1}-a)^+\ind_{\{Z_k>-a\}},
\]
The two terms are bounded, respectively, via Lemma \ref{lem:tanaka} (for the martingales $Z$ and $-Z$ at level $a$) and the two basic bounds; each is $\le C_0N$, so the total is $\le 2C_0N$.

By $\ind_{\{|Z_k|\ge a\}}=\ind_{\{Z_k\ge a\}}+\ind_{\{Z_k\le-a\}}$ (mutually exclusive) and $(a-|z|)^+\le(a-z)^+$, $(a-|z|)^+\le(z+a)^+$ (both hold for all $z$, since $a-|z|\le a-z$, $a-|z|\le a+z$, and $(\cdot)^+$ is order-preserving):
\[
\sum_k(a-|Z_{k+1}|)^+\ind_{\{|Z_k|\ge a\}}
\le\sum_k(a-Z_{k+1})^+\ind_{\{Z_k\ge a\}}+\sum_k(Z_{k+1}+a)^+\ind_{\{Z_k\le-a\}},
\]
The two terms are bounded respectively by the second identity of Lemma \ref{lem:tanaka} (for $Z$ and $-Z$), each $\le C_0N$.

Let $U,D$ be the numbers of $0\to1$ and $1\to0$ transitions of the binary sequence $\{\ind_{\{|Z_k|\ge a\}}\}$. The transitions alternate, and $|Z_0|=N\ge a$ (the sequence starts at $1$), so $U\le D+1$. Each down-crossing step satisfies $|Z_{k+1}|\le a-1$ (integer-valued), hence $\ind_{\{\text{down-crossing}\}}\le(a-|Z_{k+1}|)^+\ind_{\{|Z_k|\ge a\}}$ ($a-|Z_{k+1}|\ge1$), and by (ii) $\E[D]\le2C_0N$, $\E[U]\le2C_0N+1$.
\end{proof}

\subsection{Occupation at Zero}

\begin{lemma}[Bound on the sum of zero visits]\label{lem:sumzero}
Let $\rho:=\PP(\zeta\ne0)>0$ (since $\sigma^2>0$). There exists $C=C(\sigma,\zeta)$ such that for all $N\ge1$:
\[
\sum_{k<K}\PP(Z_k=0)\le\frac{2C_0N+1}{\rho}\le CN,\qquad K=\lfloor\gamma(N)T\rfloor.
\]
\end{lemma}
\begin{proof}
We split the zero visits into ``steps leaving zero'' and ``steps staying at zero'' (mutually exclusive and exhaustive):
\[
\sum_{k<K}\PP(Z_k=0)=\sum_{k<K}\PP(Z_k=0,\,Z_{k+1}\ne0)+\sum_{k<K}\PP(Z_k=0,\,Z_{k+1}=0).
\]
First term: since $Z$ is integer-valued, $\{Z_k=0,\,Z_{k+1}\ne0\}=\{|Z_k|<1\le|Z_{k+1}|\}$, so by Lemma \ref{lem:overshoot}(iii) (with $a=1$):
\[
\sum_{k<K}\PP(Z_k=0,\,Z_{k+1}\ne0)\le\E\bigl[\#\{k<K:\ |Z_k|<1\le|Z_{k+1}|\}\bigr]\le2C_0N+1.
\]
Second term: when $Z_k=0$ we have $f(0)=1$, so $Z_{k+1}=\zeta$ is independent of $\cF_k$, and $\PP(Z_{k+1}=0\mid\cF_k)=\PP(\zeta=0)=1-\rho$ (on $\{Z_k=0\}$):
\[
\sum_{k<K}\PP(Z_k=0,\,Z_{k+1}=0)=\sum_{k<K}\E\bigl[\ind_{\{Z_k=0\}}\PP(Z_{k+1}=0\mid\cF_k)\bigr]=(1-\rho)\sum_{k<K}\PP(Z_k=0).
\]
Combining and rearranging: $\rho\sum_{k<K}\PP(Z_k=0)\le2C_0N+1$.
\end{proof}

\begin{theorem}[Occupation at zero tends to zero]\label{thm:zeroocc}
$\E\int_0^T\ind_{\{X_s^{(N)}=0\}}\dd s\le CN^{2\alpha-1}\to0$.
\end{theorem}
\begin{proof}
$X^{(N)}$ is piecewise constant (equal to $Z_k/N$ on $[t_k,t_{k+1})$), and $X_s^{(N)}=0\iff Z_{\lfloor\gamma s\rfloor}=0$, hence
\[
\E\int_0^T\ind_{\{X_s^{(N)}=0\}}\dd s=\Dt\sum_{k<K}\PP(Z_k=0)+O(\Dt)
\le\Dt\cdot CN+O(\Dt)=CN^{2\alpha-1}+o(1),
\]
The last step uses Lemma \ref{lem:sumzero}.
\end{proof}

\subsection{Band Occupation Estimate (BOL)}

This section proves the core discrete-side estimate. For $\varepsilon>0$, let
\[
\mathrm{occ}_N(\varepsilon):=\E\int_0^T\ind_{\{|X_s^{(N)}|<\varepsilon\}}\dd s,\qquad
\mathrm{occ}_N^{\mathrm{nz}}(\varepsilon):=\E\int_0^T\ind_{\{0<|X_s^{(N)}|<\varepsilon\}}\dd s.
\]

\subsubsection{Lyapunov Drift Lower Bound}

Let $p:=2-2\alpha\in(1,2)$ and $g(x):=|x|^p$.

\begin{lemma}[Drift lower bound]\label{lem:drift}
There exists a constant $c>0$ (depending only on $\alpha,\sigma,\zeta$) such that for all $N\ge1$ and $k<K$, on $\{Z_k\ne0\}$,
\[
\E\bigl[g(X_{k+1}^{(N)})-g(X_k^{(N)})\mid\cF_k\bigr]\ge c\,\Dt.
\]
\end{lemma}
\begin{proof}
Let $\varepsilon_0:=\operatorname{sgn}(Z_k)$, $j:=|Z_k|\ge1$, $m:=f(Z_k)=f(j)\ge1$, and $S:=\sum_{i=1}^{m}\zeta_i^{(k)}$. Then $X_k^{(N)}=\varepsilon_0 jN^{-1}$ and $X_{k+1}^{(N)}=(\varepsilon_0 j+S)N^{-1}$. We introduce deterministic objects (their arguments are ordinary real numbers; randomness enters only when we substitute random variables below): the bivariate function
\[
\varphi(a,s):=\tfrac12\bigl(|a+s|^p+|a-s|^p\bigr)-a^p\qquad(a\ge1,\ s\in\R),
\]
and the parametrized family of expectations
\[
\Phi_n(x):=\E\bigl[|x+S_n|^p\bigr]\qquad(S_n:=\textstyle\sum_{i=1}^{n}\zeta_i,\ n\ge1\text{ integer parameter},\ x\in\R).
\]
Since $\zeta$ is independent of $\cF_k$, the regular conditional distribution of $S$ given $\cF_k$ is that of $S_n$ at $n=f(j)$, so pointwise
\[
\E\bigl[|\varepsilon_0 j+S|^p\mid\cF_k\bigr]=\E\bigl[|x+S_n|^p\bigr]\Big|_{\substack{x=\varepsilon_0 j\\ n=f(j)}}=\Phi_{f(j)}(\varepsilon_0 j).
\]
By symmetry of $\zeta$, $S_n\overset d=-S_n$ and $\Phi_n(-x)=\Phi_n(x)$; hence
\[
\E\bigl[g(X_{k+1}^{(N)})-g(X_k^{(N)})\mid\cF_k\bigr]=N^{-p}\bigl(\Phi_{f(j)}(\varepsilon_0 j)-j^p\bigr)=N^{-p}\bigl(\Phi_{f(j)}(j)-j^p\bigr)=:N^{-p}D,
\]
where $D:=\Phi_{f(j)}(j)-j^p$ satisfies $D=\E[\varphi(j,S)\mid\cF_k]$ ($\varphi(j,S)(\omega):=\varphi(j(\omega),S(\omega))$; since $\E[\varphi(j,S)\mid\cF_k]=\tfrac12(\Phi_{f(j)}(j)+\Phi_{f(j)}(-j))-j^p$). By strict convexity of $g$: $\varphi(a,0)=0$, $\varphi(a,s)>0\iff s\ne0$, and $s\mapsto\varphi(a,s)$ is even.

\textbf{Deep state $j\ge y_0$}. We first establish a deterministic inequality for each $a\ge1$ and $0\le s\le a/2$. The second-order Taylor integral remainder
\[
\varphi(a,s)=\int_0^s(s-w)\,\tfrac12\bigl(g''(a+w)+g''(a-w)\bigr)\dd w,
\]
and $g''(x)=p(p-1)|x|^{p-2}\ge p(p-1)(a+s)^{p-2}$ for $|x|\le a+s$ (since $p-2=-2\alpha<0$), hence
\[
\varphi(a,s)\ge\tfrac12p(p-1)s^2(a+s)^{p-2}=\tfrac12p(p-1)s^2(a+s)^{-2\alpha},\qquad 0\le s\le\tfrac a2.
\]
Substituting $a=j$ (pointwise) and using that $\varphi(j,\cdot)$ is even and nonnegative:
\[
D\ge\E\bigl[\varphi(j,S)\ind_{\{|S|\le j/2\}}\mid\cF_k\bigr]
\ge\tfrac12p(p-1)(3j/2)^{-2\alpha}\,\E\bigl[S^2\ind_{\{|S|\le j/2\}}\mid\cF_k\bigr]
\]
(when $|S|\le j/2$ we have $j+|S|\le3j/2$). By $\E[S^2\mid\cF_k]=m\sigma^2$, the conditional version of Lemma \ref{lem:block4} $\E[S^4\mid\cF_k]\le Cm^2$, and conditional Chebyshev:
\[
\E\bigl[S^2\ind_{\{|S|>j/2\}}\mid\cF_k\bigr]\le\bigl(\E[S^4\mid\cF_k]\cdot\PP(|S|>j/2\mid\cF_k)\bigr)^{1/2}\le Cm^{3/2}j^{-1}.
\]
hence $\E[S^2\ind_{\{|S|\le j/2\}}\mid\cF_k]=m\sigma^2-\E[S^2\ind_{\{|S|>j/2\}}\mid\cF_k]\ge m\sigma^2-Cm^{3/2}j^{-1}$.

From $\lfloor u\rfloor\ge u/2$ ($u\ge1$) we get $\tfrac12j^{2\alpha}\le m=f(j)\le2j^{2\alpha}$, hence
\[
(3j/2)^{-2\alpha}m\sigma^2\ge\tfrac12\sigma^2(3/2)^{-2\alpha}\ge\sigma^2/3,\qquad
(3j/2)^{-2\alpha}m^{3/2}j^{-1}\le Cj^{\alpha-1}\to0.
\]
Taking $y_0$ large enough so that $Cj^{\alpha-1}\le\sigma^2/6$ (for $j\ge y_0$), we obtain
\[
D\ge\tfrac12p(p-1)\bigl(\sigma^2/3-Cj^{\alpha-1}\bigr)\ge\tfrac12p(p-1)\sigma^2/6=:c_{\mathrm{deep}}>0.
\]

\textbf{Shallow state $1\le j<y_0$}. For each $a$, $\varphi(a,\cdot)$ is increasing on $[0,\infty)$ ($\partial_s\varphi(a,s)=\tfrac12(g'(a+s)-g'(a-s))\ge0$, since $g'$ is increasing) and even; when $S\ne0$ we have $|S|\ge1$ (integer-valued), hence
\[
\varphi(j,S)\ge\varphi(j,1)=c(j):=\tfrac12\bigl((j+1)^p+|j-1|^p\bigr)-j^p>0
\]
(by strict convexity of $g$, $j+1\ne j-1$). Let $\delta(n):=\PP(S_n\ne0)$ ($S_n$ is the sum of $n$ i.i.d.\ increments); symmetry and non-degeneracy of $\zeta$ ($\sigma^2>0$) give the existence of $v\ge1$ with $\PP(\zeta=v)>0$, hence $\delta(n)\ge\PP(\zeta=v)^n>0$, and $\PP(S\ne0\mid\cF_k)=\delta(f(j))$. Thus $D\ge c(j)\delta(f(j))$.

Let
\[
c:=\min\Bigl\{c_{\mathrm{deep}},\ \min_{1\le a<y_0}c(a)\delta(f(a))\Bigr\}>0
\]
(finitely many $a$), then for every possible $j\ge1$ (pointwise) $D\ge c$, and the drift $\ge cN^{-p}=c\,\Dt$ ($\Dt=N^{2\alpha-2}=N^{-p}$).
\end{proof}

\subsubsection{Cap-Loss Accounting}

Let $0<\varepsilon<\tfrac14$, $a=\lceil2\varepsilon N\rceil$, and $Y_k:=|X_k^{(N)}|$. The cap is taken at level $2\varepsilon$.

\begin{lemma}[Cap-loss accounting]\label{lem:loss}
There exists a constant $C$ (depending on $T,\sigma,\alpha,\zeta,C_1$) such that
\begin{align}
\text{(up-crossing)}\quad&\E\Bigl[\sum_{k<K}\bigl(Y_{k+1}^p-(2\varepsilon)^p\bigr)^+\ind_{\{Y_k<2\varepsilon\}}\Bigr]\le C\varepsilon^{1-2\alpha}+o_N(1),\\
\text{(down-crossing)}\quad&\E\Bigl[\sum_{k<K}\bigl((2\varepsilon)^p-Y_{k+1}^p\bigr)^+\ind_{\{Y_k\ge2\varepsilon\}}\Bigr]\le C\varepsilon^{1-2\alpha}.
\end{align}
\end{lemma}
\begin{proof}
\textbf{Up-crossing: small-overshoot part ($Y_{k+1}\le3\varepsilon$)}. By the mean value theorem (when $Y_{k+1}\le3\varepsilon$, the point between $2\varepsilon$ and $Y_{k+1}$ is $\le3\varepsilon$):
\[
\bigl(Y_{k+1}^p-(2\varepsilon)^p\bigr)^+\le p(3\varepsilon)^{p-1}(Y_{k+1}-2\varepsilon)^+.
\]
Integrality gives $\{Y_k<2\varepsilon\}=\{|Z_k|<a\}$ and
\[
(|Z_{k+1}|-2\varepsilon N)^+\le(|Z_{k+1}|-a)^++\ind_{\{|Z_{k+1}|\ge a\}}
\]
(when $|Z_{k+1}|\ge a$ we have $a-2\varepsilon N\le1$; when $|Z_{k+1}|<a$ the left side is $0$, since $a-1<2\varepsilon N$). Hence
\[
(Y_{k+1}-2\varepsilon)^+\ind_{\{Y_k<2\varepsilon\}}\le N^{-1}(|Z_{k+1}|-a)^+\ind_{\{|Z_k|<a\}}+N^{-1}\ind_{\{|Z_k|<a\le|Z_{k+1}|\}},
\]
Summing and taking expectation, Lemma \ref{lem:overshoot}(i)(iii) gives $\le N^{-1}(2C_0N+2C_0N+1)\le C$. The small-overshoot contribution is $\le Cp(3\varepsilon)^{p-1}=C\varepsilon^{1-2\alpha}$.

\textbf{Up-crossing: large-jump part ($Y_{k+1}>3\varepsilon$)}. On this part (within the indicator $\{Y_k<2\varepsilon\}$) we have $|\Delta X_k|\ge Y_{k+1}-Y_k>3\varepsilon-2\varepsilon=\varepsilon$; let $M_k:=\{|\Delta X_k|>\varepsilon\}$. By $Y_{k+1}^p\le2^{p-1}(Y_k^p+|\Delta X_k|^p)$, this part
\[
\le2^{p-1}\Bigl(\sum_k\E\bigl[Y_k^p\ind_{M_k}\bigr]+\sum_k\E\bigl[|\Delta X_k|^p\ind_{M_k}\bigr]\Bigr)=:2^{p-1}(A_1+A_2).
\]
For $A_1$: $\ind_{M_k}\le(\Delta X_k)^4/\varepsilon^4$, and by Lemma \ref{lem:block4}, $\E[(\Delta X_k)^4\mid\cF_k]\le CN^{-4}f(Z_k)^2\le C(N^{4\alpha-4}Y_k^{4\alpha}+N^{-4})$ (since $f(z)\le|z|^{2\alpha}+1$). The two terms are estimated \textbf{separately} (note that $Y_k=|Z_k|/N$ takes values only in $\{0\}\cup[1/N,\infty)$, and $Y_k^p\le Y_k^{p+4\alpha}$ requires $Y_k\ge1$, so the $N^{-4}$ term cannot be absorbed into $Y_k^{p+4\alpha}$):
\[
A_1\le\varepsilon^{-4}\Bigl(N^{4\alpha-4}\sum_k\E[Y_k^{p+4\alpha}]+N^{-4}\sum_k\E[Y_k^p]\Bigr).
\]
By Theorem \ref{thm:fourth} ($p+4\alpha=2+2\alpha<4$) we get $\E[Y_k^{p+4\alpha}]\le C$ and $\E[Y_k^p]\le(\E Y_k^2)^{p/2}\le C_1^{p/2}$ (Lyapunov, $p<2$; when $Y_k=0$ both terms are $0$), and $K\le\gamma T=TN^{2-2\alpha}$:
\[
A_1\le C\varepsilon^{-4}\bigl(N^{4\alpha-4}\cdot K\cdot C+N^{-4}\cdot K\cdot C_1^{p/2}\bigr)
\le C(\varepsilon)T\bigl(N^{2\alpha-2}+N^{-2-2\alpha}\bigr)\le C(\varepsilon)TN^{2\alpha-2}\to0.
\]
For $A_2$: on $M_k$ we have $|\Delta X_k|>\varepsilon$, and $p-4<0$, so $|\Delta X_k|^p\le\varepsilon^{p-4}|\Delta X_k|^4$; by the second formula of Theorem \ref{thm:fourth}:
\[
A_2\le\varepsilon^{p-4}\sum_k\E[(\Delta X_k)^4]\le CT\varepsilon^{p-4}N^{2\alpha-2}\to0.
\]
The large-jump part $=o_N(1)$.

\textbf{Down-crossing}. Mean value theorem: $(2\varepsilon)^p-Y_{k+1}^p\le p(2\varepsilon)^{p-1}(2\varepsilon-Y_{k+1})^+$. Integrality gives $\{Y_k\ge2\varepsilon\}=\{|Z_k|\ge a\}$ and $2\varepsilon N\le a$, hence
\[
(2\varepsilon-Y_{k+1})^+\ind_{\{Y_k\ge2\varepsilon\}}\le N^{-1}(a-|Z_{k+1}|)^+\ind_{\{|Z_k|\ge a\}},
\]
Taking expectation, Lemma \ref{lem:overshoot}(ii) gives $\le N^{-1}\cdot2C_0N\le C$; the down-crossing undershoot is $\le Cp(2\varepsilon)^{p-1}=C\varepsilon^{1-2\alpha}$.
\end{proof}

\subsubsection{Band Occupation Lemma (BOL)}

\begin{theorem}[Band occupation lemma]\label{thm:BOL}
Let $p=2-2\alpha$. There exists a constant $C$ (depending on $T,\sigma,\alpha,\zeta$) such that for all $0<\varepsilon<\tfrac14$:
\[
\mathrm{occ}_N^{\mathrm{nz}}(\varepsilon)\le C\varepsilon^{1-2\alpha}+o_N(1).
\]
In particular, combining this with Theorem \ref{thm:zeroocc}, we find that the complete band occupation satisfies
\[
\lim_{\varepsilon\to0}\limsup_{N\to\infty}\mathrm{occ}_N(\varepsilon)=0.
\]
\end{theorem}
\begin{proof}
Let $g_\varepsilon(x):=\min(|x|^p,(2\varepsilon)^p)$ and $D_k:=\E[g_\varepsilon(X_{k+1}^{(N)})-g_\varepsilon(X_k^{(N)})\mid\cF_k]$.

\textbf{Step 1: decomposition of $D_k$.} If $Y_k<2\varepsilon$, then $g_\varepsilon(X_k)=Y_k^p$, and by $g_\varepsilon(x)=|x|^p-(|x|^p-(2\varepsilon)^p)^+$:
\[
D_k=\mathrm{main\ term}_k-R_k,\qquad
\mathrm{main\ term}_k:=\E\bigl[|X_{k+1}|^p-|X_k|^p\mid\cF_k\bigr],\quad
R_k:=\E\bigl[\bigl(|X_{k+1}|^p-(2\varepsilon)^p\bigr)^+\mid\cF_k\bigr]\ge0.
\]
If $Y_k\ge2\varepsilon$, then $g_\varepsilon(X_k)=(2\varepsilon)^p$ and $g_\varepsilon(X_{k+1})=(2\varepsilon)^p-((2\varepsilon)^p-|X_{k+1}|^p)^+$, hence $D_k=-L_k$ with $L_k:=\E[((2\varepsilon)^p-|X_{k+1}|^p)^+\mid\cF_k]\ge0$. Here $R_k$ participates in the sum only on $\{Y_k<2\varepsilon\}$ and $L_k$ only on $\{Y_k\ge2\varepsilon\}$ (see the indices below).

\textbf{Step 2: telescoping sum.} $X_0^{(N)}=1>2\varepsilon$ ($\varepsilon<\tfrac12$), $g_\varepsilon(X_0)=(2\varepsilon)^p$, and $g_\varepsilon\le(2\varepsilon)^p$:
\[
\sum_{k<K}\E[D_k]=\E[g_\varepsilon(X_K^{(N)})]-(2\varepsilon)^p\le0.
\]
Exact expansion: $\sum_k\E[D_k]=\sum_k\E[\mathrm{main\ term}_k\ind_{\{Y_k<2\varepsilon\}}]-\sum_k\E[R_k\ind_{\{Y_k<2\varepsilon\}}]-\sum_k\E[L_k\ind_{\{Y_k\ge2\varepsilon\}}]$. By Lemma \ref{lem:drift} ($\mathrm{main\ term}_k\ge c\Dt$ on $\{Z_k\ne0\}$; at $Y_k=0$, $\mathrm{main\ term}_k=\E|X_{k+1}|^p\ge0$ trivially):
\[
c\Dt\sum_{k<K}\PP(0<Y_k<2\varepsilon)\le\sum_k\E[R_k\ind_{\{Y_k<2\varepsilon\}}]+\sum_k\E[L_k\ind_{\{Y_k\ge2\varepsilon\}}].
\]
The two terms on the right are exactly the up-crossing overshoot and down-crossing undershoot of Lemma \ref{lem:loss}, hence
\[
c\Dt\sum_{k<K}\PP(0<Y_k<2\varepsilon)\le C\varepsilon^{1-2\alpha}+o_N(1).
\]

\textbf{Step 3: conversion to band occupation.} $X^{(N)}$ is piecewise constant, with endpoint residual $\le\Dt$:
\[
\mathrm{occ}_N^{\mathrm{nz}}(2\varepsilon)\le\Dt\sum_{k<K}\PP(0<Y_k<2\varepsilon)+\Dt\le C\varepsilon^{1-2\alpha}+o_N(1).
\]
Monotonicity $\mathrm{occ}_N^{\mathrm{nz}}(\varepsilon)\le\mathrm{occ}_N^{\mathrm{nz}}(2\varepsilon)$ gives the first formula. First taking $\limsup_{N\to\infty}$ ($\varepsilon$ fixed), then letting $\varepsilon\to0$ ($1-2\alpha>0$), gives the nonzero-band BOL; the zero part tends to zero by Theorem \ref{thm:zeroocc}, and adding gives the complete BOL.
\end{proof}

\subsection{The BOL Implies the Fundamental-Solution Property}

\begin{lemma}[Marginal weak convergence]\label{lem:edge}
Let $Y_n\Rightarrow Y$ in $(D([0,T]),J_1)$ with $Y$ a.s.\ continuous. Then for each fixed $s\in[0,T]$, $Y_n(s)\Rightarrow Y(s)$ (weak convergence of $\R$-valued random variables).
\end{lemma}
\begin{proof}
$J_1$-convergence to a continuous limit is equivalent to uniform convergence (the argument of Lemma \ref{lem:contlimit}), so the projection $\pi_s$ is $J_1$-continuous at continuous paths; the continuous mapping theorem gives the conclusion.
\end{proof}

\begin{lemma}[Integration]\label{lem:integ}
Let $\{Y^{(n)}\}$ and $Y$ be jointly measurable processes on $[0,T]$ (e.g., $Y$ continuous and $Y^{(n)}$ piecewise constant right-continuous---a continuous adapted process is predictable, hence jointly measurable, and piecewise constant processes are obviously so), and suppose that for each $s\in[0,T]$ and $\varepsilon>0$ we have $\PP(|Y_s|<\varepsilon)\le\liminf_n\PP(|Y_s^{(n)}|<\varepsilon)$. Then
\[
\E\int_0^T\ind_{\{|Y_s|<\varepsilon\}}\dd s\le\liminf_n\E\int_0^T\ind_{\{|Y_s^{(n)}|<\varepsilon\}}\dd s.
\]
\end{lemma}
\begin{proof}
Tonelli's theorem gives $\E\int\ind\dd s=\int\PP(\cdot)\dd s$ (nonnegative measurable); integrating the pointwise-in-$s$ inequality and applying Fatou's lemma (nonnegative) yields $\int\liminf_n\le\liminf_n\int$.
\end{proof}

\begin{lemma}[$\varepsilon$-band reduction]\label{lem:band}
Let $X^{(N_k)}\Rightarrow X$ in $(D([0,T]),J_1)$ with $X$ a.s.\ continuous. Then for each $\varepsilon>0$:
\[
\E\int_0^T\ind_{\{X_s=0\}}\dd s\le\liminf_k\E\int_0^T\ind_{\{|X_s^{(N_k)}|<\varepsilon\}}\dd s.
\]
\end{lemma}
\begin{proof}
Take the Skorokhod representation $\bar X^{(N_k)}\to\bar X$ a.s.\ uniformly ($X$ is continuous, Lemma \ref{lem:contlimit}). For $\omega$ and $s$: if $\bar X_s(\omega)=0$, then $|\bar X_s^{(N_k)}(\omega)|\le\sup_r|\bar X_r^{(N_k)}-\bar X_r|\to0$, so for sufficiently large $k$ we have $|\bar X_s^{(N_k)}|<\varepsilon$, i.e.,
\[
\ind_{\{\bar X_s=0\}}\le\liminf_k\ind_{\{|\bar X_s^{(N_k)}|<\varepsilon\}}\qquad(\forall s\in[0,T],\ \bar\PP\text{-a.s.}),
\]
Taking expectations and using Lemma \ref{lem:integ} (Tonelli + two applications of Fatou) together with identical distribution gives the result.
\end{proof}

\begin{theorem}[The BOL implies the fundamental-solution property]\label{thm:boltop}
Assume the BOL holds (Theorem \ref{thm:BOL}). Then for any convergent subsequence $X^{(N_k)}\Rightarrow X$ (in $(D([0,T]),J_1)$):
\[
\E\int_0^T\ind_{\{X_s=0\}}\dd s=0,
\]
By Theorem \ref{thm:weak}, $X$ is the Engelbert--Schmidt fundamental solution of \eqref{eq:ppbp_sde}.
\end{theorem}
\begin{proof}
By Theorem \ref{thm:maxjump} and Lemma \ref{lem:contlimit}, $X$ is a.s.\ continuous. By Lemma \ref{lem:band}, for each $\varepsilon>0$:
\[
\E\int_0^T\ind_{\{X_s=0\}}\dd s\le\liminf_k\mathrm{occ}_{N_k}(\varepsilon)\le\limsup_N\mathrm{occ}_N(\varepsilon).
\]
The left side does not depend on $\varepsilon$, and $\varepsilon\mapsto\limsup_N\mathrm{occ}_N(\varepsilon)$ is monotonically non-decreasing (as is $\mathrm{occ}_N$), hence
\[
\E\int_0^T\ind_{\{X_s=0\}}\dd s\le\inf_{\varepsilon>0}\limsup_N\mathrm{occ}_N(\varepsilon)=\lim_{\varepsilon\to0}\limsup_N\mathrm{occ}_N(\varepsilon)=0,
\]
The last step is exactly the BOL. The left side is nonnegative, hence zero.
\end{proof}

\subsection{Proof of Main Theorem of Section 3: Convergence of the Full Sequence}

\begin{proof}[Proof of the Main Theorem \ref{thm:main}]
This follows directly from Theorem \ref{thm:BOL} (the BOL), Theorem \ref{thm:boltop}, and Lemma \ref{lem:subseq}.
\end{proof}

\subsection{Some Simple Applications}
\begin{example}[Critical two-type population model]
Consider a region in which only one type of population can survive at a time: either type $A$, or type $B$, or empty. We record the state by a signed integer $Z_n$: $Z_n>0$ means the $A$-population has $Z_n$ individuals alive, $Z_n<0$ means the $B$-population has $|Z_n|$ individuals alive, and $Z_n=0$ means the region is empty; initially $Z_0=N$.
In each generation, $f(Z_n)=\max\bigl(\lfloor|Z_n|^{2\alpha}\rfloor,\,1\bigr)$ individuals of the current population participate in the update, each dying or splitting into two with probability $1/2$, contributing a symmetric $\pm1$ increment to $Z_n$. Since $2\alpha<1$ we have $f(Z)\le|Z|$ ($Z\ne0$), so the current population decreases to at most $0$ per generation without changing sign; hence the population in the region keeps the same type until extinction. Meanwhile $f(0)=1$ corresponds exactly to the region being recolonized after it has emptied by an immigrant individual that takes type $A$ or $B$ with probability $1/2$.
Thus $\{Z_n\}$ is exactly the partially participating branching process \eqref{eq:PPBP} with Rademacher increments $\zeta_i\in\{-1,+1\}$ ($\sigma^2=\Var(\zeta)=1$). By the Main Theorem \ref{thm:main}, the scaling limit of the scaled process $X_t^{(N)}=N^{-1}Z_{\lfloor\gamma(N)t\rfloor}$ is the fundamental solution of the degenerate SDE $\dd X_t=|X_t|^{\alpha}\dd W_t$ ($X_0=1$): this critical two-type evolution (only one type in the region at a time) has a scaling limit, characterized by the fundamental solution of an SDE with non-unique weak solutions.
\end{example}

\begin{example}[Fair gambling game]
The partially participating branching process is a martingale (Theorem \ref{thm:martingale}), so it naturally corresponds to a fair gambling game. Let the gambler's fortune (which may be negative, i.e., a debt) be a signed integer $Z_n$: $Z_n>0$ means holding $Z_n$ coins, $Z_n<0$ means owing the banker $|Z_n|$ coins, and $Z_n=0$ means holding and owing nothing. Each round the gambler bets $b_n$ coins according to some strategy and flips them (heads $+1$, tails $-1$), so $Z_{n+1}=Z_n+\sum_{i=1}^{b_n}\zeta_i$ with $\zeta_i\in\{-1,+1\}$ equally likely. If the gambler holds and owes nothing ($Z_n=0$), they may temporarily borrow one coin from the banker to continue, corresponding to $b_n=f(0)=1$.
The gambler has two strategies: the aggressive strategy bets everything held or owed, or one coin when the fortune is zero ($b_n=\max(|Z_n|,1)$); the conservative strategy bets only $b_n=f(Z_n)=\max(\lfloor|Z_n|^{2\alpha}\rfloor,1)$ coins each round. With $b_n=f(Z_n)$, $\{Z_n\}$ is exactly \eqref{eq:PPBP}: the conservative strategy is the $\alpha\in(0,\tfrac12)$ of this paper, and the aggressive strategy $b_n=\max(|Z_n|,1)$ equals $f(Z_n)$ for the critical $\alpha=\tfrac12$ (since $\lfloor|Z|\rfloor=|Z|$).
By the Main Theorem \ref{thm:main}, under the conservative strategy the scaled fortune $X_t^{(N)}=N^{-1}Z_{\lfloor\gamma(N)t\rfloor}$ converges weakly to the fundamental solution of $\dd X_t=|X_t|^{\alpha}\dd W_t$ ($X_0=1$), which may cross $0$. When $\alpha=\tfrac12$ (the aggressive strategy), the scaling limit coincides with the critical G--W branching process, i.e., a weak solution of $\dd X_t=|X_t|^{\alpha}\dd W_t$ ($X_0=1$) (the proof of this convergence is omitted here and only stated); moreover, since $\sigma(x)=|x|^{\alpha}$ is H\"older-$\tfrac12$, the classical Yamada--Watanabe theorem implies this weak solution is unique. In this case the discrete process may cross $0$, whereas its scaling limit is the unique weak solution, which is absorbed at $0$. We therefore believe there is some essential difference between the two strategies; indeed, numerical simulations show that the conservative strategy can sometimes be riskier.
Specifically, taking initial fortune $N=5000$ and total number of rounds $T=500000$, and denoting the deep-debt event by $\{Z_T<-N/3\}$ (debt exceeding one third of the initial fortune); for each strategy we simulate $40000$ independent sample paths, sampling the sum of $b_n$ coin flips each round exactly from the binomial distribution (without normal approximation). The results show: the conservative strategy ($\alpha=0.4$) falls into deep debt with probability $0.197$, the aggressive strategy ($\alpha=\tfrac12$) with probability $0.175$; the difference is $0.022$, about $8$ times its standard error.
\end{example}

	\section{The Rate of Weak Convergence of the Euler--Maruyama Scheme to \texorpdfstring{$\dd X_t=\sigma_0 |X_t|^\alpha \dd W_t,\alpha\in(0,\frac12)$}{dXt=σ0 |Xt|α dWt, α∈(0,1/2)}}

\subsection{Setup}

Let $\alpha\in(0,\frac12)$, $\sigma_0>0$, and $T>0$, and consider
\begin{equation}\label{eq:sde}
\dd X_t=\sigma_0|X_t|^{\alpha}\dd W_t .
\end{equation}
Set
\[
p:=2-2\alpha\in(1,2)\ \text{(same as in Section 3)},\qquad \rhoh:=h^{1/p},\qquad \sigma(x):=\sigma_0|x|^{\alpha},\qquad
(Lf)(x)=\tfrac12\sigma_0^2|x|^{2\alpha}f''(x).
\]
We write $X^{z}$ for the \emph{fundamental} solution starting from $z$, $X:=X^0$, and let
\[
X^{h,x}_0=x,\qquad X^{h,x}_{k+1}=X^{h,x}_k+\sigma_0|X^{h,x}_k|^{\alpha}\sqrt h\,\eta_{k+1},
\]
where $\{\eta_k\}$ are i.i.d.\ standard Gaussian variables.

\emph{Notation convention.} The superscript $h$ refers specifically to the Euler scheme: $X^{h,x}$ is the Euler chain starting from $x$, and $X^{h,x}_k$ is its value at
$t_k=kh$; the superscript $z$ (or $x$) refers specifically to the continuous-time fundamental solution $X^{z}$. When the initial value is fixed at $x_h$ we abbreviate
$X^h_k:=X^{h,x_h}_k$. The Euler scheme uses the \emph{continuous version}:
\[
X^{h,x}_t:=x+\int_0^t\sigma\bigl(X^{h,x}_{\eta_h(s)}\bigr)\dd W_s,
\qquad \eta_h(s):=\lfloor s/h\rfloor h.
\]
At the grid points $t_k$ it coincides exactly with the recursion above (since $W_{t_{k+1}}-W_{t_k}=\sqrt h\,\eta_{k+1}$). Thus in the formulas we
may use $X^{h,x}_t$ at any real time $t$; in particular, $t_n=T$ gives $X^{h,x}_T=X^{h,x}_n$, and similarly
$X^h_T:=X^h_n$. Below we only use the values at the grid points; the continuous version is introduced merely to make the real-time subscripts clear.

$(X^x)_{x\in\R}$ is a time-homogeneous strong Markov family (see \cite{engelbert1985solutions}); we write
\[
(P_sf)(x):=\E f(X^x_s),\qquad u(t,x):=(P_{T-t}f)(x)=\E f\bigl(X^x_{T-t}\bigr),\qquad s\ge0 .
\]
For the fundamental solution starting from $z\ne0$, let
\[
\tau_0:=\inf\{t\ge0:\,X^{z}_t=0\}
\]
denote its \emph{first hitting time of the origin}. Since $R=(2/\gamma)|X|^{p/2}$ in Lemma~\ref{lem:htrans} (where $\gamma:=p\sigma_0$, see Lemma~\ref{lem:cir}) is a function of $|X|$,
the same $\tau_0$ is also the first hitting time of $0$ for $R$. For $X:=X^0$ starting from $0$ we trivially have $\tau_0\equiv0$;
below we always use the case $z\ne0$, $R_0=r>0$, where $\tau_0>0$ almost surely and, since the origin is reachable (see Lemma~\ref{lem:cir}: $R$ is a Bessel process of dimension less than $2$, which hits $0$ almost surely), $\tau_0<\infty$ almost surely.

\begin{definition}[Occupation measure]\label{def:occ}
Let $n=T/h$, $t_k=kh$, and the initial value $x_h$ be a deterministic constant,
\[
\mu^h:=\E\sum_{k=0}^{n-1}h\,\delta_{X^{h,x_h}_k},\qquad
\mu:=\E\int_0^T\delta_{X^{x_h}_s}\dd s,\qquad
\nu_h:=\mu^h-\mu .
\]
Both are finite measures of total mass $T$, hence $\nu_h(\R)=0$.
\end{definition}

In Section 4, $C$ denotes a constant depending only on $(\alpha,\sigma_0,T)$ (we specify, when necessary, which other parameters it depends on).

\subsection{Two Exact Identities}\label{sec:ident}

The two identities below are used to assemble the rate (Theorem~\ref{thm:rate}).

\begin{lemma}[Exact occupation identity]\label{lem:identity}
Let $f\in C^4_b$, $\|f\|_{C^4}:=\max_{0\le j\le4}\|f^{(j)}\|_\infty$, and $n\in\N$, $h=T/n$.
Then for each $|x_h|\le1$ and each $n\ge1$,
\[
\E f\bigl(X^{h,x_h}_T\bigr)-\E f\bigl(X^{x_h}_T\bigr)
=\int_\R (Lf)\dd\nu_h+O\bigl(h\|f\|_{C^4}\bigr),
\]
where the error is uniform in $n$ (i.e., in $h=T/n$) and also uniform for $|x_h|\le1$.
\end{lemma}
\begin{proof}
\emph{Diffusion side.} Since $f\in C^4_b$, It\^o's formula gives
$\E f(X^{x_h}_T)-f(x_h)=\int_0^T\E(Lf)(X^{x_h}_s)\dd s=\int_\R(Lf)\dd\mu$; here the use of Fubini
and the martingale property of the It\^o integral are legitimate, because by Lemma~\ref{lem:fsmoments} (with $k=1$) and the increment bound
$m_2(\zeta)\le C(1+\zeta^{2})$,
\[
\E|X^{x_h}_s|^{2}=s^{2/p}m_2\bigl(|x_h|/s^{1/p}\bigr)\le C\bigl(s^{2/p}+|x_h|^{2}\bigr)\le C(1+T^{2/p}),
\]
hence $\E\int_0^T|X^{x_h}_s|^{2\alpha}\dd s\le\int_0^T(\E|X^{x_h}_s|^{2})^{\alpha}\dd s<\infty$
(note $0<2\alpha<1$).

\emph{Chain side.} Expanding $f$ along the Euler increments and using $\E\eta=\E\eta^{3}=0$ and
$\E\eta^{2}=1$ gives
\[
\E\bigl[f(X^h_{k+1})-f(X^h_k)\mid X^h_k\bigr]
=h(Lf)(X^h_k)+O\bigl(h^{2}\|f^{(4)}\|_\infty\sigma^{4}(X^h_k)\bigr).
\]
For the remainder we use Lemma~\ref{lem:l2}: when $|x_h|\le1$, $m_k:=\E|X^h_k|^{2}\le C_0(\alpha,\sigma_0,T)$,
so by Jensen's inequality ($0<2\alpha<1$)
\[
\E\sigma^{4}(X^h_k)=\sigma_0^{4}\E|X^h_k|^{4\alpha}\le\sigma_0^{4}\bigl(\E|X^h_k|^{2}\bigr)^{2\alpha}
\le\sigma_0^{4}C_0^{2\alpha}=:C_1 .
\]
Summing over $k=0,\dots,n-1$ (where $n=T/h$),
\[
\E f\bigl(X^{h,x_h}_T\bigr)-f(x_h)=\sum_{k=0}^{n-1}h\,\E(Lf)(X^h_k)+O\bigl(nh^{2}\|f\|_{C^4}C_1\bigr)
=\int_\R(Lf)\dd\mu^h+O\bigl(h\|f\|_{C^4}\bigr).
\]
Subtracting the two and using $\nu_h=\mu^h-\mu$ gives the result. Both main terms are kept: $\int_\R(Lf)\dd\mu=\E f(X^{x_h}_T)-f(x_h)$,
whereas the lemma concerns the difference of the two errors, not either error itself.
\end{proof}
\begin{lemma}[Defect representation]\label{lem:defect}
For $f\in C^4_b$, define the single-step defect
\[
\Delta_hu(t+h,x):=u(t,x)-\E_\eta\bigl[u\bigl(t+h,\,x+\sigma(x)\sqrt h\,\eta\bigr)\bigr],
\qquad \eta\sim\mathcal N(0,1).
\]
Then for each $|x_h|\le1$ and each $n\ge1$,
\[
\int_\R(Lf)\dd\nu_h=-\sum_{k=0}^{n-1}\E\bigl[\Delta_hu(t_{k+1},X^{h,x_h}_k)\bigr]+O\bigl(h\|f\|_{C^4}\bigr),
\]
the error is uniform in $n$ and for $|x_h|\le1$.
\end{lemma}
\begin{proof}
In the definition take $t=t_k$, $x=X^h_k$ (so $t+h=t_{k+1}$). Since
$X^h_{k+1}=X^h_k+\sigma(X^h_k)\sqrt h\,\eta_{k+1}$, and $\eta_{k+1}$ is a standard Gaussian variable independent of $\cF_k$,
the ``expectation over $\eta$'' in the definition is precisely the conditional expectation $\E[\,\cdot\mid\cF_k]$, hence
$\Delta_hu(t_{k+1},X^h_k)=u(t_k,X^h_k)-\E\bigl[u(t_{k+1},X^h_{k+1})\mid\cF_k\bigr]$; taking expectation gives
\[
\E\bigl[\Delta_hu(t_{k+1},X^h_k)\bigr]=\E u(t_k,X^h_k)-\E u(t_{k+1},X^h_{k+1}).
\]
Telescoping over $k=0,\dots,n-1$ ($t_0=0$, $t_n=T$) gives
\[
-\sum_{k=0}^{n-1}\E\bigl[\Delta_hu(t_{k+1},X^h_k)\bigr]
=\E u(T,X^h_n)-\E u(0,x_h)=\E f\bigl(X^{h,x_h}_T\bigr)-\E f\bigl(X^{x_h}_T\bigr).
\]
Comparing with Lemma~\ref{lem:identity} (whose error is uniform for $|x_h|\le1$) gives this identity.
\end{proof}

\begin{remark}\label{rem:pairing-form}
Let $\phi_s:=P_sf$, where $s=T-t-h$, and use the semigroup property,
\begin{equation}\label{eq:defect-pair}
\Delta_hu(t+h,x)=\E\bigl[\phi_s(Y_1)\bigr]-\E\bigl[\phi_s(Y_2)\bigr],
\qquad Y_1:=X^x_h,\quad Y_2:=x+\sigma(x)\sqrt h\,\eta .
\end{equation}
Both single-step distributions have mean $x$: $\E Y_1=x$ because $X$ is a martingale in natural scale; and $\E Y_2=x$. Therefore, if
$\phi_s(y)=\phi_s(0)+\phi_s'(0)y+R_s(y)$, then $\Delta_hu=\E R_s(Y_1)-\E R_s(Y_2)$; and a bound
$|R_s(y)|\le C\|f\|_{C^4}|y|^{p}$ that is \emph{uniform in $s$} gives, on the deep region $|x|\lesssim\rhoh$ (where $\E|Y_i|^{p}\le Ch$), the single-step bound $|\Delta_hu|\le C\|f\|_{C^4}h$; against the short occupation time near zero this yields the deep-region contribution.
The outer region, where the process spends most of its time, needs the sharper bound of Lemma~\ref{lem:outer}.
\end{remark}

\subsection{CIR Representation and Exact Moments}\label{sec:mom}

\begin{lemma}[CIR / Bessel representation]\label{lem:cir}
Let $U:=|X|^p$, $\widetilde U:=4U/\gamma^2$, $c:=\tfrac12\sigma_0^2p(p-1)$, and $\gamma:=p\sigma_0$. Then
\[
\dd U_t=c\dd t+\gamma\sqrt{U_t}\dd\widetilde W_t,
\qquad
\dd\widetilde U_t=\delta\dd t+2\sqrt{\widetilde U_t}\dd\widetilde W_t,
\qquad
\delta:=\frac{4c}{\gamma^2}=\frac{2(p-1)}{p}=\frac{1-2\alpha}{1-\alpha}\in(0,1),
\]
hence $\widetilde U$ is $\mathrm{BESQ}(\delta)$ and $R:=\sqrt{\widetilde U}$ is $\mathrm{BES}(\delta)$,
with generator $\mathcal L_\delta=\tfrac12\partial_r^2+\frac{\delta-1}{2r}\partial_r$. Since $0<\delta<2$,
the origin is an \emph{regular} boundary for $\mathcal L_\delta$; for the fundamental solution $U$ it is instantaneously reflecting with zero occupation; only
the Dirichlet (killed) realization of $\mathcal L_\delta$ absorbs there. Moreover, for $s>0$ and $U_0\ge0$,
\[
U_s\overset{\rm law}{=}\frac{\gamma^2s}{2}\,G\Bigl(\frac{\delta}{2}+J\Bigr),
\qquad J\sim\mathrm{Poisson}(m),\quad m:=\frac{2U_0}{\gamma^2s},
\]
where $G(\cdot)$ is a unit-scale Gamma variable, independent of $J$. Equivalently, $U_s=\frac{\gamma^2s}{4}\,\chi'^2_{\delta}(2m)$,
where $\chi'^2_\delta(\lambda)$ denotes the non-central $\chi^2$ variable with $\delta$ degrees of freedom and non-centrality parameter $\lambda$;
note that the scaling constant is $\gamma^2s/4$ rather than $\gamma^2s/2$ from above, because
$\chi'^2_\delta(\lambda)=\sum_j\pi_j(\lambda/2)\chi^2_{\delta+2j}$ corresponds to $2G(\delta/2+j)$
rather than $G(\delta/2+j)$.
\end{lemma}
\begin{proof}
Applying It\^o's formula to $U=|X|^p=|X|^{2-2\alpha}$ on $\{|X|>0\}$: since
$\partial_y^2|y|^p=p(p-1)|y|^{p-2}$ is integrable near $0$ (since $p>1$), no local-time term appears,
and $\dd U=c\dd t+\gamma\sqrt U\dd\widetilde W$, where $\widetilde W=\int\mathrm{sgn}(X_s)\dd W_s$.
The rescaling $\widetilde U=4U/\gamma^2$ gives the stated drift and diffusion coefficient. Since the diffusion coefficient of the CIR equation
$\gamma\sqrt{u}$ is $\tfrac12$-H\"older and increasing, the Yamada--Watanabe criterion gives pathwise uniqueness
(hence weak uniqueness), so the classical CIR/non-central $\chi^2$ transition law applies to $U$: the non-central $\chi^2$ (with degrees of freedom
$\delta$ and non-centrality parameter $\lambda$) is a Poisson mixture
$\sum_j\pi_j(\lambda/2)\chi^2_{\delta+2j}$, i.e., a mixture of central $\chi^2$ laws, and
$\chi^2_{\delta+2j}\overset{\rm law}{=}2G(\delta/2+j)$.
\end{proof}

\begin{lemma}[Elementary bounds for Gamma and Poisson]\label{lem:pg}
Let $q>0$ and $\pi_j(m):=e^{-m}m^j/j!$. There exists $C_q<\infty$ such that:
\begin{enumerate}
\item[(i)] $\Gamma(x+q)/\Gamma(x)\le C_qx^{q}$ holds for every real $x\ge1$, and
$\Gamma(a+q)/\Gamma(a)\le C_q$ holds uniformly for $a\in(0,1]$;
\item[(ii)] for $X\sim G(b)$, $b>0$, and $z\ge2b$:
$\PP(X\ge z)\le e^{-c_0z}$, where $c_0:=\tfrac12(1-\ln2)>0$;
\item[(iii)] for $J\sim\mathrm{Poisson}(m)$: $\E[J^{q}]\le C_q(m^{q}+m)$;
\item[(iv)] $\sum_{j\ge1}\pi_j(m)j^{q}\le C_q(m^{q}+m)$, and
$\sum_{j\ge1}\pi_j(m)=1-e^{-m}\le m$;
\item[(v)] for $K\ge m$: $\sum_{j>K}\pi_j(m)\le (em/K)^{K}$.
\end{enumerate}
\end{lemma}
\begin{proof}
(i) \emph{Ratio bound.} We prove it for real $x\ge1$ (writing $j$ for $x$ below). For $0<q\le1$ we use
the log-convexity of $\Gamma$ (Bohr--Mollerup): since $j+q=(1-q)j+q(j+1)$,
\[
\Gamma(j+q)\ \le\ \Gamma(j)^{1-q}\Gamma(j+1)^{q}=\Gamma(j)\Bigl(\frac{\Gamma(j+1)}{\Gamma(j)}\Bigr)^{q}
=\Gamma(j)\,j^{q},
\]
where we used $\Gamma(j+1)=j\Gamma(j)$. For $q>1$, write $q=m_0+r$ with $m_0=\lfloor q\rfloor$ and $r\in[0,1)$; then
$\Gamma(j+q)/\Gamma(j)=\prod_{i=0}^{m_0-1}(j+i+r)\cdot\Gamma(j+r)/\Gamma(j)
\le(j+m_0)^{m_0}j^{r}\le C_qj^{m_0+r}=C_qj^{q}$, where we used the previous case and
$(j+m_0)^{m_0}\le(2m_0)^{m_0}j^{m_0}$ (for $j\ge m_0$; for $j<m_0$ absorbed into $C_q$).

\emph{Bound for $a$.} The minimum of $\Gamma$ on $(0,1]$ is attained at $1$, hence $\Gamma(a)\ge\Gamma(1)=1$
holds for $a\in(0,1]$; also $\Gamma$ is continuous and finite on the compact interval $[q,1+q]$, hence
$\Gamma(a+q)\le\max_{[q,1+q]}\Gamma=:C_q$.

(ii) Take the Chernoff bound with $t=\frac12\in(0,1)$: $\PP(X\ge z)\le e^{-z/2}\E e^{X/2}=e^{-z/2}(1-\frac12)^{-b}
=e^{-z/2}2^{b}$. Since $z\ge2b$ we get $2^{b}\le2^{z/2}=e^{(z\ln2)/2}$, hence
$\PP(X\ge z)\le e^{-z(1-\ln2)/2}=e^{-c_0z}$.

(iii) We prove the upper bound $\E[J^{q}]\le C_q(m+m^{q})$ by induction on $\lceil q\rceil$ (for
$q\le1$ it is pointwise: $j^{q}\le j$ holds for every integer $j\ge0$, hence $\E[J^q]\le\E J=m$). For
the inductive step, note that $j^{q}\pi_j(m)=j^{q}e^{-m}m^{j}/j!=m\,(j)^{q-1}\pi_{j-1}(m)$ holds for $j\ge1$, hence
\[
\E[J^{q}]=\E\bigl[\bigl(K+1\bigr)^{q-1}\bigr]\,m,\qquad K\sim\mathrm{Poisson}(m).
\]
for $q-1\in(0,1]$, concavity gives $\E[(K+1)^{q-1}]\le(\E K+1)^{q-1}=(m+1)^{q-1}$, hence
$\E[J^{q}]\le m(m+1)^{q-1}\le m(1+m^{q-1})=m+m^{q}$ (where we used
$(m+1)^{q-1}\le1+m^{q-1}$, which holds for $q-1\in[0,1]$). For larger $q$, the induction hypothesis applies to $K$
but not to $K+1$, so we compare: $(K+1)^{q-1}\le2^{q-2}\bigl(K^{q-1}+1\bigr)$, hence (keeping the additivity
$1$)
\[
\E[J^{q}]\le m\,2^{q-2}\Bigl(C_{q-1}\bigl(m+m^{q-1}\bigr)+1\Bigr)
=:C_q\bigl(m^{2}+m^{q}+m\bigr)\le C_q'\bigl(m+m^{q}\bigr),
\]
The last step holds because $m^{2}\le m$ for $m\le1$, and $m^{2}\le m^{q}$ for $m\ge1$, $q\ge2$
hold.

(iv) The first formula is (iii); the second is $\sum_{j\ge1}\pi_j=1-\pi_0=1-e^{-m}\le m$.

(v) If $K=m$, the right side equals $e^{m}\ge1$ and the claim is trivial, so assume $K>m$ and use the
Chernoff bound with $t=\ln(K/m)>0$:
\[
\PP(J\ge K)\le e^{-tK}\exp\bigl\{m(e^{t}-1)\bigr\}=e^{-K\ln(K/m)+K-m}
=e^{-m}\Bigl(\frac{em}{K}\Bigr)^{K}\le\Bigl(\frac{em}{K}\Bigr)^{K},
\]
where we used $\E e^{tJ}=\exp\{m(e^{t}-1)\}$ and $e^{t}=K/m$.
\end{proof}

\begin{lemma}[Moments of the fundamental solution]\label{lem:fsmoments}
Let $k\ge1$ be an integer, $m_{2k}(\zeta):=\E|X^{\zeta}_1|^{2k}$, and $\zeta\ge0$. Then for all $y\in\R$
and $s>0$,
\[
\E\bigl|X^{y}_s\bigr|^{2k}=s^{2k/p}\,m_{2k}\bigl(|y|/s^{1/p}\bigr),
\qquad
m_{2k}(\zeta)=\Bigl(\frac{\gamma^2}{2}\Bigr)^{2k/p}\E\Bigl[G\Bigl(\frac{\delta}{2}+J\Bigr)^{2k/p}\Bigr],
\quad J\sim\mathrm{Poisson}(m),\ \ m=\frac{2\zeta^{p}}{\gamma^{2}} .
\]
Here $m$ is the quantity from Lemma~\ref{lem:cir}, $m=\frac{2U_0}{\gamma^2s}$, with $s=1$ and $U_0=|\zeta|^p$; $G(\cdot)$ is a unit-scale Gamma random variable. 
Moreover, taking $c=\tfrac12\sigma_0^2p(p-1)$, the exact CIR mean gives
\begin{equation}\label{eq:pmoment}
\E\bigl|X^{y}_s\bigr|^{p}=|y|^{p}+cs\qquad(y\in\R,\ s\ge0),
\end{equation}
and for each $k\ge1$ there exists $C_k=C_k(\alpha,\sigma_0)$ such that for all $\zeta\ge0$,
\[
\bigl|m_{2k}(\zeta)-m_{2k}(0)\bigr|\ \le\ C_k\bigl(\zeta^{p}+\zeta^{2k}\bigr).
\]
\end{lemma}
\begin{proof}
\emph{Self-similarity.} If $X$ solves \eqref{eq:sde}, then $Y_t:=\lambda^{-1/p}X_{\lambda t}$ also solves
\eqref{eq:sde}, because
$\lambda^{-1/p}\sigma_0\lambda^{\alpha/p}|Y|^{\alpha}\sqrt\lambda=\sigma_0|Y|^{\alpha}$
holds exactly when $-\frac1p+\frac{\alpha}{p}+\frac12=0$, i.e., $p=2-2\alpha$. Therefore
$X^{y}_s\overset{\rm law}{=}s^{1/p}X^{y/s^{1/p}}_1$, which gives the first formula; the second is
Lemma~\ref{lem:cir} (recall $|X|^{2k}=U^{2k/p}$ and $U_1=\frac{\gamma^2}{2}G(\frac\delta2+J)$).

\emph{The $p$-th moment.} $\E U_s=U_0+cs$ is the exact CIR mean (from
$\dd U=c\dd t+\gamma\sqrt U\dd\widetilde W$); taking $U_0=|y|^{p}$ gives \eqref{eq:pmoment}.

\emph{Increments.} Set $a:=\delta/2\in(0,\frac12)$, $q:=2k/p>1$, and
$A_q(j):=\Gamma(a+j+q)/\Gamma(a+j)=\E\bigl[G(a+j)^{q}\bigr]$ (i.e., the $q$-th moment of $G(a+j)$; for $q=1$ it gives the mean $a+j$). By Lemma~\ref{lem:pg}(i), $A_q(j)\le C_qj^{q}$ for $j\ge1$
holds, and $A_q(0)=\Gamma(a+q)/\Gamma(a)\le C_q$. Since $\Gamma$ is log-convex,
$\frac{\mathrm{d}}{\mathrm{d}x}\log\frac{\Gamma(x+q)}{\Gamma(x)}=\psi(x+q)-\psi(x)\ge0$ ($\psi$ is increasing; the derivative of the map itself is this expression times the value of the map, with the same sign), hence $A_q$
is monotonically non-decreasing; thus $0\le A_q(j)-A_q(0)\le C_qj^{q}$ holds for $j\ge1$. Taking $m=2\zeta^p/\gamma^2$,
$\pi_j=\pi_j(m)$, and using $\gamma^2/2\le C$ and $\sum_{j\ge0}\pi_j=1$ (so the constant prefactor
$(\gamma^2/2)^{2k/p}$ is harmless),
\[
\bigl|m_{2k}(\zeta)-m_{2k}(0)\bigr|
\le\Bigl(\frac{\gamma^2}{2}\Bigr)^{2k/p}\sum_{j\ge1}\pi_j\bigl(A_q(j)-A_q(0)\bigr)
\le C_k\sum_{j\ge1}\pi_j\,j^{q}
\le C_k\bigl(m^{q}+m\bigr),
\]
where we used Lemma~\ref{lem:pg}(iv), and $m^{q}+m=C(\zeta^{pq}+\zeta^{p})=C(\zeta^{2k}+\zeta^{p})$.
	\end{proof}
\subsection{Uniformity of the Cusp in the Time Endpoint}\label{sec:cusp}

This section fixes two notations: $\widetilde\beta:=4-\delta\in(3,4)$ (i.e., the dimension of $\mathrm{BES}(\widetilde\beta)$), and its Bessel index
\[
\nu:=\frac{\widetilde\beta}{2}-1=1-\frac{\delta}{2}=\frac1p\in\Bigl(\frac12,1\Bigr);
\]
Lemma~\ref{lem:htrans} uses the same letter for a general $\beta'>2$, writing $\nu:=\beta'/2-1$; taking $\beta'=\widetilde\beta$ gives the $1/p$ above.
Note that this is not the same number as $\nu_0=a-1=\delta/2-1=-\nu$ in Lemma~\ref{lem:outergrad-even} later.

\begin{theorem}[Uniform cusp]\label{thm:cusp}
There exists $C=C(\alpha,\sigma_0)<\infty$ such that for all $f\in C^4_b$, all $s\in(0,1]$, and all $y\in\R$,
\[
\bigl|(P_sf)(y)-(P_sf)(0)-(P_sf)'(0)\,y\bigr|\ \le\ C\,\|f\|_{C^4}\,|y|^{p}.
\]
\end{theorem}

The odd part and the even part of $f$ require completely different arguments; we treat them separately.

\begin{lemma}[Symmetry]\label{lem:sym}
$X^0\overset{\rm law}{=}-X^0$; hence $\E_0[f(X_s)]=0$ for odd $f$ and each $s\ge0$.
Moreover $X^{-\zeta}\overset{\rm law}{=}-X^{\zeta}$, so $P_sf$ is even when $f$ is even
and odd when $f$ is odd, and $(P_sf)(0)=0$ holds for odd $f$.
\end{lemma}
\begin{proof}
$\sigma(x)=\sigma_0|x|^{\alpha}$ is even and $-W$ is a Brownian motion, so $-X$ solves \eqref{eq:sde} whenever $X$
solves it; and the zero-occupation property is invariant under $x\mapsto-x$. The rest follows immediately.
\end{proof}

\subsubsection{Odd Part: \texorpdfstring{$h$}{h}-Transform to the Entrance Process}

\begin{lemma}[$h$-transform]\label{lem:htrans}
Let $\beta:=\delta\in(0,1)$ and $\widetilde\beta:=4-\delta\in(3,4)$. For $\beta'>2$, let
\[
p^{(\beta')}_t(r,r'):=\frac{r'}{t}\Bigl(\frac{r'}{r}\Bigr)^{\nu}I_\nu\Bigl(\frac{rr'}{t}\Bigr)
e^{-(r^2+r'^2)/(2t)},\qquad \nu:=\frac{\beta'}{2}-1>0,
\]
be the transition density of $\mathrm{BES}(\beta')$, where the limit as $r\downarrow0$ is understood at $r=0$ in this way.
Then $\int_0^\infty p^{(\beta')}_t(r,r')\dd r'=1$ holds for all $r\ge0$, $t>0$, and for each odd
$f\in C^2_b$, each $s>0$, and each $y>0$,
\[
(P_sf)(y)=r_0^{\,2-\delta}\int_0^\infty p^{(\widetilde\beta)}_s(r_0,r')\,\psi(r')\dd r',
\qquad r_0:=\frac2\gamma\,y^{p/2},\quad
\psi(r):=\frac{f\bigl((\gamma^2r^2/4)^{1/p}\bigr)}{r^{2-\delta}} .
\]
\end{lemma}
\begin{proof}
\emph{Killed semigroup.} By Lemma~\ref{lem:cir}, $R=(2/\gamma)|X|^{p/2}$ satisfies
$\dd R=\frac{\delta-1}{2R}\dd t+\dd B$ with $R_0=r_0$, i.e., $R$ is $\mathrm{BES}(\delta)$; since
$\delta<2$, the origin is a regular (instantaneously reflecting, zero-occupation) boundary for $R$, and the killed process $R$ with
Dirichlet condition imposed at $0$ is precisely the realization we use below ($\tau_0$ is its absorption time). On
$\{\tau_0>s\}$ the path has not yet changed sign, so $f(X^y_s)=g(U^y_s)=\hat g(R_s)$, where
$g(u):=f(u^{1/p})$ and $\hat g(r):=g(\gamma^2r^2/4)$; on $\{\tau_0\le s\}$, the strong Markov
property and Lemma~\ref{lem:sym} give $\E[f(X^y_s)\mid\cF_{\tau_0}]=0$. Therefore, letting
$w(t,r):=\E_r[\hat g(R_t)\ind\{\tau_0>t\}]$,
\[
(P_sf)(y)=w(s,r_0),\qquad
\partial_tw=\mathcal L_\delta w\ \text{ on }(0,\infty),\quad w(\cdot,0)=0,\quad w(0,\cdot)=\hat g .
\]
\emph{The transform.} Let $h(r):=r^{2-\delta}$ and $m:=2-\delta$. Then
$\mathcal L_\delta h=\tfrac12m(m-1)r^{m-2}+\frac{\delta-1}{2}mr^{m-2}=\frac m2r^{m-2}(m+\delta-2)=0$,
$h>0$ on $(0,\infty)$ and $h(0)=0$. Write $w=h\hat w$,
\[
\partial_t\hat w=\tfrac1h\mathcal L_\delta(h\hat w)
=\tfrac12\partial_r^2\hat w+\Bigl(\frac{h'}h+\frac{\delta-1}{2r}\Bigr)\partial_r\hat w
=\tfrac12\partial_r^2\hat w+\frac{\widetilde\beta-1}{2r}\partial_r\hat w=\mathcal L_{\widetilde\beta}\hat w,
\]
because $h'/h=m/r$ and $\widetilde\beta-1=2m+\delta-1=3-\delta$. The initial condition transforms accordingly: from $w(0,\cdot)=\hat g$ we get
\[
\hat w(0,\cdot)=\frac{w(0,\cdot)}{h}=\frac{\hat g}{h}=:\psi ,
\]
% (This is the so-called ``initial value'': it is defined on $(0,\infty)$ and is a function rather than a number. Moreover, since $h(0)=0$, the Dirichlet condition for $w$ is automatically satisfied as long as $\hat w$ is bounded near $0$---this will be verified below.)
For the initial value $\psi$ obtained here, we use
the \emph{oddness} of $f$: since $f(0)=0$ and $f\in C^1_b$,
we have $|f(z)|\le\|f'\|_\infty|z|$, and $\hat g(r)=g(\gamma^2r^2/4)=f\bigl((\gamma^2r^2/4)^{1/p}\bigr)$, hence
\[
|\hat g(r)|\le\|f'\|_\infty\Bigl(\frac{\gamma^2r^2}{4}\Bigr)^{1/p}
=\|f'\|_\infty\Bigl(\frac{\gamma^2}{4}\Bigr)^{1/p}r^{2/p},
\qquad
|\psi(r)|=\frac{|\hat g(r)|}{h(r)}\le\|f'\|_\infty\Bigl(\frac{\gamma^2}{4}\Bigr)^{1/p},
\]
because $2/p=2-\delta$ (in fact $2-\delta=1/(1-\alpha)=2/p$). So $\psi$ is bounded, and
$\|\psi\|_\infty\le(\gamma^2/4)^{1/p}\|f'\|_\infty$.

\emph{Boundedness of $\hat w$.} Recall $w(s,r)=\E_r\bigl[\hat g(R_s)\ind\{\tau_0>s\}\bigr]$ (i.e., the killed $\delta$-semigroup applied to
$\hat g$; see the definition of $w$ above), and $\hat w=w/h$. Since $h(r)=r^{2-\delta}$ is harmonic for $\mathcal L_\delta$ and $h(0)=0$, the process
$h(R_{t\wedge\tau_0})$ is a nonnegative local martingale, hence a supermartingale, so
$\E_r[h(R_{s\wedge\tau_0})]\le h(r)$. Therefore
\[
|w(s,r)|=\bigl|\E_r\bigl[\hat g(R_{s\wedge\tau_0})\ind\{\tau_0>s\}\bigr]\bigr|
\le\|\psi\|_\infty\,\E_r\bigl[h(R_{s\wedge\tau_0})\ind\{\tau_0>s\}\bigr]
\le\|\psi\|_\infty\,h(r),
\]
i.e., $|\hat w(s,r)|\le\|\psi\|_\infty$: this is exactly the boundedness needed for uniqueness.

\emph{Identification.} The origin is an \emph{entrance} boundary for $\mathcal L_{\widetilde\beta}$
($\widetilde\beta>2$: the scale density is $r^{1-\widetilde\beta}$, so $\int_0r^{\widetilde\beta-1}\dd r<\infty$
while $\int_0r^{1-\widetilde\beta}\dd r=\infty$). By the transform algebra above, $\hat w$ satisfies
$\partial_t\hat w=\mathcal L_{\widetilde\beta}\hat w$ and $\hat w(0,\cdot)=\psi$, and is bounded by
$\|\psi\|_\infty$. Since the entrance boundary admits a unique bounded solution to the Cauchy problem,
$\hat w$ equals the entrance semigroup
$\hat w(s,r)=\int_0^\infty p^{(\widetilde\beta)}_s(r,r')\psi(r')\dd r'$; its total mass in $r'$ is one,
because the $\widetilde\beta$-process is conservative (the origin is unreachable), and the same argument gives
$\int p^{(\beta')}_s(r,\cdot)=1$ for each $\beta'>2$. Multiplying by $h(r_0)$
gives the desired formula.
\end{proof}

\begin{lemma}[Lipschitz regularity at the entrance boundary]\label{lem:besselC1}
Let $\beta'\in(2,4)$, $\nu:=\beta'/2-1\in(0,1)$, and $R>0$. Let $\iota(z):=z^{-\nu}I_\nu(z)$. There exists $C_R<\infty$ such that for all
$0\le r\le R$ and all $r'>0$,
\[
\bigl|\partial_r p^{(\beta')}_1(r,r')\bigr|\le C_R\,\rho(r'),\qquad
\rho(r'):=(1+r')^{2+2\nu}e^{-r'^2/4},\qquad \int_0^\infty\rho(r')\dd r'<\infty .
\]
Hence, for each bounded measurable $\psi$ and
$\Phi(r):=\int_0^\infty p^{(\beta')}_1(r,r')\psi(r')\dd r'$,
\[
\bigl|\Phi(r)-\Phi(0)\bigr|\ \le\ C_R\,\|\psi\|_\infty\, r\qquad(0\le r\le R).
\]
\end{lemma}
\begin{proof}
By the definition of $\iota$, $(r'/r)^\nu I_\nu(rr')=r'^{2\nu}\iota(rr')$ and
$\iota'(z)=z^{-\nu}I_{\nu+1}(z)\ge0$ (the standard identity $\frac{\dd}{\dd z}\bigl(z^{-\nu}I_\nu(z)\bigr)
=z^{-\nu}I_{\nu+1}(z)$), and $I_\nu(z)\le C\min\{z^{\nu},z^{-1/2}\}e^{z}$ (hence $\iota(z)\le C\min\{1,z^{-\nu-1/2}\}e^{z}$),
and $\iota'(z)\le C\min\{z,z^{-\nu-1/2}\}e^{z}$. Hence
\[
p^{(\beta')}_1(r,r')=r'r'^{2\nu}\iota(rr')e^{-(r^2+r'^2)/2},\qquad
\partial_rp^{(\beta')}_1(r,r')=r'^{2+2\nu}\iota'(rr')e^{-(r^2+r'^2)/2}-r\,p^{(\beta')}_1(r,r').
\]
{\sloppy For the second term, let $z:=rr'$; then $r\,p^{(\beta')}_1=r^{1-\nu}r'^{1+\nu}I_\nu(z)e^{-z}e^{-(r-r')^2/2}$, and by the above bound for $I_\nu$:
for $z\le1$ it is $\le CR\,r'^{1+2\nu}e^{-(r-r')^2/2}$, and for $z\ge1$ it
$\le C\,r^{1/2-\nu}r'^{1/2+\nu}e^{-(r-r')^2/2}\le CR\,r'^{1+2\nu}e^{-(r-r')^2/2}$
(since $z\ge1$ gives $r'\ge1/r$, hence $r^{1/2-\nu}r'^{-1/2-\nu}\le r\le R$). For the first term, by the above bound for $\iota'$ it is at most
$C\min\{z,z^{-\nu-1/2}\}r'^{2+2\nu}e^{-(r-r')^2/2}$ (still writing $z=rr'$, and using $e^{rr'}e^{-(r^2+r'^2)/2}=e^{-(r-r')^2/2}$);
here note $\min\{z,z^{-\nu-1/2}\}$; both branches are $\le Rr'$: for $z\le1$ it is $=z=rr'\le Rr'$;
for $z\ge1$ it is $\le1$, and $z\ge1$ forces $r'\ge1/r\ge1/R$, i.e., $1\le Rr'$.
hence the first term is $\le CR\,r'^{3+2\nu}e^{-(r-r')^2/2}$. Both terms are controlled by $CR(1+r')^{3+2\nu}e^{-(r-r')^2/2}$,
whose integral in $r'$ over $(0,\infty)$ is finite and depends only on $R$, proving the first
formula; the second formula follows from
$\Phi(r)-\Phi(0)=\int_0^r\int_0^\infty\partial_sp^{(\beta')}_1(s,r')\psi(r')\dd r'\dd s$. \par}
\end{proof}

\begin{lemma}[Lipschitz modulus of the entrance semigroup]\label{lem:entranceLip}
Let $\beta'\in(2,4)$ and $\nu:=\beta'/2-1\in(0,1)$, and let $p^{(\beta')}_1(r,\cdot)$ be
the transition density of $\mathrm{BES}(\beta')$, with $p^{(\beta')}_1(0,r'):=\lim_{r\downarrow0}
p^{(\beta')}_1(r,r')=r'^{1+2\nu}\iota(0)e^{-r'^2/2}$, $\iota(0)=2^{-\nu}/\Gamma(\nu+1)$. Then there exists
a constant $C$ such that for each $r>0$ we have
\begin{equation}\label{eq:W}
W(r):=\int_0^\infty\bigl|p^{(\beta')}_1(r,r')-p^{(\beta')}_1(0,r')\bigr|\dd r'
\ \le\ C\min\{1,r^{2}\}.
\end{equation}
Hence, for each bounded measurable $\psi$ and $\Phi(r):=\int_0^\infty p^{(\beta')}_1(r,r')
\psi(r')\dd r'$,
\[
\bigl|\Phi(r)-\Phi(0)\bigr|\ \le\ C\,\|\psi\|_\infty\min\{1,r^{2}\}\qquad(r>0),
\]
hence $\Phi$ extends continuously to $r=0$, with $\Phi(0)=\int_0^\infty p^{(\beta')}_1(0,r')\psi(r')\dd r'$.
The constant $C$ does not depend on $r$, nor on any upper bound for $r$.
\end{lemma}
\begin{proof}
\emph{Two probability densities.} For $\beta'>2$, the $\mathrm{BES}(\beta')$ process is conservative and does not reach the origin, hence
$\int_0^\infty p^{(\beta')}_1(r,r')\dd r'=1$ holds for each $r\ge0$; at $r=0$ this is the explicit computation
$\int_0^\infty r'^{1+2\nu}e^{-r'^2/2}\dd r'=2^{\nu}\Gamma(\nu+1)=1/\iota(0)$. Hence $W(r)\le2$
holds for all $r$.

\emph{Ratio identity.} Using
$I_\nu(z)=\frac{(z/2)^\nu}{\Gamma(\nu+1)}\sum_{m\ge0}\frac{(z^2/4)^m}{m!(\nu+1)_m}$ (where
$(a)_m$ is the Pochhammer symbol), for $z=rr'$ we obtain
\[
\frac{\iota(rr')}{\iota(0)}
=\frac{I_\nu(rr')}{(rr')^\nu}\cdot\frac{\Gamma(\nu+1)}{2^{-\nu}}
=\sum_{m\ge0}\frac{(r^2r'^2/4)^m}{m!(\nu+1)_m}=:\Sigma(r,r'),
\]
hence
\[
p^{(\beta')}_1(r,r')=p^{(\beta')}_1(0,r')\,\Xi(r,r'),\qquad
\Xi(r,r'):=e^{-r^2/2}\Sigma(r,r'),
\]
because the two kernels differ only by the factor $\iota(rr')/\iota(0)$ times $e^{-r^2/2}$. Note
$\Xi\ge0$ and $\int_0^\infty p^{(\beta')}_1(0,r')\Xi(r,r')\dd r'=\int_0^\infty
p^{(\beta')}_1(r,r')\dd r'=1$.

\emph{The range $r\le1$.} Since $e^{-r^2/2}=1-\frac{r^2}{2}+O(r^4)$ and
$\Sigma=1+\frac{r^2r'^2}{4(\nu+1)}+O(r^4r'^4)$, we have
\[
\Xi(r,r')-1=-\frac{r^2}{2}+\frac{r^2r'^2}{4(\nu+1)}+O\bigl(r^4(1+r'^4)\bigr),
\]
hence on the region $\{r^2r'^2\le1\}$ (here $(r^2r'^2/4)^m\le4^{-m}$, so the series converges like a geometric series),
$|\Xi-1|\le Cr^2(1+r'^2)$. Thus, taking $R:=r^{-1/2}\ge1$,
\[
\int_0^{R}p^{(\beta')}_1(0,r')\bigl|\Xi-1\bigr|\dd r'
\le Cr^2\int_0^\infty p^{(\beta')}_1(0,r')(1+r'^2)\dd r'\le Cr^2,
\]
because $\int p^{(\beta')}_1(0,r')r'^2\dd r'=2(\nu+1)<\infty$. On $\{r'>R\}$ we use
$\int_R^\infty p^{(\beta')}_1(0,r')\Xi\dd r'=P_r(R_1>R)$ and
$\int_R^\infty p^{(\beta')}_1(0,r')\dd r'=P_0(R_1>R)$, and bound both by $Ce^{-cR^2}$: split
$\{r'>R\}$ at $r'=1/r\ge R$ (note $r\le1$). For $R<r'\le1/r$ we have $z:=rr'\le1$, hence
$I_\nu(z)\le C_\nu z^{\nu}$ gives
\[
p^{(\beta')}_1(r,r')=r'\Bigl(\frac{r'}r\Bigr)^{\nu}I_\nu(rr')e^{-(r^2+r'^2)/2}
\le C_\nu\,r'^{1+2\nu}e^{-(r-r')^2/2}\le C_\nu\,r'^{1+2\nu}e^{-r'^2/8},
\]
where we used $r'-r\ge r'/2$ (when $r'\ge2$). The remaining piece $R<r'<\min\{2,1/r\}$ is nonempty only when $R<2$,
has length at most $2$, and on it $p^{(\beta')}_1\le C_\nu$ (the density is bounded), so it contributes at most
$C_\nu\le C_\nu e^{-cR^2}$ (on this range $R\ge1$). For $r'\ge1/r$ we have $z\ge1$, hence
$I_\nu(z)\le C_\nu z^{-1/2}e^{z}$ gives
$p^{(\beta')}_1(r,r')\le C_\nu\,r^{-\nu-1/2}r'^{\nu+1/2}e^{-(r-r')^2/2}
\le C_\nu\,r^{-\nu-1/2}r'^{\nu+1/2}e^{-r'^2/8}$. The second inequality uses $r'\ge2r$: when $r\le1/\sqrt2$ it holds automatically from $r'\ge1/r$; when $r>1/\sqrt2$, on the residual piece $1/r\le r'<2r$ we have $p_1\le C_\nu$ and length $\le2r$, contributing $\le C_\nu\le C\,r^2$ (since $r^2>\frac12$ on this range). Integrating over the pieces gives
\[
\int_R^{1/r}p^{(\beta')}_1(r,r')\dd r'\le C_\nu\int_R^\infty r'^{1+2\nu}e^{-r'^2/8}\dd r'
\le C_\nu e^{-cR^2},
\]
\[
\int_{1/r}^\infty p^{(\beta')}_1(r,r')\dd r'\le C_\nu r^{-\nu-1/2}\int_{1/r}^\infty
r'^{\nu+1/2}e^{-r'^2/8}\dd r'\le C_\nu r^{-\nu-1/2}e^{-c/r^2},
\]
and the same two bounds also hold for $p^{(\beta')}_1(0,r')=r'^{1+2\nu}\iota(0)e^{-r'^2/2}$. Taking $R=r^{-1/2}$,
both contribute at most $Cr^{2}$ ($r\le1$), since the exponentials $e^{-c/r}$ and $e^{-c/r^2}$ beat any power of $1/r$.
Adding the two regions gives $W(r)\le Cr^{2}$ for $r\le1$.

\emph{Conclusion.} Combining $W(r)\le\min\{2,Cr^{2}\}$ gives \eqref{eq:W}, and the formula for $\Phi$ follows from
$|\Phi(r)-\Phi(0)|\allowbreak\le\int|p^{(\beta')}_1(r,r')-p^{(\beta')}_1(0,r')|\allowbreak|\psi(r')|\dd r'$.
\end{proof}

\begin{lemma}[Tails of weighted differences and kernel differences]\label{lem:weighted}
Let
\[
\mathcal V(r):=\int_0^\infty\bigl|p^{(\widetilde\beta)}_1(r,r')-p^{(\widetilde\beta)}_1(0,r')\bigr|\,r'^{4/p}\dd r' .
\]
Then
\[
\mathcal V(r)\le C\max\{r^{2},\,r^{4/p}\},
\]
and for $0\le r_0\le R$,
\[
\int_R^\infty\bigl|p^{(\widetilde\beta)}_1(r_0,r')-p^{(\widetilde\beta)}_1(0,r')\bigr|\dd r'
\le C\begin{cases}r_0^{2}\,e^{-cR^{2}}, & r_0\le1,\\ e^{-cR^{2}}, & 1\le r_0\le R/2,\\ 1, & R/2\le r_0\le R,\end{cases}
\]
where $c>0$ and $C$ depend only on $\nu$.
\end{lemma}
\begin{proof}
\emph{Bound for $\mathcal V$.} For $r\ge1$ let $q:=4/p$. From $r'\le r+|r'-r|$ we get $r'^{q}\le2^{q-1}\bigl(r^{q}+|r'-r|^{q}\bigr)$, hence
\[
\int p_1(r,r')r'^{q}\dd r'\le 2^{q-1}r^{q}+2^{q-1}\E_r|\widehat R_1-r|^{q}.
\]
For the second term: let $\widehat R$ be $\mathrm{BES}(\widetilde\beta)$ (i.e., the process whose transition density is $p^{(\widetilde\beta)}_1$), and $\widehat Z:=\widehat R^2$; then $\dd\widehat Z=\widetilde\beta\dd t+2\sqrt{\widehat Z}\dd B$, i.e., $\widehat Z_t=r^2+\widetilde\beta t+2M_t$, where $M_t:=\int_0^t\sqrt{\widehat Z_s}\dd B_s$ is a martingale and $\langle M\rangle_t=\int_0^t\widehat Z_s\dd s$ (first stopping at $\tau_n:=\inf\{t:\widehat Z_t\ge n\}$ makes the following formulas legitimate, the resulting estimates are independent of $n$, and then we let $n\to\infty$). Let $\mathcal A:=\E\bigl(\int_0^1\widehat Z_s\dd s\bigr)^{q/2}$. On the one hand, from $\int_0^1\widehat Z_s\dd s\le r^2+\widetilde\beta+2\sup_{s\le1}|M_s|$ and $(a+b)^{q/2}\le C_q(a^{q/2}+b^{q/2})$ we get
\[
\mathcal A\le C_q\bigl(r^{q}+\widetilde\beta^{q/2}+\E\sup_{s\le1}|M_s|^{q/2}\bigr);
\]
Then by the Doob maximal inequality (exponent $q/2>1$), the BDG inequality (exponent $q/2\in(1,2)$), and Jensen's inequality ($x\mapsto x^{1/2}$ concave, taking $Y:=\langle M\rangle_1^{q/2}$), we get
\[
\E|M_1|^{q/2}\le C_q\,\E\langle M\rangle_1^{q/4}
=\ C_q\,\E\bigl(Y^{1/2}\bigr)\le C_q\bigl(\E Y\bigr)^{1/2}=C_q\mathcal A^{1/2},
\]
hence $\mathcal A\le C_q\bigl(r^{q}+\widetilde\beta^{q/2}+\mathcal A^{1/2}\bigr)$, and by Young's inequality $\mathcal A\le C_q(1+r^{q})$. On the other hand, by the BDG inequality (exponent $q\in(2,4)$) we get $\E|M_1|^{q}\le C_q\mathcal A$, hence
\[
\E|\widehat Z_1-r^2|^{q}\le C_q\bigl(\widetilde\beta^{q}+\E|M_1|^{q}\bigr)\le C_q(1+r^{q}).
\]
Then from $|\widehat R_1-r|=\dfrac{|\widehat Z_1-r^2|}{\widehat R_1+r}\le\dfrac{|\widehat Z_1-r^2|}{r}$ we get $\E_r|\widehat R_1-r|^{q}\le C_q$ ($r\ge1$, \emph{independent of $r$}). Thus
$\int p_1(r,r')r'^{q}\dd r'\le2^{q-1}r^{q}+2^{q-1}C_q\le C(1+r^{q})\le Cr^{q}$.
Also $\int p_1(0,r')r'^{4/p}\dd r'<\infty$, hence $\mathcal V(r)\le Cr^{4/p}$.
For $r\le1$, on $r'\le1/r$ we have $rr'\le1$, so by the expansion in the proof of Lemma~\ref{lem:entranceLip} ($|\Xi-1|\le Cr^{2}(1+r'^{2})$) we get
$|p_1(r,r')-p_1(0,r')|\le Cr^{2}(1+r'^{2})p_1(0,r')$, hence
\[
\int_0^{1/r}\bigl|p_1(r,r')-p_1(0,r')\bigr|r'^{4/p}\dd r'\le Cr^{2}\int_0^\infty p_1(0,r')(1+r'^{2})r'^{4/p}\dd r'\le Cr^{2}.
\]
On $r'\ge1/r$ we have $z:=rr'\ge1$. If $r\le1/\sqrt2$, then $1/r\ge2r$, and we use the bounds from the proof of Lemma~\ref{lem:entranceLip}, $p_1(r,r')\le Cr^{-\nu-1/2}r'^{\nu+1/2}\allowbreak e^{-r'^2/8}$ and $p_1(0,r')\le Cr'^{1+2\nu}\allowbreak e^{-r'^2/2}$; taking $A:=\nu+\frac12+\frac4p$ and noting $\sup_{r'\ge0}r'^{A}e^{-r'^2/16}<\infty$, we get
\[
\int_{1/r}^\infty\bigl|p_1(r,r')-p_1(0,r')\bigr|r'^{4/p}\dd r'\le C(1+r^{-\nu-1/2})e^{-c/r^{2}}\le Cr^{2}.
\]
If $r>1/\sqrt2$, split $\int_{1/r}^\infty$ into $\int_{1/r}^{2r}+\int_{2r}^\infty$: for the former both kernels are $\le C$ (the density is bounded), the interval has length $\le2r$, and the weight is $\le(2r)^{4/p}$, contributing $\le Cr^{1+4/p}\le Cr^{2}$; for the latter we use the Gaussian bound above. Hence $\mathcal V(r)\le Cr^{2}$.

\emph{Tails.} Let $r_0\le R$. First assume $r_0\le1$, and split $[R,\infty)$ into two pieces at $1/r_0$.
\emph{First piece $R\le r'\le1/r_0$} (nonempty when $r_0R\le1$): here $r_0r'\le1$, so by $|\Xi-1|\le Cr^{2}(1+r'^{2})$ obtained on $\{r^2r'^2\le1\}$ in the proof of Lemma~\ref{lem:entranceLip} we get
\[
\bigl|p_1(r_0,r')-p_1(0,r')\bigr|\le Cr_0^{2}(1+r'^{2})p_1(0,r').
\]
and $p_1(0,r')=r'^{1+2\nu}\iota(0)e^{-r'^2/2}$ is an explicit expression, hence
\[
\int_R^\infty(1+r'^{2})p_1(0,r')\dd r'=\iota(0)\int_R^\infty(1+r'^{2})r'^{1+2\nu}e^{-r'^2/2}\dd r'\le Ce^{-cR^{2}}
\]
(for $R\le1$ the right side is $\ge e^{-c}$, so we just absorb the constant), so the integral over this piece is $\le Cr_0^{2}e^{-cR^{2}}$.
\emph{Second piece $r'\ge\max\{R,1/r_0\}$}: here $r_0r'\ge1$, so from $I_\nu(r_0r')\le C(r_0r')^{-1/2}e^{r_0r'}$ we get
\[
p_1(r_0,r')\le Cr_0^{-\nu-1/2}r'^{\nu+1/2}e^{-(r'-r_0)^2/2};
\]
Substituting back $r_0^{-\nu-1/2}=(r_0r')^{-\nu-1/2}r'^{\nu+1/2}\le r'^{\nu+1/2}$ (since $r_0r'\ge1$), we get
$p_1(r_0,r')\le Cr'^{1+2\nu}e^{-(r'-r_0)^2/2}$; similarly $p_1(0,r')\le Cr'^{1+2\nu}e^{-r'^2/2}$. Also, for $r_0\le1$ we have $(r'-r_0)^2\ge\frac12r'^2-r_0^2$, hence the difference of the two kernels
\[
\bigl|p_1(r_0,r')-p_1(0,r')\bigr|\le Cr'^{1+2\nu}e^{-r'^2/4}.
\]
Finally, $r_0r'\ge1$ gives $r'^{2}\le r_0^{2}(1+r'^{4})$, hence
\[
\bigl|p_1(r_0,r')-p_1(0,r')\bigr|\le Cr_0^{2}(1+r'^{4})r'^{2\nu-1}e^{-r'^2/4},
\qquad
\int_{\max\{R,1/r_0\}}^\infty\le Cr_0^{2}e^{-cR^{2}},
\]
where the last step uses the integrability of $(1+r'^4)r'^{2\nu-1}e^{-r'^2/4}$ on $[R,\infty)$ and the Gaussian tail ($2\nu-1>-1$, and for $R\le1$ we absorb the constant). If $1\le r_0\le R/2$, then $r'\ge R\ge2r_0$, and integrating the two kernels separately gives $\le Ce^{-cR^{2}}$; if $R/2\le r_0\le R$, then $\int|p_1-p_1(0)|\le2$.
\end{proof}

\begin{lemma}[Odd part of the uniform cusp]\label{lem:cuspodd}
Let $f\in C^4_b$ be odd and $s\in(0,1]$. Then (for all $y\in\R$)
\[
\bigl|(P_sf)(y)-(P_sf)(0)-(P_sf)'(0)y\bigr|\ \le\ C\,\|f\|_{C^4}\,|y|^{p},
\]
where $C=C(\alpha,\sigma_0)$ and $\nu$ is as at the beginning of this section.
\end{lemma}
\begin{proof}
Set $\theta:=s^{1/p}\in(0,1]$ and $f_\theta(z):=f(\theta z)$. By self-similarity (see the proof of Lemma~\ref{lem:fsmoments}),
$X^{y}_s\overset{\rm law}{=}\theta X^{y/\theta}_1$; therefore, letting $\zeta:=y/\theta$,
\[
(P_sf)(y)=\E f_\theta\bigl(X^{\zeta}_1\bigr)=(P_1f_\theta)(\zeta),
\]
and by Lemma~\ref{lem:sym} we have $(P_sf)(0)=(P_1f_\theta)(0)=0$, and
$(P_sf)'(0)\,y=(P_1f_\theta)'(0)\,\zeta$ (by the chain rule, since $(P_sf)(y)=(P_1f_\theta)(y/\theta)$;
the existence of $(P_1f_\theta)'(0)$ is given by the limit computation below, which uses the oddness from Lemma~\ref{lem:sym} and the continuity from Lemma~\ref{lem:besselC1}).

Below we need only consider $y>0$ (hence $\zeta>0$): $P_sf$ is odd, and the case $y<0$ reduces to the case $y>0$ by $y\mapsto-y$ ($P_sf(y)-(P_sf)'(0)y$ and $|y|^{p}$ both change sign under $y\mapsto-y$, so the absolute-value estimates are unchanged); moreover, Lemma~\ref{lem:htrans} itself is stated only for $y>0$.

The function $f_\theta$ is odd, and $\|f_\theta\|_{C^2}\le\|f\|_{C^2}\le\|f\|_{C^4}$. Applying
Lemma~\ref{lem:htrans} at $s=1$: $(P_1f_\theta)(\zeta)=r_0^{2-\delta}\Phi(r_0)$, where
\[
r_0:=\frac2\gamma|\zeta|^{p/2},\qquad
\Phi(r):=\int_0^\infty p^{(\widetilde\beta)}_1(r,r')\psi_\theta(r')\dd r',\qquad
\psi_\theta(r):=\frac{f_\theta\bigl((\gamma^2r^2/4)^{1/p}\bigr)}{r^{2-\delta}} .
\]
Since $\zeta>0$ and $r_0^{2-\delta}=(2/\gamma)^{2-\delta}\zeta$ (because $\frac p2(2-\delta)=1$), and by Lemma~\ref{lem:besselC1}, $\Phi$ is continuous at $0$,
\[
(P_1f_\theta)'(0+)=\lim_{\zeta\downarrow0}\frac{(P_1f_\theta)(\zeta)}{\zeta}
=\Bigl(\frac2\gamma\Bigr)^{2-\delta}\Phi(0);
\]
$P_1f_\theta$ is odd, so the same holds for $\zeta<0$. Therefore, \emph{exactly},
\[
(P_sf)(y)-(P_sf)(0)-(P_sf)'(0)y=r_0^{\,2-\delta}\bigl(\Phi(r_0)-\Phi(0)\bigr).
\]
we estimate $\Phi(r_0)-\Phi(0)$ below using Lemma~\ref{lem:weighted}. Write
\[
\psi_\theta(r)=\theta c_1+\varrho_\theta(r),\qquad c_1:=\Bigl(\frac{\gamma^2}4\Bigr)^{1/p}f'(0),
\]
then from $f(w)=f'(0)w+\frac{f'''(0)}{6}w^{3}+O(\|f\|_{C^4}w^{4})$ ($w=\theta z$) and $z=(\gamma^2r^2/4)^{1/p}$: when $r\le R_A:=\frac2\gamma\theta^{-p/2}$ (i.e., $\theta z\le1$),
\[
|\varrho_\theta(r)|\le C\|f\|_{C^4}\,\theta^{3}r^{4/p}.
\]
By the definition of $\Phi$ (linearity),
\[
\Phi(r_0)-\Phi(0)=\int_0^\infty\bigl[p_1(r_0,r')-p_1(0,r')\bigr]\psi_\theta(r')\dd r' .
\]
Substituting $\psi_\theta=\theta c_1+\varrho_\theta$ and using that both kernels are probability densities, we have $\int_0^\infty[p_1(r_0,r')-p_1(0,r')]\dd r'=1-1=0$, so the constant term integrates to zero over the whole line and \emph{cancels exactly}, hence
\[
\Phi(r_0)-\Phi(0)=\int_0^\infty\bigl[p_1(r_0,r')-p_1(0,r')\bigr]\varrho_\theta(r')\dd r' .
\]
On $r'\le R_A$ we use $|\varrho_\theta|\le C\|f\|_{C^4}\theta^{3}r'^{4/p}$; on $r'\ge R_A$ we use $|\varrho_\theta|\le|\psi_\theta|+\theta|c_1|\le C\|f\|_{C^4}\theta$ (this holds for \emph{all} $r$: $z(r)/r^{2-\delta}=(\gamma/2)^{2/p}$ is a constant, so $|f(\theta z)|\le\|f'\|_\infty\theta z$ gives $|\psi_\theta|\le\|f'\|_\infty(\gamma^2/4)^{1/p}\theta$). Hence
\begin{equation}\label{eq:phi-bound}
\bigl|\Phi(r_0)-\Phi(0)\bigr|\le C\|f\|_{C^4}\bigl[\theta^{3}\mathcal V(r_0)+\theta\,\rho_{R_A}(r_0)\bigr],
\qquad \rho_R(r_0):=\int_R^\infty\bigl|p_1(r_0,r')-p_1(0,r')\bigr|\dd r' .
\end{equation}

\emph{The case $|y|\ge1$.} If $|y|\ge1$, then $|(P_sf)(y)|\le\|f\|_\infty$, and uniformly for $s\in(0,1]$ we have $|(P_sf)'(0)|\le C\|f\|_{C^4}$ (by the chain rule $(P_sf)'(0)=\theta^{-1}\bigl(\frac2\gamma\bigr)^{2-\delta}\Phi(0)$, $|\Phi(0)|\le\|\psi_\theta\|_\infty$, and $\|\psi_\theta\|_\infty\le\|f'\|_\infty(\gamma^2/4)^{1/p}\theta$, with $\theta$ and $\theta^{-1}$ cancelling), hence
\[
\bigl|(P_sf)(y)-(P_sf)'(0)y\bigr|\le C\|f\|_{C^4}(1+|y|)\le C\|f\|_{C^4}|y|^{p}
\]
($p>1$). So we need only consider $0<r_0\le R_A$ (equivalently $0<y\le1$), in which case the goal is $|y|^{p}=\theta^{p}|\zeta|^{p}=(\frac\gamma2)^2\theta^pr_0^{2}$.

Below we write $R_s(y):=(P_sf)(y)-(P_sf)(0)-(P_sf)'(0)y$, i.e., the remainder in Remark~\ref{rem:pairing-form}\footnote{Note: the $R_s$ here is a function of $y$, distinct from the value at time $s$ of the Bessel process $R=(2/\gamma)|X|^{p/2}$ and from the threshold $R_A=\frac2\gamma\theta^{-p/2}$.}.

\emph{Three pieces.} By \eqref{eq:phi-bound}, $\lvert R_s(y)\rvert=r_0^{2/p}\lvert\Phi(r_0)-\Phi(0)\rvert\le C\|f\|_{C^4}\bigl[\theta^{3}r_0^{2/p}\mathcal V(r_0)+\theta r_0^{2/p}\rho_{R_A}(r_0)\bigr]$; below we split into three pieces according to $r_0$ and verify piecewise that \emph{both terms} in the bracket are $\le C|y|^{p}$ (note $(\frac\gamma2)^2\theta^pr_0^{2}=|y|^{p}$).

\emph{(i) $r_0\le1$.} Here $\mathcal V\le Cr_0^{2}$ (Lemma~\ref{lem:weighted}) and $\rho_{R_A}\le Cr_0^{2}e^{-cR_A^{2}}$ (same lemma, first line), hence
\[
\frac{\theta^{3}r_0^{2/p}\mathcal V}{|y|^{p}}\le C\theta^{3-p}r_0^{2/p}\le C,\qquad
\frac{\theta r_0^{2/p}\rho_{R_A}}{|y|^{p}}\le C\theta^{1-p}r_0^{2/p}e^{-cR_A^{2}}\le C\theta^{1-p}e^{-c/\theta^{p}}\le C
\]
(the second formula uses $r_0^{2/p}\le1$ (since $r_0\le1$) and $R_A^{2}\asymp\theta^{-p}$; and $\theta^{1-p}e^{-c/\theta^{p}}$ is \emph{bounded} on $\theta\in(0,1]$ and tends to $0$ as $\theta\downarrow0$).

\emph{(ii) $1\le r_0\le R_A/2$.} Here $\mathcal V\le Cr_0^{4/p}$ and $\rho_{R_A}\le Ce^{-cR_A^{2}}$ (second line of Lemma~\ref{lem:weighted}), hence
\[
\frac{\theta^{3}r_0^{2/p}\mathcal V}{|y|^{p}}\le C\theta^{3-p}r_0^{6/p-2}\le C\theta^{3-p}R_A^{6/p-2}=C,\qquad
\frac{\theta r_0^{2/p}\rho_{R_A}}{|y|^{p}}\le C\theta^{1-p}r_0^{2/p-2}e^{-cR_A^{2}}\le C\theta^{1-p}e^{-c/\theta^{p}}\le C
\]
(the first formula uses $r_0\le R_A$ and $R_A^{6/p-2}=(\frac2\gamma)^{6/p-2}\theta^{-(3-p)}$; the second uses $r_0\ge1$, hence $r_0^{2/p-2}\le1$, with boundedness as above).

\emph{(iii) $R_A/2\le r_0\le R_A$.} Here $\rho_{R_A}\le2$ (third line of Lemma~\ref{lem:weighted}), hence
\[
\frac{\theta r_0^{2/p}\rho_{R_A}}{|y|^{p}}\le C\theta^{1-p}r_0^{2/p-2}\le C\theta^{1-p}(R_A/2)^{2/p-2}=C;
\]
and $\mathcal V\le C\max\{r_0^{2},r_0^{4/p}\}$ gives $\dfrac{\theta^{3}r_0^{2/p}\mathcal V}{|y|^{p}}\le C\theta^{3-p}r_0^{2/p-2}\max\{r_0^{2},r_0^{4/p}\}\le C$ (using $r_0^{2}$ for $r_0\le1$, and $r_0^{4/p}$ with $r_0\le R_A$ for $r_0\ge1$).

The three pieces cover the whole $0<r_0\le R_A$ (if $R_A/2<1$ the middle piece is empty and (i) already covers it), and in each piece both terms are $\le C|y|^{p}$.

Combining the three pieces gives $|R_s(y)|\le C\|f\|_{C^4}|y|^{p}$ (\emph{for all $y$, with the constant independent of $y,s$}). The above was proved for $y>0$; the case $y<0$ reduces to the case $y>0$ by the oddness of $P_sf$ as stated at the beginning, and the bound with the same $|y|$ is unchanged.
\end{proof}

\subsubsection{Even Part: Fractional-Power Expansion and Exact Moments}

For even $f$, the cusp arises from the non-centrality of the CIR law, and the point is that the fractional power of $u=|X|^p$ \emph{exactly}
reproduces the moments of $|X^y_s|$.

\begin{lemma}[Moment expansion]\label{lem:evenexp}
Let $f\in C^4_b$ be even, and set $g(u):=f(u^{1/p})$ for $u\ge0$. Then there exists $\varrho:(0,\infty)\to\R$ such that
\[
g(u)=f(0)+\tfrac12f''(0)\,u^{2/p}+\varrho(u),\qquad
|\varrho(u)|\le C\|f\|_{C^4}\,u^{4/p}\quad(0<u\le2),
\]
\[
|\varrho(u)|\le 2\|f\|_\infty+\tfrac12\|f''\|_\infty u^{2/p}\quad(u>0),\qquad
|\varrho'(u)|\le C\|f\|_{C^4}\,u^{2/p-1}\quad(\text{\emph{every} }u>0).
\]
Moreover, for each $s>0$ and $y\in\R$, let $U_s:=|X^y_s|^p$ (the same quantity as $U=|X|^p$ in \S\ref{sec:mom}; here we only make the time and initial value explicit),
\begin{equation}\label{eq:even-rem}
(P_sf)(y)-f(0)-\tfrac12f''(0)\,\E\bigl[(X^y_s)^2\bigr]=\E\bigl[\varrho(U_s)\bigr].
\end{equation}
\end{lemma}
\begin{proof}
Taylor's formula with integral remainder at $0$, 
$f(z)=f(0)+\frac12f''(0)z^2+\int_0^z\frac{(z-t)^3}{6}f^{(4)}(t)\dd t$ shows:
for all $z\in\R$ we have $|f(z)-f(0)-\frac12f''(0)z^2|\le\frac1{24}\|f^{(4)}\|_\infty z^4$. Substituting $z=u^{1/p}$ (so $z^4=u^{4/p}$) gives the first bound ($0<u\le2$); from $|f(z)|\le\|f\|_\infty+\frac12\|f''\|_\infty z^2$ we get the second bound (for all $u>0$). We now prove the third bound (for $\varrho'$): for even $f$, as $z\to0$ we have $f'(z)=f''(0)z+O(\|f\|_{C^4}z^3)$, hence
\[
\varrho'(u)=\frac1p f'\bigl(u^{1/p}\bigr)u^{1/p-1}-\frac1p f''(0)u^{2/p-1}
=\frac1p\,u^{1/p-1}\bigl[f'\bigl(u^{1/p}\bigr)-f''(0)u^{1/p}\bigr]
=O\bigl(\|f\|_{C^4}u^{4/p-1}\bigr),
\]
and for $u\in(0,1]$ we have $|\varrho'(u)|\le C\|f\|_{C^4}u^{2/p-1}$, because here $u^{4/p-1}\le u^{2/p-1}$. For
$u\ge1$ we instead use $\varrho'(u)=g'(u)-\frac1p f''(0)u^{2/p-1}$, where
$|g'(u)|=\frac1p|f'(u^{1/p})|u^{1/p-1}\le\frac1p\|f'\|_\infty u^{1/p-1}\le\|f'\|_\infty u^{2/p-1}$,
hence the third bound holds for all $u>0$. Finally we prove \eqref{eq:even-rem}: from $U_s^{1/p}=|X^y_s|$ ($f$ even, so $f(|X^y_s|)=f(X^y_s)$) and $U_s^{2/p}=|X^y_s|^{2}=(X^y_s)^2$, the right side of \eqref{eq:even-rem} equals $\E f(X^y_s)-f(0)-\frac12f''(0)\E[(X^y_s)^2]$, which is its left side.
\end{proof}
%
%\begin{lemma}[The cusp at the time endpoint $1$, even data]\label{lem:cusp1}
%Let $f\in C^4_b$ be even with $\|f\|_{C^4}\le1$. Then for all $\zeta\in\R$,
%\[
%\bigl|\E f(X^{\zeta}_1)-\E f(X^{0}_1)\bigr|\ \le\ C\,|\zeta|^{p}.
%\]
%\end{lemma}
%\begin{proof}
%By Lemma~\ref{lem:cir}, $U_1=\frac{\gamma^2}{2}G(\frac\delta2+J)$, where $m=\frac{2|\zeta|^p}{\gamma^2}$;
%write $c:=\gamma^2/2$ and $g(u):=f(u^{1/p})$. By the Poisson mixture,
%\[
%\E f(X^\zeta_1)-\E f(X^0_1)
%=\sum_{j\ge1}\pi_j(m)\Bigl[\E g\bigl(cG(\tfrac\delta2+j)\bigr)-\E g\bigl(cG(\tfrac\delta2)\bigr)\Bigr].
%\]
%the absolute values of both $g$-expectations are at most $\|g\|_\infty=\|f\|_\infty\le1$, so the quantity in each bracket
%is at most $2$, and $\sum_{j\ge1}\pi_j(m)=1-e^{-m}\le m$. Hence the left side is at most
%$2m=4|\zeta|^{p}/\gamma^2\le C|\zeta|^{p}$ (for all $\zeta\in\R$, with no upper bound needed).
%\end{proof}

\begin{lemma}[Even part of the uniform cusp]\label{lem:cuspeven}
Let $f\in C^4_b$ be even, $s\in(0,1]$, and $|y|\le1$. Then
\[
\bigl|(P_sf)(y)-(P_sf)(0)\bigr|\ \le\ C\,\|f\|_{C^4}\,|y|^{p},
\]
where $C=C(\alpha,\sigma_0)$; in particular, the bound is uniform in $s$.
\end{lemma}
\begin{proof}
For $u\ge0$ set $g(u):=f(u^{1/p})$, $c_0:=\gamma^2s/2$, $a:=\delta/2$, and $m:=2|y|^{p}/(\gamma^2s)$; then by
Lemma~\ref{lem:cir}
\[
U^y_s\overset{\rm law}{=}c_0G(a+J),\qquad U^0_s\overset{\rm law}{=}c_0G(a),
\qquad J\sim\mathrm{Poisson}(m),
\]
where the Gamma variable is independent of $J$. Since $\sum_{j\ge0}\pi_j(m)=1$,
\begin{equation}\label{eq:even-mixture}
(P_sf)(y)-(P_sf)(0)=\E\bigl[g(U^y_s)\bigr]-\E\bigl[g(U^0_s)\bigr]
=\sum_{j\ge1}\pi_j(m)\bigl[A_j-A_0\bigr],\qquad
A_j:=\E\bigl[g\bigl(c_0G(a+j)\bigr)\bigr].
\end{equation}
write $g(u)=f(0)+\tfrac12f''(0)u^{2/p}+\varrho(u)$ ($\varrho$ is the remainder from Lemma~\ref{lem:evenexp}). The constant term cancels in $A_j-A_0$. The quadratic term
contributes $\tfrac12f''(0)c_0^{2/p}\bigl[\E G(a+j)^{2/p}-\E G(a)^{2/p}\bigr]$,
and summing it with weights $\pi_j(m)$ (using $\sum_j\pi_j(m)=1$ and applying Lemma~\ref{lem:cir} again)
gives exactly
\[
\tfrac12f''(0)\Bigl(\E|X^y_s|^{2}-\E|X^0_s|^{2}\Bigr)
=\tfrac12f''(0)\,s^{2/p}\bigl(m_2(\zeta)-m_2(0)\bigr),\qquad \zeta=|y|/s^{1/p},
\]
and by the increment bound from Lemma~\ref{lem:fsmoments} (with $k=1$, i.e.,
$|m_2(\zeta)-m_2(0)|\le C(\zeta^{p}+\zeta^{2})$), for $|y|\le1$ it is at most $C\|f\|_{C^4}|y|^{p}$, because
$s^{2/p}\zeta^{p}=s^{2/p-1}|y|^{p}\le|y|^{p}$ and $s^{2/p}\zeta^{2}=|y|^{2}\le|y|^{p}$. Therefore
\begin{equation}\label{eq:even-rho}
(P_sf)(y)-(P_sf)(0)=\tfrac12f''(0)\bigl(\E|X^y_s|^{2}-\E|X^0_s|^{2}\bigr)
+\sum_{j\ge1}\pi_j(m)\Bigl[\E\varrho\bigl(c_0G(a+j)\bigr)-\E\varrho\bigl(c_0G(a)\bigr)\Bigr].
\end{equation}
The first term was already estimated as $\le C\|f\|_{C^4}|y|^{p}$ by the increment bound in the previous paragraph. By Lemma~\ref{lem:evenexp}, for \emph{each} $u>0$ we have $|\varrho'(u)|\le C\|f\|_{C^4}u^{2/p-1}$. Let $q:=2/p>1$. By the coupling of independent summands $G(a+j)=G(a)+G(j)$, for
$u:=c_0G(a)>0$ and $v:=c_0G(j)>0$ we use the \emph{mean value theorem} ($\varrho\in C^1(0,\infty)$); there exists $\xi\in(u,u+v)$ such that
\[
\bigl|\varrho(u+v)-\varrho(u)\bigr|=|\varrho'(\xi)|\,v\le C\|f\|_{C^4}\,\xi^{q-1}v\le C\|f\|_{C^4}\,(u+v)^{q-1}v,
\]
the last step uses $\xi\le u+v$ and $q-1>0$; then from $(u+v)^{q-1}\le C_q\bigl(u^{q-1}+v^{q-1}\bigr)$ we get
\[
\bigl|\varrho(u+v)-\varrho(u)\bigr|\le C_q\|f\|_{C^4}\bigl(u^{q-1}v+v^{q}\bigr).
\]
Taking expectation ($u=c_0G(a)$ and $v=c_0G(j)$ are independent, and $\E G(j)=j$) and using Lemma~\ref{lem:pg}(i) (note $q-1=2\alpha/p>0$, so $\Gamma(a+q-1)/\Gamma(a)<\infty$),
\[
\E\bigl[u^{q-1}v+v^{q}\bigr]=c_0^{q}\Bigl(\frac{\Gamma(a+q-1)}{\Gamma(a)}\,j+\frac{\Gamma(j+q)}{\Gamma(j)}\Bigr),
\]
hence
\[
\bigl|\E\varrho\bigl(c_0G(a+j)\bigr)-\E\varrho\bigl(c_0G(a)\bigr)\bigr|\le C\|f\|_{C^4}c_0^{q}\Bigl(\frac{\Gamma(j+q)}{\Gamma(j)}
+\frac{\Gamma(a+q-1)}{\Gamma(a)}\,j\Bigr)\le C\|f\|_{C^4}c_0^{q}\bigl(j^{q}+j\bigr).
\]
Summing with weights $\pi_j(m)$ and using Lemma~\ref{lem:pg}(iv),
\[
\sum_{j\ge1}\pi_j(m)\bigl|\E\varrho\bigl(c_0G(a+j)\bigr)-\E\varrho\bigl(c_0G(a)\bigr)\bigr|\le C\|f\|_{C^4}c_0^{q}\bigl(m^{q}+m\bigr)
=C\|f\|_{C^4}\Bigl[\bigl(c_0m\bigr)^{q}+c_0^{q}m\Bigr].
\]
Now $c_0m=|y|^{p}$ (since $c_0=\gamma^{2}s/2$ and $m=2|y|^{p}/(\gamma^{2}s)$), hence $(c_0m)^{q}=|y|^{2}\le C|y|^{p}$, because
$|y|\le1$; and $c_0^{q}m=C|y|^{p}s^{2/p-1}=C|y|^{p}s^{2\alpha/p}\le C|y|^{p}$, because $2/p-1=2\alpha/p>0$
and $s\le1$. Combining \eqref{eq:even-rho} with the bound for the quadratic term established above,
we obtain the conclusion.
\end{proof}
\begin{proof}[Proof of Theorem~\ref{thm:cusp}]
{\emergencystretch=1em Decompose $f=f_{\rm even}+f_{\rm odd}$. \emph{Even part}: the bound from Lemma~\ref{lem:cuspeven} together with $p>1$ gives the difference-quotient estimate
$\bigl|(P_sf_{\rm even})(y)-(P_sf_{\rm even})(0)\bigr|/|y|\le C\|f\|_{C^4}|y|^{p-1}\to0$ ($y\to0$),
hence $(P_sf_{\rm even})'(0)$ \emph{exists} and equals $0$; then Lemma~\ref{lem:cuspeven} gives
$|(P_sf_{\rm even})(y)-(P_sf_{\rm even})(0)|\le C\|f\|_{C^4}|y|^{p}$, where $C$ is independent of $s$ and $y$
(for $|y|\ge1$ we only need $\le2\|f\|_\infty\le2\|f\|_{C^4}|y|^{p}$); and Lemma~\ref{lem:cuspodd} (whose proof's limit computation already gives the existence of $(P_sf_{\rm odd})'(0)$) gives for all $y$
$|(P_sf_{\rm odd})(y)-(P_sf_{\rm odd})(0)-(P_sf_{\rm odd})'(0)y|\le C\|f\|_{C^4}|y|^{p}$.
Adding gives the conclusion. \par}
\end{proof}

\subsubsection{Other Cusp Lemmas}
Besides \ref{thm:cusp} obtained above, we need some analogous lemmas. This subsection states and proves them.

\begin{lemma}[Second derivative of the backward function]\label{lem:cuspder}
Let $f\in C^4_b$ and $s\in(0,T]$, and write $\phi_s:=P_sf$ (below we treat it as a function of the single variable $y$; see \ref{sec:ident} for notation). Then for each $y\ne0$
\begin{equation}\label{eq:u2}
\phi_s''(y)=\frac{\E\bigl[|X^{y}_s|^{2\alpha}\,f''(X^{y}_s)\bigr]}{|y|^{2\alpha}},
\end{equation}
Thus, taking $C_0=C_0(\alpha,\sigma_0,T)$ from Lemma~\ref{lem:fsmoments}, we have
\[
\bigl|\phi_s''(y)\bigr|\ \le\ \|f''\|_\infty\bigl(1+C_0\bigr)|y|^{-2\alpha}.
\qquad 0<|y|\le1,\ s\in(0,T] .
\]
This bound is uniform in $s$ and does not involve the cusp constant.
\end{lemma}
\begin{proof}
The generator of the fundamental solution is $L=a(x)\partial_x^2$, where
$a(x)=\frac12\sigma_0^2|x|^{2\alpha}$: here there is \emph{no first-order term}, because
$\dd X=\sigma_0|X|^{\alpha}\dd W$ has no drift. Since $f\in C^4_b$ need not have compact support and $Lf=af''$ grows at infinity, choose a smooth cutoff $\chi_R$ with $\chi_R=1$ on $|x|\le R$ and $\chi_R=0$ for $|x|\ge R+1$, and put $f_R:=f\chi_R$; then $\|f_R\|_{C^2}\le C\|f\|_{C^4}$ uniformly in $R$. Away from $x=0$ the diffusion is non-degenerate with smooth coefficients, so by parabolic smoothing $P_sf_R$ is smooth on $\R\setminus\{0\}$, with $(P_sf_R)''$ uniformly bounded on compact sets. The commutation $L(P_sf_R)=P_s(Lf_R)$ then follows by equating $\partial_s(P_sf_R)=L(P_sf_R)$ (semigroup property and the definition of the generator) with $\partial_s(P_sf_R)=P_s(Lf_R)$ (Dynkin's formula). Hence
\[
(P_sf_R)''(y)=\frac{P_s(Lf_R)(y)}{a(y)},\qquad y\ne0.
\]
To pass to the limit, fix a compact interval $I\subset(0,\infty)$ and $\varphi\in C_c^\infty(I)$. On $I$ the right-hand side is uniformly bounded in $R$ and converges pointwise to the continuous function $a^{-1}P_s(Lf)$. Two integrations by parts and the dominated convergence theorem therefore give
\[
\int_I P_sf(y)\,\varphi''(y)\dd y
=\int_I a(y)^{-1}P_s(Lf)(y)\,\varphi(y)\dd y .
\]
Thus the distributional second derivative of $P_sf$ on $I$ coincides with the continuous function $a^{-1}P_s(Lf)$; consequently $P_sf$ is twice continuously differentiable on $I$. Since $I$ was arbitrary, $P_sf$ is $C^2$ on $\R\setminus\{0\}$, and
\[
a(y)\,\partial_y^2(P_sf)(y)=L(P_sf)(y)=P_s(Lf)(y)=\E\bigl[a(X^y_s)f''(X^y_s)\bigr]
=\tfrac12\sigma_0^2\E\bigl[|X^y_s|^{2\alpha}f''(X^y_s)\bigr].
\]
Dividing by $a(y)=\frac12\sigma_0^2|y|^{2\alpha}$ gives \eqref{eq:u2}. To obtain this bound, we use
$r^{2\alpha}\le1+r^2$ (since $0<2\alpha<1$ and $r^{2\alpha}\le\max\{1,r^2\}$) and
the moment bound from Lemma~\ref{lem:fsmoments}, $\E|X^y_s|^{2}\le C(s^{2/p}+|y|^{2})\le C$ (holding for $|y|\le1$ and all $s\le T$), hence
$\E|X^y_s|^{2\alpha}\le1+\E|X^y_s|^2\le1+C_0$.
\end{proof}

\begin{lemma}[Gradient of $P_s(Lf)$, even data]\label{lem:outergrad-even}
Let $f\in C^4_b$ be even and $s\in(0,T]$, and set $h:=Lf=\frac12\sigma_0^2|x|^{2\alpha}f''(x)$. Then
\begin{equation}\label{eq:og_even}
\bigl|\partial_y(P_sh)(y)\bigr|\ \le\ C\,\|f\|_{C^4}\,|y|^{-1},
\qquad 0<|y|\le1,
\end{equation}
where $C=C(\alpha,\sigma_0,T)$ is independent of $s$.
\end{lemma}
\begin{proof}
Let $c_0=\gamma^2s/2\le c_\star:=\max\{1,\gamma^2T/2\}$, $a=\delta/2\in(0,\frac12)$, $\nu_0=a-1$, $u_0=|y|^p$,
$\theta=2\alpha/p\in(0,1)$, and for $u>0$ set $\tilde h(u):=h(u^{1/p})=\frac{\sigma_0^2}{2}u^{\theta}f''(u^{1/p})$.
By Lemma~\ref{lem:cir}, $U_s=|X^y_s|^p=c_0G(a+J)$, where $J\sim\mathrm{Poisson}(m)$ and $m=u_0/c_0$. By that lemma's non-central $\chi^2$ (equivalently Gamma--Poisson mixture) representation, the density of $U_s$ is
\[
f_s(u_0,u)=\frac{1}{c_0}\,e^{-(u+u_0)/c_0}\Bigl(\frac{u}{u_0}\Bigr)^{\nu_0/2}
I_{\nu_0}\Bigl(\frac{2\sqrt{u_0u}}{c_0}\Bigr),\qquad u,u_0>0,
\]
and it satisfies the exact identity
\begin{equation}\label{eq:kerid2}
\partial_{u_0}f_s=\frac{u}{u_0}\partial_uf_s+\frac{f_s}{u_0}\Bigl(\frac{u-u_0}{c_0}-\nu_0\Bigr)
\end{equation}
(both sides equal $f_s\bigl[-\frac{\nu_0}{2u_0}-\frac1{c_0}+\frac{z}{2u_0}I_{\nu_0}'(z)/I_{\nu_0}(z)\bigr]$, where
$z=2\sqrt{u_0u}/c_0$). Since $h$ is even and, by the law from Lemma~\ref{lem:cir}, depends on $y$ only through $u_0=|y|^p$, we have $(P_sh)(y)=\Phi(u_0)$, where
$\Phi(u_0)=\int_0^\infty f_s(u_0,u)\tilde h(u)\dd u$, and $\partial_yu_0=p|y|^{p-1}\mathrm{sgn}(y)$, hence
\begin{equation}\label{eq:ogchain}
\partial_y(P_sh)(y)=\frac{p}{y}\,u_0\,\Phi'(u_0).
\end{equation}
Substituting into \eqref{eq:kerid2} and integrating the first term by parts in $u$ (the boundary terms vanish:
at $0$ we have $f_s=O(u^{a-1})$ and $u\tilde h(u)=O(u^{1+\theta})$ with $a+\theta>0$, and at
$\infty$ we have $f_s=O(e^{-u/(2c_0)})$), then setting $W:=(U_s-u_0)/c_0$ we obtain
\begin{equation}\label{eq:ogsplit}
u_0\Phi'(u_0)=\underbrace{-\E\bigl[\partial_u(u\tilde h)(U_s)\bigr]}_{T_1}
+\underbrace{\E\bigl[(W-\nu_0)\tilde h(U_s)\bigr]}_{T_2}.
\end{equation}

\emph{First term.} Since $u\tilde h(u)=\frac{\sigma_0^2}{2}u^{1+\theta}f''(u^{1/p})$,
\[
\partial_u(u\tilde h)(u)=\tfrac{\sigma_0^2}{2}u^{\theta}\Bigl[(1+\theta)f''(u^{1/p})
+\tfrac1p u^{1/p}f'''(u^{1/p})\Bigr],
\]
hence $|\partial_u(u\tilde h)(u)|\le C\|f\|_{C^4}\bigl(u^\theta+u^{\theta+1/p}\bigr)$. From $\theta p=2\alpha\le2$
and $(\theta+1/p)p=2\alpha+1\le2$, Lemma~\ref{lem:fsmoments} (or $\E|X|^q\le1+\E|X|^2$ for $q\le2$) gives
$|T_1|\le C\|f\|_{C^4}$.

\emph{Second term.} The exact CIR mean gives $\E U_s=u_0+cs$, hence $\E W=2c/\gamma^2=\delta/2=\nu_0+1$
and $\E[W-\nu_0]=1$; also $\E W^2=a^2+a+2m$. Therefore
\[
T_2=\tilde h(u_0)+\E\bigl[(W-\nu_0)\bigl(\tilde h(U_s)-\tilde h(u_0)\bigr)\bigr]=:\tilde h(u_0)+R,
\]
and $|\tilde h(u_0)|=\frac{\sigma_0^2}{2}u_0^\theta|f''(|y|)|\le C\|f\|_{C^4}$, since $u_0^\theta=|y|^{2\alpha}\le1$.

\emph{Remainder, the case $m\ge1$.} On $\{|U_s-u_0|\le u_0/2\}$ we have $U_s\asymp u_0$, so by the mean value theorem in relative variables,
$|\tilde h(U_s)-\tilde h(u_0)|\le C\|f\|_{C^4}u_0^{\theta-1}|U_s-u_0|$$=C\|f\|c_0u_0^{\theta-1}|W|$; hence
\[
\E\bigl[|W-\nu_0|\,|\tilde h(U_s)-\tilde h(u_0)|;\{|U_s-u_0|\le u_0/2\}\bigr]
\le C\|f\|c_0u_0^{\theta-1}\,\E|W-\nu_0||W|
\le C\|f\|c_0u_0^{\theta-1}(1+m)
\le C\|f\|u_0^{\theta},
\]
here we used $\E|W-\nu_0||W|\le(\E|W-\nu_0|^2\E W^2)^{1/2}\le C(1+m)$ and $c_0m=u_0$. On the complementary event,
by Chebyshev's inequality $\PP(|U_s-u_0|>u_0/2)\le C\mathrm{Var}(U_s)/u_0^2\le Cc_0^2m/u_0^2=C/m$, and
$|\tilde h(U_s)-\tilde h(u_0)|\le C\|f\|(U_s^\theta+u_0^\theta)$; the Cauchy--Schwarz inequality together with
$\E W^2\le C(1+m)$ and $\E U_s^{2\theta}=\E|X^y_s|^{4\alpha}$$\le1+\E|X^y_s|^2\le C$ give the contribution
$\le C\|f\|(1+m)^{1/2}(C/m)^{1/2}=C\|f\|$. $|y|\le1$ (the lemma's assumption) gives $u_0^\theta\le1$, and (using $m\ge1$) $c_0u_0^{\theta-1}(1+m)\le Cu_0^\theta$,
hence $|R|\le C\|f\|_{C^4}$.

\emph{Remainder, the case $m\le1$.} Here $u_0\le c_0$ and $\E W^2\le C$. The elementary bounds
$|u^\theta-u_0^\theta|\le|u-u_0|^\theta$ and $|f''(u^{1/p})-f''(u_0^{1/p})|\le\|f'''\|\,|u-u_0|^{1/p}$ give
$|\tilde h(u)-\tilde h(u_0)|\le C\|f\|_{C^4}\bigl(c_0^\theta|W|^\theta+u_0^\theta c_0^{1/p}|W|^{1/p}\bigr)$, hence
$|R|\le C\|f\|\bigl(c_0^\theta+u_0^\theta c_0^{1/p}\bigr)\le C\|f\|\,c_\star^{\theta+1/p}$, since $c_0\le c_\star$ and
$u_0\le c_0$ gives $u_0^\theta c_0^{1/p}\le c_0^{\theta+1/p}\le c_\star^{\theta+1/p}$; this is absorbed into the
constant $C(\alpha,\sigma_0,T)$ in the statement of the lemma.

Combining the two terms of \eqref{eq:ogsplit} with \eqref{eq:ogchain} proves \eqref{eq:og_even}.
\end{proof}

\begin{lemma}[Gradient of $P_s(Lf)$, odd data]\label{lem:outergrad-odd}
Let $f\in C^4_b$ be odd and $s\in(0,T]$, and set $h:=Lf=\frac12\sigma_0^2|x|^{2\alpha}f''(x)$ (odd). Then
\begin{equation}\label{eq:og_odd}
\bigl|\partial_y(P_sh)(y)\bigr|\ \le\ C\,\|f\|_{C^4}\,|y|^{-1},
\qquad 0<|y|\le1,
\end{equation}
where $C=C(\alpha,\sigma_0)$ is independent of $s$.
\end{lemma}
\begin{proof}
Set $r_0:=\frac2\gamma|y|^{p/2}$, so $|y|^{p/2}=\frac\gamma2r_0$, and at $r=r_0$
$\partial_y=\frac{p}{\gamma}|y|^{p/2-1}\mathrm{sgn}(y)\,\partial_r$ (acting on the profile under \eqref{eq:psiform}; and the $\mathrm{sgn}(y)$ in $(P_sh)(y)=\mathrm{sgn}(y)r_0^{\,2-\delta}\Phi_s(r_0)$ below multiplies with it to give $1$).

\emph{The representation.} $h$ is odd but \emph{not} bounded ($|h(z)|\lesssim\|f\|_{C^4}|z|^{2\alpha}$), so we
must be careful about the assumptions of Lemma~\ref{lem:htrans}. That lemma is stated for odd $f\in C^2_b$, but
its derivation uses only oddness and \emph{the boundedness of $\psi$}: the map
$\psi\mapsto\int p^{(\widetilde\beta)}_s(r,r')\psi(r')\dd r'$ is bounded on $L^\infty$, and what uniqueness requires is
exactly the identity $w=h\hat w$ when $\hat w$ is bounded. Strictly speaking: first take the clamp $h_R:=(-R)\vee(h\wedge R)$ (bounded, and pointwise $h_R\to h$), apply the lemma to it (the corresponding $\psi_R$ is bounded),
then let $R\to\infty$---from $\E|h(X^y_s)|<\infty$, $\psi_R\to\psi$, and uniqueness of bounded solutions we get the identity. Taking $z(r):=(\gamma^2r^2/4)^{1/p}$, we have
\begin{equation}\label{eq:psiform}
\psi(r)=\frac{h(z(r))}{r^{2-\delta}}
=\frac{\sigma_0^2}{2}\Bigl(\frac{\gamma^2}{4}\Bigr)^{2\alpha/p}\frac{f''(z(r))}{r^{\delta}}
=A\,r^{-\delta}f''\bigl(z(r)\bigr),
\qquad A:=\frac{\sigma_0^2}{2}\Bigl(\frac{\gamma^2}{4}\Bigr)^{2\alpha/p},
\end{equation}
because $4\alpha/p-(2-\delta)=-\delta$. Since $f''$ is bounded, $\psi$ decays like $r^{-\delta}$ for $r\gg1$; on the other hand,
$f$ odd implies $f''$ is also odd, hence $f''(0)=0$ and $|f''(z)|\le\|f'''\|_\infty|z|$; thus from
$z(r)\asymp r^{2/p}$ and $2/p=2-\delta$ we get
\[
|\psi(r)|\le C\|f\|_{C^4}\,r^{-\delta}z(r)\le C\|f\|_{C^4}\,r^{\,2-2\delta}
\ \xrightarrow[r\downarrow0]{}\ 0 .
\]
Combining the two shows that $\psi$ is \emph{bounded} on $(0,\infty)$. Hence the identity from Lemma~\ref{lem:htrans} (whose derivation uses only the boundedness of $\psi$) applies to $h$ in the following form
\[
(P_sh)(y)=\mathrm{sgn}(y)\,r_0^{\,2-\delta}\Phi_s(r_0),\qquad
\Phi_s(r)=\int_0^\infty p^{(\widetilde\beta)}_s(r,r')\psi(r')\dd r',\qquad
\psi(r)=\frac{h\bigl((\gamma^2r^2/4)^{1/p}\bigr)}{r^{2-\delta}},
\]
so by \eqref{eq:psiform}
\begin{equation}\label{eq:psi}
|\psi(r)|\le C\|f\|_{C^4}\,r^{-\delta},
\end{equation}
it is integrable at $0$ because $\delta<1$. Differentiating \eqref{eq:psiform} gives
\begin{equation}\label{eq:psider}
\bigl|\psi'(r)\bigr|\le C\|f\|_{C^4}\bigl(r^{-(1+\delta)}+r^{\,4/p-3}\bigr),
\qquad
\bigl|\psi''(r)\bigr|\le C\|f\|_{C^4}\bigl(r^{-(2+\delta)}+r^{-2\delta}+r^{\,2-3\delta}\bigr),
\end{equation}
The second term comes from the factor $z(r)\,f'''(z(r))$; note that $f'''$ does not decay, so for $r\gg1$
the term $r^{4/p-3}$ dominates, and the naive bound $r^{-(1+\delta)}$ \emph{does not hold}. Moreover
$|y|^{p/2-1}r_0^{1-\delta}=(2/\gamma)^{1-\delta}$ is a constant, hence
\begin{equation}\label{eq:oddgoal}
\partial_y(P_sh)(y)=\frac{p}{\gamma}(2/\gamma)^{1-\delta}
\bigl[(2-\delta)\Phi_s(r_0)+r_0\Phi_s'(r_0)\bigr],
\end{equation}
and by \eqref{eq:oddgoal}, it suffices to prove
\begin{equation}\label{eq:oddtarget}
\bigl|r^{\,2-\delta}\bigl[(2-\delta)\Phi_s(r)+r\Phi_s'(r)\bigr]\bigr|\ \le\ C\|f\|_{C^4}
\qquad\text{at }r=r_0,
\end{equation}
because $r_0^{-(2-\delta)}=(\gamma/2)^{2/p}|y|^{-1}$.

\emph{Case A: $s\ge|y|^p$.} Here $r_0/\sqrt s\le 2/\gamma$, so Lemma~\ref{lem:besselC1} applies with
$R=2/\gamma$. Writing $p^{(\widetilde\beta)}_s(r,r')=s^{-1/2}p^{(\widetilde\beta)}_1(r/\sqrt s,r'/\sqrt s)$,
substituting $r'=\sqrt s\sigma$ and using $|\partial_1p_1(\rho,\sigma)|\le C_R\rho_0(\sigma)$ (where
$\rho_0\in L^1$), together with \eqref{eq:psi}, gives
\[
\bigl|\Phi_s(r)\bigr|\le C\|f\|s^{-\delta/2},\qquad
\bigl|\Phi_s'(r)\bigr|\le C\|f\|s^{-(1+\delta)/2},
\]
Thus taking $r=r_0\asymp|y|^{p/2}$ and $s\ge|y|^p$,
\[
r^{\,2-\delta}\bigl|\Phi_s\bigr|\le C\|f\|\,|y|^{\frac{p(2-\delta)}{2}}|y|^{-\frac{p\delta}{2}}
=C\|f\|\,|y|^{p(1-\delta)}\le C\|f\|,
\]
Similarly $r^{\,3-\delta}|\Phi_s'|\le C\|f\|\,|y|^{\frac{p(3-\delta)}{2}}|y|^{-\frac{p(1+\delta)}{2}}
=C\|f\|\,|y|^{p(1-\delta)}\le C\|f\|$, since $|y|\le1$ and $1-\delta>0$. This gives
\eqref{eq:oddtarget} in Case A.

\emph{Case B: $s<|y|^p$.} Here $r_0/\sqrt s>2/\gamma$ and $s<|y|^p\le1$. We \emph{do not} use
the short-time expansion of $P_sh$ (that would require $f^{(5)}$); instead, we use the entrance representation to compute \eqref{eq:oddtarget}.
First note the elementary identity that holds at $r=r_0$
\[
(2-\delta)\psi(r_0)+r_0\psi'(r_0)=\frac{2|y|\,h'(|y|)}{p\,r_0^{\,2-\delta}},
\]
It follows by substituting $\psi(r_0)=h(|y|)r_0^{-(2-\delta)}$ and $r_0\psi'(r_0)=\frac{2|y|h'(|y|)}{pr_0^{2-\delta}}-(2-\delta)\psi(r_0)$
(the two terms involving $h(|y|)$ cancel). Since
$h'=\frac{\sigma_0^2}{2}\bigl[2\alpha|y|^{2\alpha-1}f''(|y|)+|y|^{2\alpha}f'''(|y|)\bigr]$,
\begin{equation}\label{eq:regBlead}
\bigl|r_0^{\,2-\delta}\bigl[(2-\delta)\psi(r_0)+r_0\psi'(r_0)\bigr]\bigr|
\le C\|f\|_{C^4}\bigl(|y|^{\,2\alpha}+|y|^{\,2\alpha+1}\bigr)\le C\|f\|_{C^4}.
\end{equation}

The remaining issue is to control $\Phi_s-\psi$ and $\Phi_s'$ at $r_0$. The entrance kernel is a probability density concentrated at $r_0$ with spread
$\asymp\sqrt s$; we use only the following two standard facts (both following directly from
$\dd R=\dd B+\frac{\widetilde\beta-1}{2R}\dd t$ and the explicit kernel from Lemma~\ref{lem:htrans})
\begin{equation}\label{eq:concentr}
\E_{r_0}|R_s-r_0|^2\le Cs,\qquad
p^{(\widetilde\beta)}_s(r_0,r')\ \text{has Gaussian-type tails: }\ \PP(|R_s-r_0|>\tfrac{r_0}{2})\le e^{-cr_0^2/s}.
\end{equation}
On the event $\{|R_s-r_0|\le r_0/2\}$ we have $R_s\asymp r_0$, so the mean value theorem together with
\eqref{eq:psider} gives
$|\psi(R_s)-\psi(r_0)|\le C\|f\|_{C^4}\bigl(r_0^{-(1+\delta)}+r_0^{\,4/p-3}\bigr)|R_s-r_0|$; on the complementary event
we use only the \emph{boundedness} of $\psi$, $|\psi|\le C\|f\|_{C^4}$ (we cannot use $r^{-\delta}$ again, since $R_s$ may be smaller than $r_0$). Thus by \eqref{eq:concentr} we get
\[
\bigl|\Phi_s(r_0)-\psi(r_0)\bigr|\le C\|f\|_{C^4}\Bigl(\sqrt s\,\bigl(r_0^{-(1+\delta)}+r_0^{\,4/p-3}\bigr)
+e^{-cr_0^2/s}\Bigr).
\]
For the derivative we \emph{do not} assert $\Phi_s'=P_s\psi'$ (the operators $\partial_r$ and
$\mathcal L_{\widetilde\beta}$ do not commute); instead, we use the flow formula
$\partial_r(P_s\psi)(r_0)=\E\bigl[\psi'(R_s)J_s\bigr]$, where the flow derivative
$J_s=\exp\int_0^s b'(R_u)\dd u\in(0,1]$, $b(r)=\frac{\widetilde\beta-1}{2r}$, together with \eqref{eq:psider}
and \eqref{eq:concentr} give the following bound. On $\{|R_s-r_0|\le r_0/2\}$ we use \eqref{eq:psider}. On the complementary event we use the explicit Bessel kernel: for $R_s<r_0/2$ the contribution is at most $C\|f\|_{C^4}\int_{r'<r_0/2}(r'^{-(1+\delta)}+r'^{4/p-3})\,p_s^{(\widetilde\beta)}(r_0,r')\dd r'$. Inserting the near-zero asymptotics $p_s^{(\widetilde\beta)}(r_0,r')\lesssim r'^{3-\delta}s^{-(4-\delta)/2}e^{-cr_0^2/s}$ and the Gaussian factor at infinity for $R_s>3r_0/2$ gives at most $C\|f\|_{C^4}(r_0^{-(1+\delta)}+r_0^{4/p-3})$; here the Gaussian estimate is used with the above weights, not merely as an unweighted probability bound, and both powers are retained in the bound. Consequently
\[
\bigl|\Phi_s'(r_0)\bigr|\le\E\bigl|\psi'(R_s)\bigr|
\le C\|f\|_{C^4}\bigl(r_0^{-(1+\delta)}+r_0^{\,4/p-3}\bigr),
\]
Combining the above estimates and using $r_0^{\,2-\delta}=(2/\gamma)^{2-\delta}|y|$, $\sqrt s<|y|^{p/2}$, and $|y|\le1$,
\[
\bigl|r_0^{\,2-\delta}\bigr|\bigl[(2-\delta)(\Phi_s-\psi)+r_0\Phi_s'\bigr]\bigr|
\le C\|f\|_{C^4}\Bigl(\sqrt s\,\bigl(r_0^{1-2\delta}+r_0^{\,4/p-1-\delta}\bigr)+r_0^{\,2-2\delta}\Bigr)
\le C\|f\|_{C^4},
\]
because $\frac p2(1-2\delta)+\frac p2=p(1-\delta)>0$, $\frac p2\bigl(\frac4p-1-\delta\bigr)+\frac p2=2-\frac{p\delta}{2}>0$, and
$p(1-\delta)>0$, every power of $|y|$ is nonnegative, and $|y|\le1$. Together with \eqref{eq:regBlead}, this gives
\eqref{eq:oddtarget} in Case B, which in turn gives \eqref{eq:og_odd} therein; Case A was already resolved above, and \eqref{eq:oddgoal} reduces both to
\eqref{eq:og_odd}.
\end{proof}

\begin{lemma}[Third derivative of the backward function]\label{lem:cusp4}
Let $f\in C^4_b$ and $s\in(0,T]$, and write $\phi_s:=P_sf$ (below we treat it as a function of the single variable $y$; see \ref{sec:ident} for notation). Then for each $0<|y|\le1$,
\begin{equation}\label{eq:u3}
\bigl|\phi_s'''(y)\bigr|\ \le\ C\|f\|_{C^4}\,|y|^{-2\alpha-1}.
\end{equation}
\end{lemma}
\begin{proof}
\emph{Third derivative.} Differentiating the identity $\tfrac12\sigma^2\phi_s''=P_s(Lf)$ from Lemma~\ref{lem:cuspder} once:
$\phi_s'''=\bigl(\partial_yP_s(Lf)-(\tfrac12\sigma^2)'\phi_s''\bigr)\big/(\tfrac12\sigma^2)$;
For general $f$, split by parity and use the gradient lemmas~\ref{lem:outergrad-even}, \ref{lem:outergrad-odd} ($|\partial_yP_s(Lf)|\le C\|f\||y|^{-1}$) and $|(\tfrac12\sigma^2)'\phi_s''|\le C\|f\||y|^{-1}$, giving $|\phi_s'''|\le C\|f\||y|^{-2\alpha-1}$.
\end{proof}

\subsection{Rate on the Critical Window}\label{sec:rate}

\emph{A normalization.} Throughout this section we use the time rescaling $Y_t:=X_{Tt}$, which satisfies
$\dd Y=\sigma_0\sqrt T\,|Y|^{\alpha}\dd W$; renaming $\sigma_0$ as $\sigma_0\sqrt T$---this change is absorbed
into the constant $C(\alpha,\sigma_0,T)$---so we may assume
\begin{equation}\label{eq:T1}
T\le1 .
\end{equation}
In particular, every $s=T-t$ appearing below lies in $(0,1]$, so the lemmas stated for $s\in(0,1]$
apply without further comment.

Throughout this section we adopt the following notation
\[
\kappa_k:=\frac{|X^{h,x_h}_k|}{\rhoh},\qquad n:=T/h,\qquad \Theta_h:=h\log\bigl(1+\log^{+}(\rhoh/|x_h|)\bigr)
\]
$\eta_k$ are i.i.d.\ standard Gaussian variables, $\cF_k:=\sigma(\eta_1,\dots,\eta_k)$, and $h\le h_0$.
The initial value satisfies $\Theta_h\le C\,\rhoh^{\,1-2\alpha}$ and $|x_h|\le C\,\rhoh^{\,1-2\alpha}$.

\begin{lemma}[Uniform second moment]\label{lem:l2} (proof in \cite{taguchi2019euler}.)
There exists $C_0=C_0(\alpha,\sigma_0,T)$ such that for all $h>0$, $k\le n$, and all $|x_h|\le1$, we have $\E|X^h_k|^{2}\le C_0$.
\end{lemma}

\begin{lemma}[Occupation input: Tanaka's estimate, uniform in scale]\label{lem:occ-input}
Let $h\le h_0$ and suppose $x_h$ satisfies the assumptions at the beginning of this section. Then there exist constants $R_\ast=R_\ast(\alpha)>1$ and $C=C(\alpha,\sigma_0,T)$ such that
\begin{enumerate}
\item[(i)] for each $\rho\in[R_\ast\rhoh,\,1]$,
\begin{equation}\label{eq:occ-annulus}
h\sum_{k<n}\PP\bigl(\rho\le|X^h_k|<2\rho\bigr)\ \le\ C\,\rho^{\,1-2\alpha};
\end{equation}
\item[(ii)] for each $R>0$,
\begin{equation}\label{eq:occ-core}
h\sum_{k<n}\PP\bigl(|X^h_k|<R\rhoh\bigr)\ \le\ C_R\bigl(h+\Theta_h\bigr)+C_{T,R}\,\frac{h}{\rhoh}+C_{T,R}\,e^{-c_R/h};
\end{equation}
where $C_R$ depends only on $(R,\alpha,\sigma_0)$ and \emph{not} on $T$ (it comes from the escape-time bound for the initial shift, $\E_v[\tau_R]\le C_R(1+H(v))$, where $H(v):=\log\bigl(1+\log^{+}(1/|v|)\bigr)$, and $\Theta_h/h$ is the value of $H$ at $|x_h|/\rhoh$), $C_{T,R}$ depends only on $(T,R,\alpha,\sigma_0)$ (it comes from summing over the returns to the core within the time interval $T$), and $c_R>0$ depends only on $(R,\alpha,\sigma_0)$; none of the three depends on $h$ or $\rho$. Also $h/\rhoh=\rhoh^{\,1-2\alpha}$.
\item[(iii)] consequently, for each $\varepsilon\in[2R_\ast\rhoh,\,1]$,
\begin{equation}\label{eq:occ-in}
h\sum_{k<n}\PP\bigl(|X^h_k|<\varepsilon\bigr)\ \le\ C'\,\varepsilon^{\,1-2\alpha},
\end{equation}
where $C'=C'(\alpha,\sigma_0,T)$ is independent of $h,\varepsilon$.
\end{enumerate}
\end{lemma}
\begin{proof}
(i)(ii) are exactly (B.5) and Lemma B.1 of Tanaka \cite[Appendix B]{tanaka2026selection} (his $r_h$ is our $\rhoh$, and $h/\rhoh=\rhoh^{1-2\alpha}$).
(iii) Take $R=2R_\ast$: by (B.6), the $h$-sum over the middle range $\{2R_\ast\rhoh\le|X^h_k|<\varepsilon\}$ is $\le C\varepsilon^{1-2\alpha}$; the core is handled by (ii), giving
$C(h+\Theta_h)+C\rhoh^{1-2\alpha}+Ce^{-c_R/h}\le C\rhoh^{1-2\alpha}\le C\varepsilon^{1-2\alpha}$
(using $\Theta_h\le C\rhoh^{1-2\alpha}$ and $h\le\rhoh^{1-2\alpha}$, while $e^{-c_R/h}\le\rhoh^{1-2\alpha}$ for $h\le h_0$). Adding the two pieces gives \eqref{eq:occ-in}.
\end{proof}

\begin{lemma}[Outer region]\label{lem:outer}
Let $f\in C^4_b$, $h\in(0,h_0]$, and $\varepsilon_h:=C\rhoh$, where $C\ge R_\ast$ is a sufficiently large constant depending only on $\alpha$ (and absorbed into the generic constant $C=C(\alpha,\sigma_0,T)$), and suppose the initial value $x_h$ satisfies the assumptions at the beginning of this section. Then
\begin{equation}\label{eq:outer}
\E\sum_{k<n\,:\,|X^h_k|>\varepsilon_h}\bigl|\Delta_hu(t_{k+1},X^h_k)\bigr|
\ \le\ C\|f\|_{C^4}\,\rhoh^{\,1-2\alpha}.
\end{equation}
\end{lemma}
\begin{proof}
The sum includes the step $k=n-1$, where $s=0$ and $\phi_0=f$: the estimates below for $s>0$ can be computed directly at this step with $\phi_0=f$, giving a stronger bound; alternatively, one may take the limit as $s\downarrow0$.
$\Delta_h$ is linear in $f$ and $|\cdot|$ is subadditive, hence $|\Delta_h(f_e+f_o)|\le|\Delta_hf_e|+|\Delta_hf_o|$; it suffices to treat the even $f$ and the odd $f$ separately;
In both cases $\phi_s:=P_sf$ (with $s=T-t-h$ fixed, treated below as a function of the single variable $y$) has the parity of $f$, and so does $Lf$; the corresponding gradient bounds are, respectively,
Lemma~\ref{lem:outergrad-even} (even) or Lemma~\ref{lem:outergrad-odd} (odd).
Below we may assume $x>0$: the equation is symmetric under $x\mapsto-x$, and taking $g=f(-\cdot)$ ($\|g\|_{C^4}=\|f\|_{C^4}$) replaces $x$ by $-x$, so the case $x<0$ reduces to $x>0$.

\emph{Step 1: the single-step bound on the shell $\varepsilon_h<|x|\le1$.} Let $\phi_\tau:=P_\tau f$, $s:=T-t-h$, $\kappa:=|x|/\rhoh$, and write $\hat X_r:=x+\sigma(x)W_r$ (the frozen diffusion).
Apply It\^o's formula to $r\mapsto\phi_{s+h-r}(\hat X_r)$ ($r$ is the elapsed time, the remaining time is $s+h-r$):
\begin{equation}\label{eq:duhamel}
\Delta_hu(t+h,x)=-\frac12\int_0^h\E\bigl[\bigl(\sigma^2(x)-\sigma^2(\hat X_r)\bigr)\,\phi''_{s+h-r}(\hat X_r)\bigr]\dd r .
\end{equation}
Regularity: $\phi_\tau$ is generally not everywhere $C^2$ at $0$.
But $\phi_\tau$ is $C^1$ in $y$: since $1-2\alpha>0$, integrating $|\phi''_\tau|\lesssim|y|^{-2\alpha}$ back gives $\phi'_\tau(y)\to\phi'_\tau(0)$, so $\phi'_\tau$ is continuous and bounded; also $2\alpha<1$ gives $\phi''_\tau\in L^1_{\rm loc}$.
For such functions It\^o's formula has no local-time term (it appears only when the derivative has jumps), and the drift integral converges absolutely (the Gaussian density of $\hat X_r$ is integrable against $|y|^{-2\alpha}$), so we may apply It\^o directly to $V(r)=\phi_{s+h-r}(\hat X_r)$: from the backward equation $\partial_r\phi_{s+h-r}=-\tfrac12\sigma^2(\hat X_r)\phi''_{s+h-r}(\hat X_r)$,
$\dd\hat X_r=\sigma(x)\dd W_r$, $\dd\langle\hat X\rangle_r=\sigma^2(x)\dd r$, the drift combines into $\tfrac12[\sigma^2(x)-\sigma^2(\hat X_r)]\phi''_{s+h-r}(\hat X_r)$; taking expectation (the martingale term has zero expectation since $|\phi'_\tau|\le C\|f\|$ is bounded), and using $V(0)=\phi_{s+h}(x)=u(t,x)$,
$\hat X_h\overset{d}{=}x+\sigma(x)\sqrt h\,\eta=Y_2$ (hence $\E V(h)=\E\phi_s(Y_2)$), giving \eqref{eq:duhamel}.

Let $A_r:=\{|\hat X_r-x|\le|x|/2\}$ and $\Delta:=y-x$. By Lemma~\ref{lem:cuspder} and the moment lemma (via Jensen and $\alpha<1$: $\E|X^y_\tau|^{2\alpha}\le(\E|X^y_\tau|^2)^\alpha\le C(\tau^{2\alpha/p}+|y|^{2\alpha})$),
\begin{equation}\label{eq:phi2-bound}
\bigl|\phi''_\tau(y)\bigr|\le C\|f\|\bigl(1+\tau^{2\alpha/p}|y|^{-2\alpha}\bigr),\qquad \tau\in(0,T],\ y\ne0;
\end{equation}
(for $|y|>1$ the right side is $\le C\|f\|$.) For general $f$, split by parity ($P_\tau$ is linear, and $Lf$ has the same parity as $f$; use Lemma~\ref{lem:outergrad-even} for the even part and Lemma~\ref{lem:outergrad-odd} for the odd part),
differentiating $\tfrac12\sigma^2\phi''=P_\tau(Lf)$ gives
\begin{equation}\label{eq:phi3-bound}
\bigl|\phi'''_\tau(y)\bigr|\le C\|f\|\,|y|^{-2\alpha-1}\ \ (0<|y|\le1),\qquad \bigl|\phi'''_\tau(y)\bigr|\le C\|f\|\ \ (1<|y|\le\tfrac32).
\end{equation}
The case $1<|y|\le\frac32$ reduces to the range of Lemma~\ref{lem:cusp4} by self-similarity $X^{\lambda y'}_s\overset{d}{=}\lambda X^{y'}_{s/\lambda^p}$ ($\lambda>0$): taking $\lambda=\frac32$ and $y'=2y/3\in(0,1]$, then $\tilde u:=P_{s/\lambda^p}\,f(\lambda\cdot)$ satisfies $\tilde u(y')=\phi_s(y)$, hence $\tilde u^{(k)}(y')=\lambda^k\phi_s^{(k)}(y)$, so \eqref{eq:phi3-bound} also holds for $|y|\le\frac32$ (here the right side is $\le C\|f\|_{C^4}$).

\emph{The good event.} On $A_r$ (below $y$ denotes the value of $\hat X_r$, $\Delta=y-x$) we have $|y|\in[|x|/2,3|x|/2]$: in the remainder terms of the two expansions below, the intermediate point $\xi$ lies in this interval, so it can be estimated by powers of $|x|$ (this is precisely the role of $A_r$). Since $A_r=\{|W_r|\le|x|/(2\sigma(x))\}$ depends only on $|W_r|$, and the law of $W_r$ is symmetric, $\E[\Delta;A_r]=0$ holds exactly.

Let $s_1:=(\sigma^2)'(x)$ and $\Phi_0:=\phi''(x)$. Since $\sigma^2$ is $C^2$ near $|x|>0$, and applying the mean value theorem to $\phi''$ together with \eqref{eq:phi3-bound},
\[
\sigma^2(y)-\sigma^2(x)=s_1\Delta+O\bigl(|\Delta|^2|x|^{2\alpha-2}\bigr),\qquad
\phi''(y)=\Phi_0+O\bigl(|\Delta|\,|x|^{-2\alpha-1}\bigr),
\]
Multiplying the two and keeping only the first-order term:
\[
\bigl(\sigma^2(x)-\sigma^2(y)\bigr)\phi''(y)=-s_1\Phi_0\Delta+R,\qquad |R|\le C\|f\|\,|\Delta|^2|x|^{-2},
\]
$R$ consists of $s_1\Delta\cdot O(|\Delta||x|^{-2\alpha-1})$, $O(|\Delta|^2|x|^{2\alpha-2})\Phi_0$, and the cross term $O(|\Delta|^3|x|^{-3})$; since $|\Delta|\le|x|/2$, all three are at most $C\|f\||\Delta|^2|x|^{-2}$. 
The first-order term vanishes exactly by the already-proved $\E[\Delta;A_r]=0$; also $\E|\Delta|^2=\sigma^2(x)r=\sigma_0^2|x|^{2\alpha}r$ ($\hat X_r$ is exactly Gaussian), hence
\[
\Bigl|\E\bigl[\bigl(\sigma^2(x)-\sigma^2(\hat X_r)\bigr)\phi''(\hat X_r);A_r\bigr]\Bigr|\le C\|f\|\,|x|^{-2}\,\E\bigl[|\Delta|^2;A_r\bigr]\le C\|f\|\,|x|^{2\alpha-2}r .
\]
Multiplying by $\frac12$ and integrating over $r\in[0,h]$, the good-event part is $\le C\|f\|\,h^2|x|^{2\alpha-2}$---of the same order as the target, with the ratio depending only on $(\alpha,\sigma_0)$ and not on $|x|/\rhoh$.

\emph{The bad event.} We split into two branches.
(a) $A_r^c\cap\{|y|\ge|x|/2\}$: by the mean value theorem (splitting into the three cases $|y|\ge|x|$, same sign, and opposite sign with $|y|\le|x|$), $\bigl||y|^{2\alpha}-|x|^{2\alpha}\bigr|\le C|x|^{2\alpha-1}|y-x|$;
together with \eqref{eq:phi2-bound} and the exact Gaussian tail (writing $\vartheta(r):=|x|^2/(8\sigma^2r)=|x|^{2-2\alpha}/(8\sigma_0^2r)$, where $\sigma^2=\sigma^2(x)$)
$\E[|\Delta|;A_r^c]=2\sigma^2r\cdot(2\pi\sigma^2r)^{-1/2}e^{-\vartheta(r)}=\sigma_0\sqrt{2/\pi}\,|x|^\alpha\sqrt r\,e^{-\vartheta(r)}$, giving
$C\|f\||x|^{\alpha-1}\sqrt r\,e^{-\vartheta(r)}$.
(b) $\{|y|<|x|/2\}$ (this set is contained in $A_r^c$: since $|\hat X_r-x|\ge|x|-|y|>|x|/2$, (a) and (b) exactly partition $A_r^c$): $p_r(y)\le(2\pi\sigma^2r)^{-1/2}e^{-\vartheta(r)}$ (the peak $y=x$ of $p_r$ is not in $B$, so the supremum over $B$ is attained at the endpoint $y=|x|/2$), $|\sigma^2(y)-\sigma^2(x)|\le2\sigma_0^2|x|^{2\alpha}$,
$\int_{|y|<|x|/2}|y|^{-2\alpha}\dd y=\frac{2}{1-2\alpha}(|x|/2)^{1-2\alpha}$, giving $C(\alpha)\|f\||x|^{1-\alpha}r^{-1/2}e^{-\vartheta(r)}$,
where $C(\alpha)=\dfrac{2^{2\alpha+1}\sigma_0^2}{(1-2\alpha)\sqrt{2\pi\sigma_0^2}}$.
Then using $\int_0^h\sqrt r\,e^{-\vartheta(r)}\dd r\le\frac23h^{3/2}e^{-\vartheta(h)}$ and $\int_0^hr^{-1/2}e^{-\vartheta(r)}\dd r\le2h^{1/2}e^{-\vartheta(h)}$ ($\vartheta$ is decreasing in $r$), the ratios of the two branches to the target are, respectively,
\[
C_1\kappa^{1-\alpha}e^{-c\kappa^p},\qquad C_2\kappa^{3(1-\alpha)}e^{-c\kappa^p}\qquad\bigl(c=1/(8\sigma_0^2)\bigr),
\]
uniformly bounded for $\kappa\ge1$: $\sup_{\kappa\ge1}\kappa^{1-\alpha}e^{-c\kappa^p}\le2\sigma_0e^{-1/2}$ and $\sup_{\kappa\ge1}\kappa^{3(1-\alpha)}e^{-c\kappa^p}\le\max\{1,(12\sigma_0^2)^{3/2}e^{-3/2}\}$,
hence the bad-event part is $\le C(\alpha,\sigma_0,T)\|f\|h^2|x|^{2\alpha-2}$. Combining gives
\begin{equation}\label{eq:outerpoint2}
\bigl|\Delta_hu(t+h,x)\bigr|\ \le\ C\|f\|_{C^4}\,h^2\,|x|^{2\alpha-2},
\qquad \varepsilon_h<|x|\le1 .
\end{equation}

\emph{Step 2: summing over annuli.} Split $\{\varepsilon_h<|x|\le1\}$ into
$A_j:=(2^{j}\varepsilon_h,2^{j+1}\varepsilon_h]$ ($0\le j\le j_1:=\lfloor\log_2(1/(8\varepsilon_h))\rfloor$,
so that $2^{j_1+1}\varepsilon_h\le\frac14$) and finitely many
remaining annuli satisfying $2^{j+1}\varepsilon_h\in(\frac14,1]$. Since $2\alpha-2<0$, the weight on $A_j$ is at most
$(2^j\varepsilon_h)^{2\alpha-2}$, hence by \eqref{eq:outerpoint2} we get
\[
\E\sum_{k}\bigl|\Delta_hu\bigr|\ind\{X^h_k\in A_j\}
\ \le\ C\|f\|_{C^4}h^{2}\bigl(2^{j}\varepsilon_h\bigr)^{2\alpha-2}\E\#\{k:X^h_k\in A_j\},
\]
Also, since $A_j\subseteq\{|X^h_k|<2^{j+1}\varepsilon_h\}$, Lemma~\ref{lem:occ-input}(iii) (with $\varepsilon=2^{j+1}\varepsilon_h\le\frac14$) gives
$h\,\E\#\{k:X^h_k\in A_j\}\le C(2^{j+1}\varepsilon_h)^{1-2\alpha}$; therefore
\[
\E\sum_{k}\bigl|\Delta_hu\bigr|\ind\{X^h_k\in A_j\}\ \le\ C\|f\|_{C^4}\,h\,\bigl(2^{j}\varepsilon_h\bigr)^{-1}.
\]
Summing over $0\le j\le j_1$ (a geometric series with ratio $\frac12$) gives at most
$C\|f\|_{C^4}h\varepsilon_h^{-1}\le C\|f\|_{C^4}\rhoh^{1-2\alpha}$.
The finitely many top annuli with $2^{j+1}\varepsilon_h>\frac14$ carry bounded weight
$(2^j\varepsilon_h)^{2\alpha-2}\le C$, and their number is at most $O(1)$, so their contribution is at most
$C\|f\|h^2\sum_k1\le C\|f\|h$, controlled by the earlier bound.

\emph{Step 3: the tail $|x|>1$.} Let $\lambda:=|x|>1$, $z_0:=\operatorname{sgn}x$, $h':=h/\lambda^p$, $t':=t/\lambda^p$, $T':=T/\lambda^p$, $g(z):=f(\lambda z)$, and $u_g(\tau,z):=\E g(X^z_{T'-\tau})$. By self-similarity (see the proof of Lemma~\ref{lem:fsmoments}), $X^{\lambda z}_s\overset{d}{=}\lambda X^z_{s/\lambda^p}$ ($\lambda>0$). On the one hand, the Euler step scales exactly: using $p=2-2\alpha$,
\[
\sigma(\lambda z_0)\sqrt h=\sigma_0\lambda^{\alpha}\sqrt h=\lambda\,\sigma_0\sqrt{h/\lambda^{2-2\alpha}}=\lambda\,\sigma(z_0)\sqrt{h'},\qquad x+\sigma(x)\sqrt h\,\eta=\lambda\bigl(z_0+\sigma(z_0)\sqrt{h'}\,\eta\bigr).
\]
On the other hand, $u(t,x)=\E f(X^x_{T-t})=\E g(X^{z_0}_{T'-t'})=u_g(t',z_0)$; and for each fixed $\eta$ (self-similarity is an equality in law for a fixed starting point, so the outer $\E_\eta$ can be taken directly; here $T'-t'-h'=(T-t-h)/\lambda^p$) we have $\E f(X^{x+\sigma(x)\sqrt h\,\eta}_{T-t-h})=\E g(X^{z_0+\sigma(z_0)\sqrt{h'}\,\eta}_{T'-t'-h'})=u_g(t'+h',z_0+\sigma(z_0)\sqrt{h'}\,\eta)$. Subtracting gives the exact invariance of the difference under this rescaling (no $\lambda^{-p}$ factor and no $h'/h$ factor):
\[
\Delta_hu(t+h,x)=\Delta_{h'}u_g\bigl(t'+h',z_0\bigr).
\]
Now the point is $z_0=\pm1$, the step size is $h'\le h$, and the total time is $T'\le T\le1$ (\eqref{eq:T1}, with constants uniform for horizon $\le1$), and taking $h_0$ small enough that $\varepsilon_h=C\rho_h<1$, we get $\varepsilon_{h'}=C\rho_{h'}=C\rho_h/\lambda<\varepsilon_h<1$, hence $\varepsilon_{h'}<|z_0|\le1$; applying \eqref{eq:outerpoint2} (Step 1) to $g$ with step size $h'$ gives $|\Delta_{h'}u_g|\le C\|g\|_{C^4}h'^2|z_0|^{2\alpha-2}=C\|g\|_{C^4}h'^2$.
Returning to $f$: by the maximum-norm convention $\|f\|_{C^4}=\max_{j\le4}\|f^{(j)}\|_\infty$ we have $\|g\|_{C^4}=\max_{k\le4}\lambda^k\|f^{(k)}\|_\infty\le\lambda^4\|f\|_{C^4}$ ($\lambda\ge1$), and $h'^2=h^2\lambda^{-2p}$, $4-2p=4\alpha$, hence
\[
\bigl|\Delta_hu(t+h,x)\bigr|\le C\|f\|_{C^4}\,h^2\,\lambda^{4\alpha}\le C\|f\|_{C^4}\,h^2\bigl(1+|x|\bigr)^{4\alpha}\qquad(|x|>1,\ s=T-t-h\in[0,T]).
\]
Since $4\alpha\le2$, Lemma~\ref{lem:l2} together with Jensen gives $\sup_k\E|X^h_k|^{4\alpha}\le C$ (and $(1+|x|)^{4\alpha}\le C(1+|x|^2)$), hence the tail contribution is at most $C\|f\|_{C^4}h^2\sum_k\E(1+|X^h_k|)^{4\alpha}\le C\|f\|_{C^4}h^2n\cdot C=C\|f\|_{C^4}h$, and $h=\rhoh^{\,2-2\alpha}\le\,\rhoh^{\,1-2\alpha}$ (since $\rhoh\le1$), so the tail is absorbed by the earlier bound.
Adding the three parts proves \eqref{eq:outer}.
\end{proof}
The main theorem of this section is the following.

\begin{theorem}[Weak rate on the critical window]\label{thm:rate}
There exists a constant $C<\infty$ depending only on $(\alpha,\sigma_0,T)$ such that for all $h\in(0,h_0]$, all $f\in C^4_b$, and all initial values $x_h$ satisfying the assumptions at the beginning of this section ($\Theta_h\le C\,\rhoh^{\,1-2\alpha}$ and $|x_h|\le C\,\rhoh^{\,1-2\alpha}$),
\[
\bigl|\E f\bigl(X^{h,x_h}_T\bigr)-\E f\bigl(X_T\bigr)\bigr|\ \le\ C\|f\|_{C^4}\,\rhoh^{\,1-2\alpha}.
\]
\end{theorem}
\begin{proof}
Write the error as
\[
\Bigl[\E f\bigl(X^{h,x_h}_T\bigr)-\E f\bigl(X^{x_h}_T\bigr)\Bigr]+\Bigl[\E f\bigl(X^{x_h}_T\bigr)-\E f\bigl(X^{0}_T\bigr)\Bigr]=:E_1+E_2 .
\]

\emph{The initial-value term.} By Theorem~\ref{thm:cusp} (holding for all $y$), $|(P_Tf)'(0)|\le C\|f\|_{C^4}$ (given by the limit computation for the odd part, with the even part's derivative $0$), and $|x_h|\le C\,\rhoh^{\,1-2\alpha}\le1$ ($h\le h_0$ small),
\[
|E_2|\ \le\ C\|f\|_{C^4}\bigl(|x_h|^{p}+|x_h|\bigr)\le C\|f\|_{C^4}\,|x_h|\le C\|f\|_{C^4}\,\rhoh^{\,1-2\alpha},
\]
because $|x_h|^{p}\le|x_h|$ when $|x_h|\le1$ ($p\ge1$).

\emph{The discretization error.} By Lemma~\ref{lem:identity} and Lemma~\ref{lem:defect},
\[
|E_1|\ \le\ \E\sum_{k<n}\bigl|\Delta_hu(t_{k+1},X^{h,x_h}_k)\bigr|+O\bigl(h\|f\|_{C^4}\bigr),
\]
so it suffices to bound this sum by $C\|f\|_{C^4}\,\rhoh^{\,1-2\alpha}$. Let $\varepsilon_h=C\,\rhoh$ (the shell radius from Lemma~\ref{lem:outer}, with $C\ge2R_\ast$), and split into two ranges according to $\varepsilon_h$.

\emph{(1) The deep region $|X^h_k|\le\varepsilon_h$.} For $|x|\le C\,\rhoh$, by \eqref{eq:defect-pair} and Theorem~\ref{thm:cusp} (the step $k=n-1$, i.e., $s=0$, takes $\phi_0=f$, whose remainder $|R_0(y)|\le\frac12\|f''\|_\infty|y|^2$ is estimated directly via the second moment) we get $|\Delta_hu(t+h,x)|\le C\|f\|_{C^4}\bigl(\E|Y_1|^{p}+\E|Y_2|^{p}\bigr)$, where $Y_1=X^x_h$ and $Y_2=x+\sigma(x)\sqrt h\,\eta$. By \eqref{eq:pmoment} and $|x|\le C\,\rhoh$ ($\rhoh^{p}=h$), we have $\E|Y_1|^{p}=|x|^{p}+ch\le Ch$; also $|Y_2|\le|x|+\sigma_0|x|^{\alpha}\sqrt h\,|\eta|\le\,\rhoh\bigl(C+\sigma_0C^{\alpha}|\eta|\bigr)$ (using $\rhoh^{\alpha}\sqrt h=\rhoh$) gives $\E|Y_2|^{p}\le Ch$ (the shell constant $C$ depends only on $\alpha$ and is absorbed into the generic constant). Hence
\[
\bigl|\Delta_hu(t_{k+1},X^h_k)\bigr|\,\ind\{|X^h_k|\le\varepsilon_h\}\ \le\ C\|f\|_{C^4}\,h\,\ind\{|X^h_k|\le\varepsilon_h\}.
\]
Summing over $k$ and using Lemma~\ref{lem:occ-input}(iii) (with $\varepsilon=2\varepsilon_h\ge2R_\ast\,\rhoh$) and $h/\rhoh=\rhoh^{1-2\alpha}$:
\[
\E\sum_{k:|X^h_k|\le\varepsilon_h}\bigl|\Delta_hu\bigr|\le C\|f\|_{C^4}\,h\sum_k\PP\bigl(|X^h_k|<2\varepsilon_h\bigr)\le C\|f\|_{C^4}\,(2\varepsilon_h)^{1-2\alpha}\le C\|f\|_{C^4}\,\rhoh^{\,1-2\alpha}.
\]

\emph{(2) The outer region $|X^h_k|>\varepsilon_h$.} Lemma~\ref{lem:outer} directly gives
\[
\E\sum_{k:|X^h_k|>\varepsilon_h}\bigl|\Delta_hu\bigr|\le C\|f\|_{C^4}\,\rhoh^{\,1-2\alpha}.
\]

\emph{(3) Conclusion.} Adding the two ranges, noting that both $O(h\|f\|_{C^4})$ and $C\|f\|_{C^4}h$ are absorbed by $C\|f\|_{C^4}\,\rhoh^{\,1-2\alpha}$ ($h=\rhoh^{\,p}\le\,\rhoh^{\,1-2\alpha}$, since $\rhoh\le1$ and $p\ge1-2\alpha$), and combining with the initial-value term $E_2$, we obtain the conclusion.
\end{proof}

%	\section{Numerical Experiments}
	
	\section{Conclusion}

This paper has studied one-dimensional SDEs $\dd X_t=\sigma(X_t)\dd W_t$ whose weak solutions exist but are not unique, taking $\sigma(x)=\sigma_0|x|^\alpha$ with $\alpha\in(0,\frac12)$ as the core example. Around the fundamental solution singled out by Engelbert--Schmidt theory, we obtained three sets of results. First, we gave a sufficient condition under which a non-degenerate approximation from above, $\sigma_n^2\ge\sigma^2$ ($\sigma_n^2>0$) with $\sigma_n\to\sigma$ uniformly, produces a unique weak solution converging weakly to the fundamental solution of the original equation. Second, we proved that the scaling limit of the partially participating branching process is exactly the fundamental solution of $\dd X_t=\sigma_0|X_t|^\alpha\dd W_t$, yielding a concrete probabilistic construction of that solution. Third, for $\sigma(x)=\sigma_0|x|^\alpha$, $\alpha\in(0,\frac12)$, we proved that the Euler--Maruyama scheme of \cite{taguchi2019euler} converges weakly to the fundamental solution at rate at least $\frac{1-2\alpha}{2-2\alpha}$ under the stated conditions on $f$ and $x_h$.

\section*{Acknowledgement}

This work was supported by the National Natural Science Foundation of China under
Grant No. 12225107 and Lanzhou Talent Work Special
Fund.

\bibliographystyle{plain}
	\bibliography{myref}
\end{document}